\documentclass[11pt]{article}

\usepackage[margin=1in]{geometry}
\usepackage{amsmath}
\usepackage{amsfonts}
\usepackage{amssymb}
\usepackage{mathtools}
\usepackage{amsopn}
\usepackage{graphicx}
\usepackage{epstopdf}
\usepackage{xcolor}
\usepackage{ifpdf}
\usepackage{algorithm}
\usepackage{algorithmic}
\usepackage[numbers,sort&compress]{natbib}
\usepackage{enumitem}
\setlist[enumerate]{leftmargin=.5in}
\setlist[itemize]{leftmargin=.5in}
\usepackage[amsmath,thmmarks,hyperref]{ntheorem}
\usepackage{aliascnt}
\usepackage[colorlinks,
            linkcolor=red,
            anchorcolor=blue,
            citecolor=magenta
            ]{hyperref}
\usepackage[capitalize]{cleveref}

\ifpdf
  \DeclareGraphicsExtensions{.eps,.pdf,.png,.jpg}
\else
  \DeclareGraphicsExtensions{.eps}
\fi

\graphicspath{{./}{../}}

\crefname{section}{section}{sections}
\crefname{subsection}{subsection}{subsections}
\Crefname{section}{Section}{Sections}
\Crefname{subsection}{Subsection}{Subsections}
\Crefname{figure}{Figure}{Figures}

\newcommand{\email}[1]{\texttt{#1}}
\numberwithin{equation}{section}

\theoremstyle{nonumberplain}
\theoremheaderfont{\normalfont\itshape}
\theorembodyfont{\normalfont}
\theoremseparator{.}
\theoremsymbol{\ensuremath{\square}}
\newtheorem{proof}{Proof}

\theoremstyle{plain}
\theoremheaderfont{\normalfont\bfseries}
\theorembodyfont{\normalfont\itshape}
\theoremseparator{.}
\theoremsymbol{}
\newtheorem{theorem}{Theorem}[section]
\newtheorem{lemma}[theorem]{Lemma}

\newtheorem{proposition}[theorem]{Proposition}
\newtheorem{definition}[theorem]{Definition}

\theoremheaderfont{\normalfont\itshape}
\theorembodyfont{\normalfont}

\crefname{hypothesis}{Hypothesis}{Hypotheses}
\crefname{fact}{Fact}{Facts}

\newaliascnt{assumption}{theorem}
\newtheorem{assumption}{Assumption}
\aliascntresetthe{assumption}
\crefname{assumption}{Assumption}{Assumptions}
\Crefname{assumption}{Assumption}{Assumptions}

\AddToHook{env/lemma/begin}{\crefalias{theorem}{lemma}}
\AddToHook{env/corollary/begin}{\crefalias{theorem}{corollary}}
\AddToHook{env/proposition/begin}{\crefalias{theorem}{proposition}}
\AddToHook{env/definition/begin}{\crefalias{theorem}{definition}}
\AddToHook{env/claim/begin}{\crefalias{theorem}{claim}}
\AddToHook{env/fact/begin}{\crefalias{theorem}{fact}}
\AddToHook{env/remark/begin}{\crefalias{theorem}{remark}}
\AddToHook{env/hypothesis/begin}{\crefalias{theorem}{hypothesis}}

\DeclareMathOperator{\dom}{dom}
\DeclareMathOperator*{\argmin}{arg\,min}
\DeclareMathOperator*{\argmax}{arg\,max}

\newcommand{\R}{\mathbb{R}}
\newcommand{\E}{\mathbb{E}}
\newcommand{\bx}{\mathbf{x}}
\newcommand{\by}{\mathbf{y}}
\newcommand{\bw}{\mathbf{w}}
\newcommand{\bc}{\mathbf{c}}
\newcommand{\bd}{\mathbf{d}}
\newcommand{\be}{\mathbf{e}}
\newcommand{\bz}{\mathbf{z}}
\newcommand{\ba}{\mathbf{a}}
\newcommand{\br}{\mathbf{r}}
\newcommand{\bb}{\mathbf{b}}
\newcommand{\bu}{\mathbf{u}}
\newcommand{\bv}{\mathbf{v}}
\newcommand{\bzero}{\mathbf{0}}
\newcommand{\dist}{{\rm dist}}
\newcommand{\bl}{\boldsymbol\lambda}
\newcommand{\bgamma}{{\boldsymbol\gamma}}
\newcommand{\cL}{\mathcal{L}}
\newcommand{\cO}{\mathcal{O}}
\newcommand{\cX}{\mathcal{X}}
\newcommand{\cY}{\mathcal{Y}}
\newcommand{\cF}{\mathcal{F}}
\newcommand{\cA}{\mathcal{A}}
\newcommand{\cZ}{\mathcal{Z}}
\newcommand{\cW}{\mathcal{W}}
\newcommand{\cV}{\mathcal{V}}
\newcommand{\cB}{\mathcal{B}}
\newcommand{\cH}{\mathcal{H}}
\newcommand{\cU}{\mathcal{U}}
\newcommand{\abs}[1]{\left|#1\right|}
\newcommand{\norm}[1]{\left \|#1\right \|}
\newcommand{\curly}[1]{\left\lbrace #1 \right\rbrace}
\newcommand{\parenthesis}[1]{\left( #1 \right)}
\newcommand{\inpro}[1]{\left\langle#1\right\rangle}
\newcommand{\B}{\mathbb{B}}

\newenvironment{revision}{\color{red}}{\ignorespacesafterend}

\newenvironment{changed}{\color{cyan}}{\ignorespacesafterend}

\newcommand{\cN}{\mathcal{N}}

\newcommand{\cS}{\mathcal{S}}

\newcommand{\bA}{\mathbf{A}}
\newcommand{\bI}{\mathbf{I}}
\newcommand{\bQ}{\mathbf{Q}}
\newcommand{\bS}{\mathbf{S}}

\title{CREAM: A Smoothed Augmented Lagrangian Method for Stochastic
Nonconvex Optimization with Robust Constraints}
\author{Yinbin Han\thanks{Department of Management Science and Engineering,
  Stanford University, Stanford, CA
  (\email{yinbinha@stanford.edu}).}
\and Meisam Razaviyayn\thanks{Daniel J. Epstein Department of Industrial and
  Systems Engineering, University of Southern California, Los Angeles, CA
  (\email{razaviya@usc.edu}).}}
\date{\today}

\begin{document}

\maketitle

\begin{abstract}
Constrained optimization problems are prevalent in operations research and machine learning, such as learning with fairness constraints and risk-constrained decision making. In many applications, the constraints have to be robustly satisfied over an uncertainty set. Each constraint function is then obtained by solving a maximization problem over this set. In this paper, we study stochastic nonconvex optimization with robust constraints. The main difficulty is the nonsmoothness of each constraint function, caused by the non-uniqueness of the maximizer. To address this difficulty, we replace each constraint function by its Moreau envelope. On the resulting smoothed problem, we propose a \underline{c}onstrained \underline{r}obust \underline{e}nvelope \underline{a}ugmented Lagrangian \underline{m}ethod (CREAM) that finds an approximate KKT point of the original problem. The method is double-loop. The outer loop updates the multiplier and the penalty parameter, while the inner loop computes an approximate stationary point of the smoothed augmented Lagrangian. Specifically, the inner loop combines a proximal gradient method for the stationary point with a minimax subroutine that computes an approximate Moreau envelope and its gradient. Consequently, in the deterministic setting, a perturbation analysis of the proximal gradient method yields a total gradient complexity of $\widetilde{\cO}(\epsilon^{-4})$ in the strongly concave case and $\widetilde{\cO}(\epsilon^{-7})$ in the concave-only case. Furthermore, in the stochastic setting, a stability property of the approximate minimax solution enables variance reduction, and the total sample complexity becomes $\widetilde{\cO}(\epsilon^{-9})$ and $\widetilde{\cO}(\epsilon^{-14})$ in the two cases, respectively.
\end{abstract}

\allowdisplaybreaks

\section{Introduction}
A wide range of machine learning applications involve optimization problems subject to various constraints, including precision and recall~\cite{eban2017scalable,narasimhan2019optimizing,kumar2021implicit,li2021rate,yang2022optimizing}, fairness constraints~\cite{narasimhan2018learning,zafar2019fairness,zafar2017fairness,curtis2024fair}, quantification~\cite{esuli2015optimizing,gao2015tweet}, and churn constraints~\cite{goh2016satisfying}. These problems can be formulated as (nonconvex) constrained optimization problems of the form
\begin{equation}
    \min_{\bx} \;\; f_0(\bx)  \quad \quad
        \text{\rm s.t.} \quad  c_j(\bx) = (\textrm{or}\leq ) \; 0, \quad \forall j=1,\ldots, K.
    \label{eq:intro-problem}
\end{equation}
Presence of constraints in such a problem typically hinders the use of standard first-order methods such as Adam~\cite{adam2014method} or SGD, while other challenges make solving the problem even harder. In particular, in many applications (such as defense against adversarial attacks or having robust performance under distribution shifts~\cite{baharlouei2023improving,baharlouei2023f}), there are uncertainties in the parameters of the problem. Therefore, naturally, \textit{the constraints need to be robustly satisfied}, or in other words, they become semi-infinite-type constraints~\cite{robey2021adversarial}. More specifically, the constraint function $c_j(\cdot)$ can be written as
\begin{align}
    c_j(\bx)  = \max_{\by \in \cY_j} \; \phi_j (\bx,\by), \;\;\forall j=1,\ldots, K. \label{eq:intro-robust-constraint}
\end{align}
Such a constraint makes problem~\eqref{eq:intro-problem} even more challenging since even evaluating feasibility of a given point~$\bx$ requires solving an optimization problem in variable~$\by$.  However, this formulation
captures a wide range of machine learning applications, including empirical risk minimization with fairness constraints~\cite{donini2018empirical}, robust policy optimization in reinforcement learning~\cite{rahman2022robust}, distributionally robust constraints~\cite{sagawa2020distributionally,duchi2021learning}, and conditional value-at-risk constraints~\cite{rockafellar2006generalized,chow2017risk}. At the same time, it represents a special case of nonconvex optimization with nonconvex and nonsmooth \mbox{functional constraints}.

In this paper, we consider the stochastic nonconvex robust constrained problem:
\begin{equation}
 \begin{gathered}
 \min_{\bx\in\R^{d}}
 \left\{ f_0(\bx)\coloneqq g(\bx)+h(\bx)
 \quad\text{\rm s.t.}\quad
 c_j(\bx)=0,\ j\in[K] \right\},\\
 \text{with}\quad
 g(\bx)\coloneqq\E\!\left[G_0(\bx;\xi_0)\right],\quad
 c_j(\bx)\coloneqq\max_{\by_j\in\cY_j}
 \phi_j(\bx,\by_j),\quad
 \phi_j(\bx,\by_j)\coloneqq
 \E\!\left[C_j(\bx,\by_j;\xi_j)\right].
 \end{gathered}
 \label{eq:problem}
\end{equation}
Here, $g\colon\R^{d}\to\R$ is the expectation of a function $G_0(\cdot;\xi_0)\colon\R^{d}\to\R$ over a random variable $\xi_0$, and is smooth but possibly nonconvex. The function $h\colon\R^{d}\to\R\cup\{+\infty\}$ is closed and convex, possibly nonsmooth, with compact effective domain $\cX\coloneqq\dom h$. For each $j\in[K]$, the function $c_j\colon\R^{d}\to\R$ is the maximum of $\phi_j(\bx,\cdot)$ over a convex compact uncertainty set $\cY_j\subseteq\R^{d_j}$. The function $\phi_j\colon\R^{d}\times\R^{d_j}\to\R$ is the expectation of a function $C_j(\cdot,\cdot;\xi_j)\colon\R^{d}\times\R^{d_j}\to\R$ over a random variable $\xi_j$, and is smooth and concave in $\by_j$, but possibly nonconvex in $\bx$. The random variables $\xi_0,\xi_1,\dots,\xi_K$ are assumed to be independent.

Although we state \eqref{eq:problem} with equality constraints only, an inequality constraint $c_j(\bx)\le 0$ is included by absorbing a slack variable $s_j \geq 0$ into the maximization with the constraint function $\max_{\by_j\in\cY_j}\{\phi_j(\bx,\by_j)+s_j\}$. Note that accessing $c_j(\cdot)$ requires solving a maximization problem over $\cY_j$, and hence verifying feasibility of a given $\bx \in \R^d$ is computationally expensive. Moreover, this maximization problem may admit multiple solutions when $\phi_j(\bx,\by_j)$ is concave-only in $\by_j$. Consequently, $c_j(\cdot)$ is nonsmooth in general, and standard first-order methods developed for smooth constrained optimization are not applicable to \eqref{eq:problem}. To address this issue, we replace each $c_j(\cdot)$ in \eqref{eq:problem} by its Moreau envelope, which is continuously differentiable for a suitable smoothing parameter. In \Cref{sec:imeal}, we will develop a \underline{c}onstrained \underline{r}obust \underline{e}nvelope \underline{a}ugmented Lagrangian \underline{m}ethod (CREAM) for the resulting surrogate problem, and link its solutions back to the original problem~\eqref{eq:problem}.

\subsection{Our work and main contributions}
We study the stochastic nonconvex optimization problem \eqref{eq:problem} with robust constraints. Specifically, each constraint function is the maximum of a smooth function over a uncertainty set. Verifying feasibility of a given point therefore requires solving a maximization problem. Moreover, the maximizer is not unique when $\phi_j(\bx,\cdot)$ is concave-only, and each constraint function is nonsmooth in general. We propose a constrained robust envelope augmented Lagrangian (CREAM) method for \eqref{eq:problem}. The method replaces each constraint function in the augmented Lagrangian by its Moreau envelope. This leads to a smoothed augmented Lagrangian apart from the convex component $h(\cdot)$. 

We propose a new notion of an approximate KKT point, which measures stationarity through the smoothed Lagrangian. Every such point satisfies a Goldstein stationarity condition for \eqref{eq:problem}. As the smoothing parameters vanish, this condition recovers the classical KKT condition in the Clarke subdifferential. Each iteration of CREAM (\Cref{alg:imeal}) consists of two parts. The first part computes an approximate stationary point of the smoothed augmented Lagrangian at the current multiplier. The second part updates the multiplier and increases the penalty parameter. \Cref{thm:outer} establishes the outer iteration complexity of CREAM under a regularity condition (see \Cref{ass:regularity}). To find such a stationary point, we develop two subroutines that combine proximal gradient methods with minimax optimization, one for the deterministic setting (\Cref{alg:ipg}) and one for the stochastic setting (\Cref{alg:ipstorm}). Notably, the Moreau envelope and its gradient are not accessible. We therefore solve the minimax problem \eqref{eq:moreau-minimax} to obtain an approximation to them. For the deterministic setting, \Cref{thm:ipg} accounts for the perturbation from the approximation error and establishes the inner iteration complexity. Combining with the complexity of the minimax subroutine \cite{lin2020near}, \Cref{thm:det-overall} gives the total gradient complexity of finding an $(\epsilon,\epsilon)$-KKT point, $\widetilde{\cO}(\epsilon^{-4})$ in the strongly concave case and $\widetilde{\cO}(\epsilon^{-7})$ in the concave-only case.

For the stochastic setting, we take PStorm \cite{xu2023momentum} as the backbone of the subroutine. Compared with the deterministic setting, the analysis must handle the bias from the inexact solution of the minimax problem \eqref{eq:moreau-minimax} together with the variance from the stochastic oracles. A direct perturbation analysis lets the bias accumulate across the inner iterations, which degrades the overall complexity. Two ingredients avoid this accumulation. First, \Cref{lem:out-stab} bounds the change of the approximate minimax solution over two consecutive inner iterations. This bound allows us to apply the variance reduction technique to the gradient estimator. Second, we track the bias as a separate term in the recursion for the gradient estimation error. Following this route, \Cref{thm:ipstorm} establishes the inner iteration complexity of the inexact PStorm method (\Cref{alg:ipstorm}). Together with the stochastic minimax subroutine \cite{lan2026novel}, \Cref{thm:stoch-overall} provides the total sample complexity, $\widetilde{\cO}(\epsilon^{-9})$ in the strongly concave case and $\widetilde{\cO}(\epsilon^{-14})$ in the concave-only case.

\subsection{Literature review}
	Our work is related to a few lines of literature.

	\underline{Proximal augmented Lagrangian method.} Lagrangian and augmented Lagrangian methods are classical tools for constrained optimization \citep{hestenes1969multiplier,powell1969method,rockafellar1974augmented,bertsekas1982constrained}, and their iteration complexity on nonconvex problems has been studied extensively \citep{hajinezhad2019perturbed,wang2019global,sahin2019inexact,xie2021complexity,li2021rate,li2021augmented,zhang2022global,zhang2022iteration,kong2023iteration-MathOR,kong2023iteration-SIOPT,boob2023stochastic,alacaoglu2024complexity,zhu2024first,li2024stochastic,liu2025near,dahal2023damped}. For problems whose objective or constraint functions are nonsmooth, a common strategy applies the smoothing to the Lagrangian or the augmented Lagrangian function itself, either through a proximal regularization \citep{rockafellar1976augmented,zhang2020proximal,melo2020iteration,pu2024smoothed} or through its Moreau envelope \citep{rockafellar1998variational,drusvyatskiy2019efficiency,davis2019stochastic,planiden2019proximal,zeng2022moreau,huang2025inexact,huang2025stochastic}. By comparison, our approach applies the smoothing to each constraint function alone, which yields a new smoothed augmented Lagrangian. Such a smoothing strategy requires solving a minimax subproblem for each constraint, which introduces a bias in both the Moreau envelope and its gradient. Controlling the accumulation of this bias is the main difficulty in the stochastic setting.

	\underline{Minimax optimization.} Minimax optimization has received considerable attention in recent years, and the complexity of first-order methods has been established under various convexity and concavity assumptions \citep{auslender2009projected,liang2019interaction,nouiehed2019solving,lin2020near,yang2020catalyst,yang2020global,lu2020hybrid,razaviyayn2020nonconvex,ostrovskii2021efficient,yan2020optimal,zhang2020single,li2021complexity,zhang2021complexity,yang2022faster,yang2022nest,li2023tiada,boct2023alternating,xu2023unified,zhao2024primal,lin2025two,lu2025first,li2025nonsmooth,lan2026novel,li2026smoothing,zheng2026last,dong2026obtaining,wu2026lower,zhang2026tight}. Our subproblem \eqref{eq:moreau-minimax} falls in the strongly convex--concave class, and we invoke an accelerated method \citep{lin2020near} in the deterministic setting and a stochastic method \citep{lan2026novel} in the stochastic setting as subroutines. Beyond the accuracy these subroutines provide, our analysis also needs a stability property of their approximate solutions, which is not available in the existing literature and is therefore established separately in \Cref{lem:out-stab}.

	\underline{Other approaches to constrained optimization.} Beyond Lagrangian-based methods, first-order methods for functional constrained problems include penalty methods \citep{kong2019complexity,kong2020efficient,lin2022complexity,yang2025single,liu2025single,zuo2026first}, switching subgradient schemes \citep{polyak1967switching,ma2020quadratically,huang2023oracle}, level-set methods \citep{lin2020parameter,boob2024level}, and sequential quadratic programming under stochastic oracles \citep{berahas2021sequential,berahas2022adaptive,curtis2021inexact,curtis2024worst}. Most of these works assume access to the constraint function and its gradient, whereas each constraint in \eqref{eq:problem} is a pointwise maximum accessible only through an inner maximization. Although related semi-infinite and robust formulations have been partially studied \citep{bental2009robust,yao2023deterministic,melcher2025semiinfinite,postek2025first,oustry2025convex,thilakasiri2026first,xu2026first}, the complexity of the stochastic setting in \eqref{eq:problem} remains open.

\subsection{Notation}
Let $[K]\coloneqq\{1,\dots,K\}$. We denote by $\norm{\cdot}$ the Euclidean norm of a vector and the spectral norm of a matrix, by $\langle\cdot,\cdot\rangle$ the Euclidean inner product, and by $\top$ the transpose. For $\bx\in\R^d$ and a set $\cS\subseteq\R^d$, let $\dist(\bx,\cS)\coloneqq\inf_{\bz\in\cS}\norm{\bx-\bz}$, and let $\mathrm{Conv}\,\cS$ denote the convex hull of $\cS$. For a closed convex set $\cX$, $\delta_{\cX}(\cdot)$ denotes its indicator function and $\cN_{\cX}(\bx)$ its normal cone at $\bx\in\cX$. For a function $f\colon\R^d\to\R\cup\{+\infty\}$, $\dom f$ denotes its effective domain and $\partial f(\cdot)$ its Clarke subdifferential, which coincides with the convex subdifferential if $f(\cdot)$ is convex. The function $f(\cdot)$ is $\rho$-weakly convex if $f(\cdot)+\frac{\rho}{2}\norm{\cdot}^2$ is convex. Let $(\Omega,\mathcal{F},\mathbb{P})$ be the probability space on which all random variables in this paper are defined, and denote by $\E[\cdot]$ the expectation with respect to $\mathbb{P}$.

\section{The CREAM method and its outer iteration complexity}\label{sec:imeal}
A popular approach for solving constrained optimization problems is the augmented Lagrangian (AL) method. The AL function of \eqref{eq:problem} is defined as
\begin{equation}
 \cL_\beta(\bx,\bl)\coloneqq f_0(\bx)+\sum_{j=1}^K\lambda_j c_j(\bx)+\frac{\beta}{2}\sum_{j=1}^K\abs{c_j(\bx)}^2,
 \label{eq:AL}
\end{equation}
where $\bl=(\lambda_1,\dots,\lambda_K)^\top\in\R^K$ is the multiplier vector and $\beta>0$ is the penalty parameter. The quadratic penalty in \eqref{eq:AL} augments the classical Lagrangian and enforces approximate feasibility as $\beta$ increases \cite{rockafellar1974augmented,bertsekas1982constrained}. However, both the multiplier term and the quadratic penalty in \eqref{eq:AL} are nonsmooth in general, since each $c_j(\cdot)$ is nonsmooth. A direct remedy is to smooth $\cL_\beta(\cdot,\bl)$ itself for each $\bl \in \R^K$, either through a proximal regularization or through its Moreau envelope \cite{rockafellar1976augmented,kong2019complexity,melo2020iteration,zhang2020proximal,zeng2022moreau,pu2024smoothed}. Unfortunately, evaluating such a smoothed function requires solving a quadratically regularized minimization whose objective contains the squared maxima $\abs{\max_{\by_j\in\cY_j}\phi_j(\cdot,\by_j)}^2$. Consequently, this minimization of a squared maximum is expensive to solve.

Instead of regularizing $\cL_\beta(\cdot,\bl)$ as a whole, we smooth it constraint by constraint and propose to replace each constraint $c_j(\cdot)$ in \eqref{eq:AL} by its Moreau envelope
\begin{equation}
 c_j^{\gamma_j}(\bx)\coloneqq\min_{\bw_j\in\R^d}
 \left\{c_j(\bw_j)+\frac{1}{2\gamma_j}\norm{\bw_j-\bx}^2\right\},
 \label{eq:moreau}
\end{equation}
where $\gamma_j>0$ is the smoothing parameter. We make the following assumption on the smoothness of $\phi_j(\cdot,\cdot)$.
\begin{assumption}\label{ass:smooth}
For each $j\in[K]$, the function $\phi_j(\cdot,\cdot)$ is $\rho_j$-smooth, i.e.,
\begin{equation*}
 \norm{\nabla\phi_j(\bx,\by_j)-\nabla\phi_j(\bx',\by_j')}
 \le\rho_j\norm{(\bx-\bx',\by_j-\by_j')},
 \qquad \forall \bx,\bx'\in\R^d,\ \by_j,\by_j'\in\R^{d_j}.
\end{equation*}
\end{assumption}

\Cref{ass:smooth} imposes smoothness at the population level, which reduces to the usual smoothness condition when $C_j(\cdot,\cdot;\xi_j)=\phi_j(\cdot, \cdot)$ is deterministic. Consequently, each $c_j(\cdot)$ is $\rho_j$-weakly convex \cite[Lemma 6]{lin2025two}, and the Moreau envelope \eqref{eq:moreau} is well defined and continuously differentiable for every $\gamma_j\in(0,\rho_j^{-1})$ \cite[Lemma 2.2]{davis2019stochastic}, with gradient
\begin{equation*}
 \nabla c_j^{\gamma_j}(\bx)=\gamma_j^{-1}\left(\bx-\bw_j^*(\bx)\right),
 \qquad
 \bw_j^*(\bx)\coloneqq\argmin_{\bw_j\in\R^d}
 \left\{c_j(\bw_j)+\frac{1}{2\gamma_j}\norm{\bw_j-\bx}^2\right\}.
\end{equation*}
Moreover, evaluating \eqref{eq:moreau} amounts to solving the following minimax optimization problem:
\begin{equation}
 \min_{\bw_j\in\R^d}\max_{\by_j\in\cY_j}
 \left\{\phi_j(\bw_j,\by_j)+\frac{1}{2\gamma_j}\norm{\bw_j-\bx}^2\right\},
 \label{eq:moreau-minimax}
\end{equation}
which is strongly convex in $\bw_j$ and concave in $\by_j$. Later, we will apply efficient first-order algorithms \cite{lin2020near,lan2026novel} to solve such strongly convex--concave problems in \Cref{sec:det,sec:stoch}.

With \eqref{eq:moreau}, we define the smoothed augmented Lagrangian as
\begin{equation}
 \cL_\beta^{\bgamma}(\bx,\bl)\coloneqq f_0(\bx)+\sum_{j=1}^K\lambda_j c_j^{\gamma_j}(\bx)
 +\frac{\beta}{2}\sum_{j=1}^K\abs{c_j^{\gamma_j}(\bx)}^2,
 \label{eq:MEAL}
\end{equation}
where $\bgamma=(\gamma_1,\dots,\gamma_K)^\top \in \R^K$ collects the smoothing parameters with $\gamma_j\in(0,\rho_j^{-1})$ for each $j\in[K]$. Compared with \eqref{eq:AL}, we replace each $c_j(\cdot)$ with $c_j^{\gamma_j}(\cdot)$, and consequently, $\cL_\beta^{\bgamma}(\cdot,\bl)$ is smooth apart from the convex component $h(\cdot)$, and proximal gradient methods are applicable to \eqref{eq:MEAL}. Denote by $\bc^{\bgamma}(\bx)\coloneqq(c_1^{\gamma_1}(\bx),\dots,c_K^{\gamma_K}(\bx))^\top$ the vector of Moreau envelopes. We present our CREAM method in \Cref{alg:imeal}.
Our method alternates between an approximate minimization of $\cL_{\beta_t}^{\bgamma}(\cdot,\bl^t)$ and an update of the multiplier vector. The penalty parameter $\beta_t$ is increased geometrically to enforce feasibility;~see \Cref{thm:outer}. In each iteration, the subroutine is required to return an approximate stationary point $\bx^{t+1}$ for $\cL_{\beta_t}^{\bgamma}(\cdot,\bl^t)$ in expectation conditioned on $\bl^t$. Later, we will employ an inexact proximal gradient method in \Cref{sec:det} for the deterministic setting, and an inexact PStorm method \cite{xu2023momentum} in \Cref{sec:stoch} for the stochastic setting. In the classical augmented Lagrangian method, the multiplier is updated by $\bl^{t+1}=\bl^t+\beta_t\bc^{\bgamma}(\bx^{t+1})$, where the penalty parameter serves as the dual step size. Since each $c_j^{\gamma_j}(\bx^{t+1})$ is the optimal value of \eqref{eq:moreau-minimax}, whose objective contains the expectation $\phi_j(\cdot,\cdot)$, the vector $\bc^{\bgamma}(\bx^{t+1})$ is not computable exactly. Consequently, we replace it with the estimate $\tilde{\bc}^{\bgamma}(\bx^{t+1})$. One way to construct such an estimate is
\begin{equation*}
 \tilde{c}_j^{\gamma_j}(\bx^{t+1})
 =\frac{1}{M_j^t}\sum_{i=1}^{M_j^t}C_j(\bw_j^{t+1},\by_j^{t+1};\xi_{j,i}^t)
 +\frac{1}{2\gamma_j}\norm{\bw_j^{t+1}-\bx^{t+1}}^2,
\end{equation*}
where $\{\xi_{j,i}^t\}_{i=1}^{M_j^t}$ are i.i.d.\ samples of $\xi_j$ and $(\bw_j^{t+1},\by_j^{t+1})$ is the approximate solution of \eqref{eq:moreau-minimax} at $\bx^{t+1}$. The step size is further clipped at $\eta_t/\norm{\tilde{\bc}^{\bgamma}(\bx^{t+1})}$, which bounds each increment by $\eta_t$. Consequently, $\norm{\bl^t}$ grows at most linearly in $t$, a property used in the proof of \Cref{thm:outer}.

\begin{algorithm}[t]
\caption{Constrained Robust Envelope Augmented Lagrangian Method (CREAM)}
\label{alg:imeal}
\begin{algorithmic}[1]
\STATE {\bf Input:} tolerance $\epsilon_{\cL}>0$, $\bl^0=\bzero$, $\beta_0>0$, $\sigma>1$, a sequence $\{\eta_t\}_{t=0}^T$, and $\bgamma$ with $\gamma_j\in(0,\rho_j^{-1})$.
\FOR{$t=0,1,\dots,T$}
\STATE Set $\beta_t=\beta_0\sigma^t$.
\STATE \label{line:inner} Obtain $\bx^{t+1}$ by a subroutine such that
 $\E\!\left[\dist(\bzero,\partial_{\bx}\cL_{\beta_t}^{\bgamma}(\bx^{t+1},\bl^t))^2\mid\bl^t\right]\le\epsilon_{\cL}^2$.
\STATE Obtain an estimate $\tilde{\bc}^{\bgamma}(\bx^{t+1})$ of $\bc^{\bgamma}(\bx^{t+1})$.
\STATE \label{line:dual} Update the multiplier by
 $\bl^{t+1}=\bl^t+\min\left\{\beta_t,\dfrac{\eta_t}{\norm{\tilde{\bc}^{\bgamma}(\bx^{t+1})}}\right\}\tilde{\bc}^{\bgamma}(\bx^{t+1})$.
\ENDFOR
\STATE {\bf Output:} $(\bx^{T+1},\bl^{T+1})$.
\end{algorithmic}
\end{algorithm}

To quantify optimality for \eqref{eq:problem}, we measure stationarity through the Lagrangian of the surrogate problem that replaces each $c_j(\cdot)$ in \eqref{eq:problem} with $c_j^{\gamma_j}(\cdot)$. Denote this smoothed Lagrangian by $\cL^{\bgamma}\colon\R^d\times\R^K\to\R\cup\{+\infty\}$,
\begin{equation*}
 \cL^{\bgamma}(\bx,\bl)\coloneqq f_0(\bx)+\sum_{j=1}^K\lambda_j c_j^{\gamma_j}(\bx).
\end{equation*}
By \eqref{eq:MEAL}, $\cL_\beta^{\bgamma}(\bx,\bl)=\cL^{\bgamma}(\bx,\bl)+\frac{\beta}{2}\norm{\bc^{\bgamma}(\bx)}^2$. Denote $\bc(\bx)\coloneqq(c_1(\bx),\dots,c_K(\bx))^\top$. We propose the following notion of an approximate KKT point for \eqref{eq:problem}.

\begin{definition}[$(\epsilon_c, \epsilon_\cL)$-KKT-point in expectation]\label{def:kkt}
Given $\epsilon_c,\epsilon_{\cL}>0$ and $\gamma_j\in(0,\rho_j^{-1})$ for each $j\in[K]$, a random vector $\bx \in\R^d $ is called an $(\epsilon_c,\epsilon_{\cL})$-KKT point in expectation to \eqref{eq:problem} if there is a random vector $\bl \in \R^K$ such that
\begin{equation}
 \E[\norm{\bc(\bx)}^2]\le\epsilon_c^2,
 \qquad
 \E[\dist^2\!\left(\bzero,\partial_{\bx}\cL^{\bgamma}(\bx,\bl)\right)]\le\epsilon_{\cL}^2.
 \label{eq:kkt}
\end{equation}

\end{definition}

\Cref{def:kkt} measures feasibility through the original constraints $\bc(\cdot)$ and stationarity through the smoothed Lagrangian $\cL^{\bgamma}(\cdot,\cdot)$. This stationarity also implies an approximate stationarity condition for \eqref{eq:problem}, since each $\nabla c_j^{\gamma_j}(\bx)$ is a subgradient of $c_j(\cdot)$ at a point near $\bx$. By the first-order condition of \eqref{eq:moreau}, $\nabla c_j^{\gamma_j}(\bx)\in\partial c_j(\bw_j^*(\bx))$, and $\norm{\bw_j^*(\bx)-\bx}=\gamma_j\norm{\nabla c_j^{\gamma_j}(\bx)}\le\gamma_jB_j/(1-\gamma_j\rho_j)$ by \eqref{eq:jacobian-bound}. It follows that every $\bx \in \cX$ with $\dist(\bzero,\partial_{\bx}\cL^{\bgamma}(\bx,\bl))\le\epsilon_{\cL}$ satisfies
\begin{equation*}
 \dist\!\left(\bzero,\ \nabla g(\bx)+\partial h(\bx)
 +\sum_{j=1}^K\lambda_j\!\!\bigcup_{\norm{\bz-\bx}\le\delta}\!\!\partial c_j(\bz)\right)
 \le\epsilon_{\cL},
 \qquad \delta\coloneqq\max_{j\in[K]}\frac{\gamma_jB_j}{1-\gamma_j\rho_j},
\end{equation*}
which is (a stronger notion of) Goldstein stationarity condition for \eqref{eq:problem} \cite[Definition 2]{grimmer2025goldstein}. As $\gamma_j\to0$ for each $j\in[K]$, $\delta\to0$ and the union over $\norm{\bz-\bx}\le\delta$ collapses to $\partial c_j(\bx)$, recovering the stationarity condition of \eqref{eq:problem} in the Clarke subdifferential.
Line~\ref{line:inner} of \Cref{alg:imeal} controls only the stationarity of $\cL_{\beta_t}^{\bgamma}(\cdot,\bl^t)$. However, \Cref{def:kkt} also requires feasibility. Similar to \cite{li2024stochastic}, we impose a regularity condition, which ensures that a near-stationary point of $\cL_{\beta_t}^{\bgamma}(\cdot,\bl^t)$ is near feasible when $\beta_t$ is large. Let $J_{\bc^{\bgamma}}\colon\R^d\to\R^{K\times d}$ denote the Jacobian of $\bc^{\bgamma}$.

\begin{assumption}[Regularity condition]\label{ass:regularity}
For each $t\ge1$, there are constants $\nu_t>0$ and $\theta_t\geq 1/2$ such that
\begin{equation*}
 \nu_t\norm{\bc^{\bgamma}(\bx^t)}^{2\theta_t}
 \le\dist\!\left(-J_{\bc^{\bgamma}}(\bx^t)^\top\bc^{\bgamma}(\bx^t),\frac{\partial h(\bx^t)}{\beta_{t-1}}\right)
\end{equation*}
holds almost surely. Moreover, we assume that $\{(\nu_t,\theta_t)\}_{t\ge1}$ is non-degenerate, i.e., $\nu_t\ge\nu$ and $\theta_t\le\theta$ for some $\nu>0$ and $\theta\in[1/2,\infty)$.
\end{assumption}

To interpret \Cref{ass:regularity}, let $\Phi(\cdot)\coloneqq\frac{1}{2}\norm{\bc^{\bgamma}(\cdot)}^2$. Since $\nabla\Phi(\bx)=J_{\bc^{\bgamma}}(\bx)^\top\bc^{\bgamma}(\bx)$, \Cref{ass:regularity} becomes the \L ojasiewicz-type gradient inequality
\begin{equation*}
 \dist\!\left(-\nabla\Phi(\bx^t),\frac{\partial h(\bx^t)}{\beta_{t-1}}\right)
 \ge\nu_t\left(2\Phi(\bx^t)\right)^{\theta_t}.
\end{equation*}
When $h(\cdot)=\delta_{\cX}(\cdot)$ the indicator function over $ \cX $, we have $\partial h(\bx^t)=\cN_{\cX}(\bx^t)$. Thus, $(\nu_t,\theta_t)=(\bar\nu,1/2)$ whenever
\begin{equation*}
 \dist\!\left(-J_{\bc^{\bgamma}}(\bx^t)^\top\bc^{\bgamma}(\bx^t)/
 \norm{\bc^{\bgamma}(\bx^t)},\cN_{\cX}(\bx^t)\right)
 \ge\bar\nu>0.
\end{equation*}
We remark that the condition $\theta_t\ge1/2$ is only used in the stochastic setting to guarantee that $\bc^{\bgamma}(\bx^t)$ has the second moment. In the deterministic setting, any $\theta_t>0$ is sufficient for the subsequent convergence analysis. We discuss a few examples satisfying \Cref{ass:regularity} in \Cref{sec:examples}.

Since $g(\cdot)$ is smooth and domain $\cX$ is compact, there exists a constant $B_g >0 $ such that $\max_{\bx\in\cX}\norm{\nabla g(\bx)} \leq B_g$. Similarly, there are constants $B_j^0>0$ and $B_j>0$ such that $\max_{\bx\in\cX,\ \by_j\in\cY_j}\abs{\phi_j(\bx,\by_j)}\le B_j^0$ and $\max_{\bx\in\cX,\ \by_j\in\cY_j}\norm{\nabla_{\bx}\phi_j(\bx,\by_j)}\le B_j$ for each $j\in[K]$. By Danskin's theorem, the subdifferential of $c_j(\cdot)$ is
\begin{equation*}
 \partial c_j(\bx)=\mathrm{Conv}\left\{\nabla_{\bx}\phi_j(\bx,\by_j):
 \by_j\in\argmax_{\by_j'\in\cY_j}\phi_j(\bx,\by_j')\right\}.
\end{equation*}
It follows $c_j(\cdot)$ is $B_j$-Lipschitz on $\cX$ and $\dist(\bzero,\partial c_j(\bx))\le B_j$ for each $\bx\in\cX$. As an immediate consequence of \cite[Lemma 4]{chen2025set}, it holds that
\begin{equation}
 \norm{\nabla c_j^{\gamma_j}(\bx)}\le\frac{B_j}{1-\gamma_j\rho_j},
 \qquad
 \norm{J_{\bc^{\bgamma}}(\bx)}\le B_J\coloneqq\left(\sum_{j=1}^K\frac{B_j^2}{(1-\gamma_j\rho_j)^2}\right)^{1/2}, \; \forall \bx\in\cX.
 \label{eq:jacobian-bound}
\end{equation}
Define $W_{-1}\colon[-e^{-1},0)\to(-\infty,-1]$ as the inverse of the mapping $w\mapsto we^w$ restricted to $(-\infty,-1]$. The next result establishes the iteration complexity of \Cref{alg:imeal}.

\begin{theorem}[Outer iteration complexity]\label{thm:outer}
Let \Cref{ass:smooth,ass:regularity} hold and let $\epsilon_c,\epsilon_{\cL}\in(0,1]$. Set $\eta_t=\eta$ for all $t\ge0$, where $\eta>0$ satisfies $\sqrt6\,B_J\eta/(\nu\beta_0(\epsilon_c/2)^{2\theta})\ge\max\{8/\ln\sigma,\,e\ln\sigma\}$, and choose $\gamma_j\le\min\{1/(2\rho_j),\,\epsilon_c/(2B_j^2\sqrt K)\}$ for each $j\in[K]$. Then $\bx^{T+1}$ from \Cref{alg:imeal} is an $(\epsilon_c,\epsilon_{\cL})$-KKT point in expectation of \Cref{def:kkt} where
\begin{equation}
 T=\max\left\{
 \left\lceil\log_\sigma\frac{\sqrt6\sqrt{\epsilon_{\cL}^2+B_g^2}}{\nu\beta_0(\epsilon_c/2)^{2\theta}}\right\rceil,\
 \left\lceil-\frac{1}{\ln\sigma}W_{-1}\!\left(-\frac{\nu\beta_0(\epsilon_c/2)^{2\theta}\ln\sigma}{\sqrt6\,B_J\eta}\right)\right\rceil
 \right\}.
 \label{eq:outer-T}
\end{equation}
\end{theorem}

Given the subroutine precision required in Line~\ref{line:inner} of \Cref{alg:imeal}, \Cref{thm:outer} provides the iteration complexity $T=\cO\!\left(\log_\sigma\frac{1}{\nu\epsilon_c^{2\theta}}\right)$ for convergence to an $(\epsilon_c,\epsilon_{\cL})$-KKT point in expectation. In \Cref{sec:det,sec:stoch}, we show that this precision is attained, in the deterministic and stochastic settings respectively. We provide here a sketch of the proof of \Cref{thm:outer} and defer the full proof to \Cref{sec:proof-outer}. The stationarity condition follows immediately from Line~\ref{line:inner} and Line~\ref{line:dual}. To establish the feasibility condition, we note that \Cref{ass:regularity} converts near-stationarity of $\cL_{\beta_t}^{\bgamma}(\cdot,\bl^t)$ in Line~\ref{line:inner} into an upper bound on $\norm{\bc^{\bgamma}(\bx^{t+1})}$. The clipping in Line~\ref{line:dual} regulates the multipliers to grow at most linearly, whereas the penalty $\beta_t$ grows geometrically. The two growth rates together drive $\E[\norm{\bc^{\bgamma}(\bx^{T+1})}^2]$ to near zero. The error introduced by the smoothing is controlled by the choice of~$\gamma_j$.

\section{Deterministic subroutine and overall complexity}\label{sec:det}
To illustrate the idea, we begin with the deterministic case, in which $G_0(\cdot;\xi_0)=g(\cdot)$ and $C_j(\cdot,\cdot;\xi_j)=\phi_j(\cdot,\cdot)$ for each $j\in[K]$. Problem \eqref{eq:problem} then reduces to
\begin{equation}
 \min_{\bx\in\R^{d}}\left\{f_0(\bx)\coloneqq g(\bx)+h(\bx)\quad\text{\rm s.t.}\quad c_j(\bx)=0,\ j\in[K]\right\}\quad\text{with}\quad c_j(\bx)=\max_{\by_j\in\cY_j}\phi_j(\bx,\by_j).
 \label{eq:problem-det}
\end{equation}
In \Cref{sec:ipg}, we apply a proximal gradient method to solve the subproblem in Line~\ref{line:inner} of
\Cref{alg:imeal}. However, the gradient $\nabla_\bx\cL_{\beta_t}^{\bgamma}(\bx,\bl^t)$ requires both the value
$c_j^{\gamma_j}(\bx)$ and the gradient $\nabla c_j^{\gamma_j}(\bx)=\gamma_j^{-1}(\bx-\bw_j^*(\bx))$,
both of which are determined by an exact solution $(\bw_j^*(\bx), \by_j^*(\bx))$ of \eqref{eq:moreau-minimax}. To mitigate this
issue, we replace the exact solution by an approximate solution $(\bw_j,\by_j)\in\R^d\times\cY_j$, computed in \Cref{sec:minimax} by a minimax optimization algorithm, and construct an inexact gradient from this pair.
Finally, we analyze the overall complexity in \Cref{sec:det-overall} by combining the outer
iteration complexity with the costs of the inexact proximal gradient method and the minimax
algorithm.

\subsection{Inexact proximal gradient method}\label{sec:ipg}
Given $\bx\in\R^d$, let $\psi_j^{\bx}\colon\R^d\times\R^{d_j}\to\R$ be defined as
\begin{align*}
 \psi_j^{\bx}(\bw_j,\by_j)\coloneqq\phi_j(\bw_j,\by_j)+\frac{1}{2\gamma_j}\norm{\bw_j-\bx}^2.
\end{align*}
It follows immediately that $c_j^{\gamma_j}(\bx)=\min_{\bw_j\in\R^d}\max_{\by_j\in\cY_j}\psi_j^{\bx}(\bw_j,\by_j)$ by \eqref{eq:moreau-minimax}. Since $\phi_j(\cdot,\by_j)$ is $\rho_j$-weakly convex and $\gamma_j\in(0,\rho_j^{-1})$, the mapping $\psi_j^{\bx}(\cdot,\by_j)$ is $\mu_{w,j}$-strongly convex with $\mu_{w,j}\coloneqq\gamma_j^{-1}-\rho_j$. To proceed, let $F_t\colon\R^d\to\R$ be given by
\begin{align*}
 F_t(\bx)\coloneqq g(\bx)+\sum_{j=1}^K\lambda_j^tc_j^{\gamma_j}(\bx)
 +\frac{\beta_t}{2}\sum_{j=1}^K\abs{c_j^{\gamma_j}(\bx)}^2.
\end{align*}
It follows that $\cL_{\beta_t}^{\bgamma}(\cdot,\bl^t)=F_t(\cdot)+h(\cdot)$, where $F_t(\cdot)$ is smooth and $h(\cdot)$ is convex. Let $L_g >0$ denote the smoothness parameter of $g(\cdot)$, i.e.,
\begin{align*}
 \norm{\nabla g(\bx)-\nabla g(\bx')}\le L_g\norm{\bx-\bx'},
 \qquad \forall \bx,\bx'\in\cX,
\end{align*}
and let $\bar B_j\coloneqq\sup_{\bx\in\cX}\abs{c_j^{\gamma_j}(\bx)}$. If
$\gamma_j\le1/(2\rho_j)$, then $\dist(\bzero,\partial c_j(\bx))\le B_j$ on $\cX$ and \cite[Proposition 4.2]{deng2025smooth}
imply
$c_j(\bx)-\gamma_jB_j^2\le c_j^{\gamma_j}(\bx)\le c_j(\bx)$ for each
$\bx\in\cX$. Moreover, we have $\abs{c_j(\bx)}\le B_j^0$ since $c_j(\bx)=\max_{\by_j\in\cY_j}\phi_j(\bx,\by_j)$. Hence
\begin{equation}
 \bar B_j\le B_j^0+\gamma_jB_j^2.
 \label{eq:barB-bound}
\end{equation}
The next lemma establishes the smoothness parameter of $F_t(\cdot)$. The proof is deferred to \Cref{sec:proof-smooth-para}.

\begin{lemma}[Smoothness parameter of $F_t(\cdot)$]\label{lem:smooth-para}
The function $ F_t(\cdot)$ is $L_t$-smooth on $\cX$ with
\begin{align}
 L_t\coloneqq L_g+\sum_{j=1}^K\frac{\abs{\lambda_j^t}}{\gamma_j}
 +\beta_t\sum_{j=1}^K\left(\frac{\bar B_j}{\gamma_j}
 +\frac{B_j^2}{(1-\gamma_j\rho_j)^2}\right).
 \label{eq:smooth-para}
\end{align}
\end{lemma}
\begin{algorithm}[t]
\caption{Inexact proximal gradient (iPG) method for $\cL_{\beta_t}^{\bgamma}(\cdot,\bl^t)$}
\label{alg:ipg}
\begin{algorithmic}[1]
\STATE {\bf Input:} penalty $\beta_t$, multiplier $\bl^t$, iteration number $N_t$, smoothness parameter $L_t$, tolerance $\{\epsilon_j^t\}_{j=1}^K$, and warm start $\bx^{t,0}=\bx^t \in \cX$.
\FOR{$k=0,1,\dots,N_t-1$}
\STATE For each $j\in[K]$, obtain an $\epsilon_j^t$-approximate solution $(\bw_j^{t,k},\by_j^{t,k})$ to \eqref{eq:moreau-minimax} at $\bx^{t,k}$ by a subroutine such that
\begin{align}
 \max_{\by_j\in\cY_j}\psi_j^{\bx^{t,k}}(\bw_j^{t,k},\by_j)-c_j^{\gamma_j}(\bx^{t,k})\le\epsilon_j^t,
 \qquad
 c_j^{\gamma_j}(\bx^{t,k})-\psi_j^{\bx^{t,k}}(\bw_j^{t,k},\by_j^{t,k})\le\epsilon_j^t.
 \label{eq:approx-C}
\end{align}
\STATE \label{line:dir} Set
\begin{align*}
 \bd^{t,k}=\nabla g(\bx^{t,k})
 +\sum_{j=1}^K\left(\lambda_j^t+\beta_t\psi_j^{\bx^{t,k}}(\bw_j^{t,k},\by_j^{t,k})\right)
 \frac{\bx^{t,k}-\bw_j^{t,k}}{\gamma_j}.
\end{align*}
\STATE \label{line:prox} Update
\begin{align}
 \bx^{t,k+1}=\argmin_{\bx\in\cX}\left\{(\bd^{t,k})^\top(\bx-\bx^{t,k})
 +L_t\norm{\bx-\bx^{t,k}}^2+h(\bx)\right\}.
 \label{eq:prox-update}
\end{align}
\ENDFOR
\STATE {\bf Output:} $\bx^{t+1}=\bx^{t,k^*}$, where $k^*\in\argmin_{1\le k\le N_t}\norm{\bx^{t,k}-\bx^{t,k-1}}$.
\end{algorithmic}
\end{algorithm}

We present \Cref{alg:ipg} to find an approximate stationary point of
$\cL_{\beta_t}^{\bgamma}(\cdot,\bl^t)$. The key step in \Cref{alg:ipg} is
Line~\ref{line:prox}, a proximal gradient step with the inexact gradient $\bd^{t,k}$ constructed in Line~\ref{line:dir}. Compared with the exact gradient
$\nabla F_t(\bx^{t,k})$, we replace $c_j^{\gamma_j}(\bx^{t,k})$ with
$\psi_j^{\bx^{t,k}}(\bw_j^{t,k},\by_j^{t,k})$ and $\nabla c_j^{\gamma_j}(\bx^{t,k})$ with
$(\bx^{t,k}-\bw_j^{t,k})/\gamma_j$. Importantly, $\bd^{t,k}$ is a good approximation of $\nabla F_t(\bx^{t,k})$ given the criterion \eqref{eq:approx-C}. Later in \Cref{sec:minimax}, the minimax algorithm from \cite{lin2020near} will be leveraged to find such a pair satisfying \eqref{eq:approx-C}.
The next theorem establishes the convergence of \Cref{alg:ipg}.

\begin{theorem}[Inexact proximal gradient subroutine]\label{thm:ipg}
Let $t\ge0$ be fixed and let $\bx^{t+1}$ be returned by \Cref{alg:ipg}. Then
\begin{align}
 \dist^2\!\left(\bzero,\partial_{\bx}\cL_{\beta_t}^{\bgamma}(\bx^{t+1},\bl^t)\right)
 \le\frac{72D_tL_t}{N_t}+74\hat{\epsilon}_t^2,
 \label{eq:ipg-rate}
\end{align}
where $D_t\coloneqq\cL_{\beta_t}^{\bgamma}(\bx^{t},\bl^t)-\inf_{\bx\in\R^d}\cL_{\beta_t}^{\bgamma}(\bx,\bl^t)$, the constant $L_t$ is given by \eqref{eq:smooth-para}, and 
\begin{align*}
 \hat{\epsilon}_t\coloneqq\sum_{j=1}^K\abs{\lambda_j^t}\delta_j^t
 +\beta_t\sum_{j=1}^K\left(\frac{\epsilon_j^tB_j}{1-\gamma_j\rho_j}
 +\delta_j^t(\epsilon_j^t+\bar B_j)\right),
 \qquad
 \delta_j^t\coloneqq\frac{1}{\gamma_j}\sqrt{\frac{2\epsilon_j^t}{\mu_{w,j}}}.
\end{align*}
\end{theorem}

\Cref{thm:ipg} provides the iteration complexity of finding an approximate stationary point
of $\cL_{\beta_t}^{\bgamma}(\cdot,\bl^t)$. Compared with the standard proximal gradient
method, the bound \eqref{eq:ipg-rate} carries the additional term $74\hat{\epsilon}_t^2$ due
to the inexact gradient. The proof combines the analysis of the proximal gradient method
with a perturbation argument and is deferred to \Cref{sec:proof-ipg}.

\subsection{Strongly-convex--concave minimax subproblem}\label{sec:minimax}
It remains to apply a minimax optimization algorithm to find $(\bw_j^{t,k},\by_j^{t,k})$ satisfying \eqref{eq:approx-C}. Recall from \eqref{eq:moreau-minimax} that
\begin{align*}
 c_j^{\gamma_j}(\bx)=\min_{\bw_j\in\R^d}\max_{\by_j\in\cY_j}\psi_j^{\bx}(\bw_j,\by_j)
 =\min_{\bw_j\in\R^d}\max_{\by_j\in\cY_j}
 \left\{\phi_j(\bw_j,\by_j)+\frac{1}{2\gamma_j}\norm{\bw_j-\bx}^2\right\}.
\end{align*}
The function $(\bw_j, \by_j) \mapsto \psi_j^{\bx}(\bw_j, \by_j)$ is $\mu_{w,j}$-strongly convex in $\bw_j$ and concave in $\by_j$. We apply the Minimax-APPA algorithm of \cite{lin2020near} to find an $\epsilon_j^t$-saddle point of this problem, that is, a point $(\hat{\bw}_j,\hat{\by}_j)\in\R^d\times\cY_j$ with
\begin{align}
 \max_{\by_j\in\cY_j}\psi_j^{\bx}(\hat{\bw}_j,\by_j)
 -\min_{\bw_j\in\R^d}\psi_j^{\bx}(\bw_j,\hat{\by}_j)\le\epsilon_j^t.
 \label{eq:saddle}
\end{align}
By weak duality, we have
\begin{align*}
 \min_{\bw_j\in\R^d}\psi_j^{\bx}(\bw_j,\hat{\by}_j)
 \le\max_{\by_j\in\cY_j}\min_{\bw_j\in\R^d}\psi_j^{\bx}(\bw_j,\by_j)
 \le c_j^{\gamma_j}(\bx)
 \le\max_{\by_j\in\cY_j}\psi_j^{\bx}(\hat{\bw}_j,\by_j).
\end{align*}
Thus, \eqref{eq:saddle} gives us a candidate for $(\bw_j^{t,k},\by_j^{t,k})$ in \eqref{eq:approx-C}.

Let $(\bw_{j,0},\by_{j,0})\in\R^d\times\cY_j$ be the initial point of
Minimax-APPA. Denote $D_{y,j}>0$ by the diameter of $\cY_j$, and $D_{w,j}>0$ by the distance from $\bw_{j,0}$ to
$\argmin_{\bw_j\in\R^d}\psi_j^{\bx}(\bw_j,\by_{j,0})$. By \Cref{ass:smooth},
the mapping $\nabla_{\bw_j}\psi_j^{\bx}(\cdot,\by_j)$ is $L_{\psi,j}$-Lipschitz
with $L_{\psi,j}\coloneqq\rho_j+\gamma_j^{-1}$, whereas
$\nabla_{\by_j}\psi_j^{\bx}(\bw_j,\cdot)$ is $\rho_j$-Lipschitz. Denote by $\kappa_{w,j}\coloneqq L_{\psi,j}/\mu_{w,j}$ the condition number of $\psi_j^{\bx}(\cdot,\by_j)$. If $\gamma_j\le1/(2\rho_j)$, then $\kappa_{w,j}=\cO(1)$. Furthermore, when the mapping
$\phi_j(\bw_j,\cdot)$ is $\mu_{y,j}$-strongly concave for each $\bw_j\in\R^d$,
we write $\kappa_{y,j}\coloneqq\rho_j/\mu_{y,j}$ for the condition number
of $\psi_j^{\bx}(\bw_j,\cdot)$. The next lemma gives the gradient complexity of
Minimax-APPA in the two concavity regimes.

\begin{lemma}[Minimax-APPA]\label{lem:appa}
Let $\bx\in\R^d$ be fixed and let $\gamma_j\le1/(2\rho_j)$. Minimax-APPA returns an $\epsilon_j^t$-saddle point
$(\hat{\bw}_j,\hat{\by}_j)$ of \eqref{eq:moreau-minimax} satisfying
\eqref{eq:saddle} within
\begin{align}
 \cO\!\left(\sqrt{\kappa_{y,j}}\,
 \log^3\!\left(\frac{\kappa_{y,j}L_{\psi,j}
 \left(D_{w,j}^2+D_{y,j}^2\right)}{\epsilon_j^t}\right)\right)
 \label{eq:appa-sc}
\end{align}
gradient evaluations if $\phi_j(\bw_j,\cdot)$ is $\mu_{y,j}$-strongly concave
for each $\bw_j\in\R^d$, and within
\begin{align}
 \cO\!\left(D_{y,j}\sqrt{\frac{L_{\psi,j}}{\epsilon_j^t}}\,
 \log^3\!\left(\frac{L_{\psi,j}
 \left(D_{w,j}^2+D_{y,j}^2\right)}{\epsilon_j^t}\right)\right)
 \label{eq:appa-c}
\end{align}
gradient evaluations if $\phi_j(\bw_j,\cdot)$ is concave-only for each
$\bw_j\in\R^d$.
\end{lemma}

\begin{proof}
Apply \cite[Theorem 5.1 and Corollary 5.2]{lin2020near} to
$\psi_j^{\bx}(\cdot,\cdot)$ with $\kappa_{w,j}=\cO(1)$.
\end{proof}

\subsection{Deterministic overall complexity}\label{sec:det-overall}
In this section, we choose the parameters in \Cref{alg:imeal,alg:ipg} and establish the gradient complexity
of finding an $(\epsilon_c,\epsilon_{\cL})$-KKT point of \eqref{eq:problem-det}.
We make the following assumption on the initial distance $D_t$ defined in \Cref{thm:ipg}. 

\begin{assumption}\label{ass:bounded-D}
There is a constant $\bar D>0$ such that $D_t\le\bar D$ for each $t\ge0$.
\end{assumption}

We provide a sufficient condition for \Cref{ass:bounded-D} in \Cref{sec:bounded-D}.
Denote $\bgamma^{-1}\coloneqq(\gamma_1^{-1},\dots,\gamma_K^{-1})^\top\in\R^K$.
We are
ready to state the overall complexity of \Cref{alg:imeal} with \Cref{alg:ipg}
as its subroutine.

\begin{theorem}[Deterministic overall complexity]\label{thm:det-overall}
Let \Cref{ass:smooth,ass:regularity,ass:bounded-D} hold, let
$\epsilon_c,\epsilon_{\cL}\in(0,1]$, and let $T$ be chosen as in
\Cref{thm:outer}. Set
\begin{align}
 \gamma_j=\min\left\{\frac{1}{2\rho_j},\
 \frac{\epsilon_c}{2B_j^2\sqrt K}\right\},\quad j\in[K],
 \qquad
 \eta=\frac{\nu\beta_0(\epsilon_c/2)^{2\theta}}{\sqrt6\,B_J}
 \max\left\{\frac{8}{\ln\sigma},\ e\ln\sigma\right\}.
 \label{eq:eta-choice}
\end{align}
Suppose that at each
outer iteration $t\le T$, \Cref{alg:ipg} is run with
\begin{align}
 N_t&=\left\lceil\frac{144\bar D}{\epsilon_{\cL}^2}
 \left(L_g+t\eta\norm{\bgamma^{-1}}
 +\beta_0\sigma^t\sum_{j=1}^K
 \left(\frac{\bar B_j}{\gamma_j}+4B_j^2\right)\right)
 \right\rceil,
 \label{eq:N-choice}\\
 \epsilon_j^t&=\min\left\{1,\
 \frac{\gamma_j\epsilon_{\cL}^2}{6084K(1+t\eta)^2},\
 \frac{\epsilon_{\cL}}{78K\beta_0\sigma^tB_j},\
 \frac{\gamma_j\epsilon_{\cL}^2}
 {6084K^2\beta_0^2\sigma^{2t}(1+\bar B_j)^2}\right\},
 \quad j\in[K],
 \label{eq:eps-choice}
\end{align}
and that each subproblem \eqref{eq:moreau-minimax} is solved by Minimax-APPA.
Then $\bx^{T+1}$ is an $(\epsilon_c,\epsilon_{\cL})$-KKT point of
\eqref{eq:problem-det}, and the total number of gradient evaluations is
\begin{align*}
 \cO\!\left(\frac{\bar DK^{3/2}}{\nu\epsilon_{\cL}^2\epsilon_c^{2\theta+1}}
 \log\!\left(\frac{1}{\nu\epsilon_c^{2\theta}}\right)
 \sum_{j=1}^K\sqrt{\kappa_{y,j}}\,
 \log^3\!\left(\frac{\kappa_{y,j}\left(D_{w,j}^2+D_{y,j}^2\right)K^3}
 {\nu^2\epsilon_c^{4\theta+2}\epsilon_{\cL}^2}\right)\right)
\end{align*}
if $\phi_j(\bw_j,\cdot)$ is strongly concave for each $j\in[K]$, and
\begin{align*}
 \cO\!\left(\frac{\bar DK^{3}}{\nu^2\epsilon_{\cL}^3\epsilon_c^{4\theta+2}}
 \log^2\!\left(\frac{1}{\nu\epsilon_c^{2\theta}}\right)
 \sum_{j=1}^KD_{y,j}\,
 \log^3\!\left(\frac{\left(D_{w,j}^2+D_{y,j}^2\right)K^3}
 {\nu^2\epsilon_c^{4\theta+2}\epsilon_{\cL}^2}\right)\right)
\end{align*}
if $\phi_j(\bw_j,\cdot)$ is concave-only for each $j\in[K]$.
\end{theorem}

\Cref{thm:det-overall} gives the total gradient
complexities $\widetilde{\cO}(\epsilon_c^{-(2\theta+1)}\epsilon_{\cL}^{-2})$ in the strongly concave case and $\widetilde{\cO}(\epsilon_c^{-(4\theta+2)}\epsilon_{\cL}^{-3})$ in concave-only case.
In particular, when $\theta=1/2$ and $\epsilon_c=\epsilon_{\cL}=\epsilon$, the
complexities reduce to $\widetilde{\cO}(\epsilon^{-4})$ and
$\widetilde{\cO}(\epsilon^{-7})$, respectively. We provide here a sketch of the proof of \Cref{thm:det-overall} and defer the full proof to \Cref{sec:proof-det-overall}. Given $\epsilon_{\cL} >0$, \Cref{thm:ipg} gives the inner iteration number $N_t=\Theta(\sigma^t\epsilon_c^{-1}\epsilon_{\cL}^{-2})$ and the accuracy
$\epsilon_j^t=\cO(\sigma^{-2t}\epsilon_c\epsilon_{\cL}^2)$ required of each
minimax subproblem. By \Cref{lem:appa}, this results in the gradient complexity
$\widetilde{\cO}(\sigma^t\epsilon_c^{-1}\epsilon_{\cL}^{-2})$ at each $t$ in the
strongly concave case and
$\widetilde{\cO}(\sigma^{2t}\epsilon_c^{-2}\epsilon_{\cL}^{-3})$ in the
concave-only case. Taking summation over $t\le T$ and substituting
$\sigma^T=\widetilde{\cO}(\epsilon_c^{-2\theta})$ from \Cref{thm:outer} completes the proof.

\section{Stochastic subroutine and overall complexity}\label{sec:stoch}
In this section, we present a stochastic subroutine for the subproblem
\begin{equation*}
	\min_{\bx\in\R^d}\ \E_t\!\left[\cL_{\beta_t}^{\bgamma}(\bx,\bl^t)\right]=F_t(\bx)+h(\bx),
\end{equation*}
where $\E_t[\cdot]\coloneqq\E[\cdot\mid\bl^t]$ denotes conditional expectation on the multiplier $\bl^t$. We overload the notation $F_t(\cdot)$ from \Cref{sec:ipg} and define
\begin{align}
	F_t(\bx)&\coloneqq\E\!\left[G_0(\bx;\xi_0)\right]
	+\sum_{j=1}^K\lambda_j^tc_j^{\gamma_j}(\bx)
	+\frac{\beta_t}{2}\sum_{j=1}^K\abs{c_j^{\gamma_j}(\bx)}^2,\nonumber\\
	c_j^{\gamma_j}(\bx)&=\min_{\bw_j\in\R^d}\max_{\by_j\in\cY_j}
	\left\{\E\!\left[C_j(\bw_j,\by_j;\xi_j)\right]
	+\frac{1}{2\gamma_j}\norm{\bw_j-\bx}^2\right\}.
	\label{eq:stoch-minimax}
\end{align}

Fix the multiplier $\bl^t \in \R^K$ generated by \Cref{alg:imeal} at outer iteration $t$, and let $\cZ\coloneqq\prod_{j=1}^K\left(\R^d\times\cY_j\right)$. Given a sample $\zeta\coloneqq\left(\xi_0,\{\xi_{j,i}\}_{j\in[K],\,i\in[m_t]}\right)$ in which $\xi_{j,1},\dots,\xi_{j,m_t}$ are i.i.d.\ copies of $\xi_j$ for each $j\in[K]$ and $\xi_0$ is independent of $\{\xi_{j,i}\}_{j\in[K],\,i\in[m_t]}$, let $\cA(\cdot,\cdot\,;\zeta)\colon\R^d\times\cZ\to\R^d$ be defined~as
\begin{align}
	\cA(\bx,\bz;\zeta)\coloneqq\nabla G_0(\bx;\xi_0)
	+\sum_{j=1}^K\left(\lambda_j^t+\beta_t\left[\frac{1}{m_t}\sum_{i=1}^{m_t}
	C_j(\bw_j,\by_j;\xi_{j,i})+\frac{1}{2\gamma_j}\norm{\bw_j-\bx}^2\right]\right)
	\frac{\bx-\bw_j}{\gamma_j},
	\label{eq:inexact-oracle}
\end{align}
where $\bz=(\bw_1,\by_1,\dots,\bw_K,\by_K)\in\cZ$.
The mapping $\cA(\cdot,\cdot\,;\zeta)$ is an inexact stochastic gradient estimator of $\nabla F_t(\cdot)$. Compared with the exact gradient
\begin{equation*}
	\nabla F_t(\bx)=\nabla g(\bx)+\sum_{j=1}^K\left(\lambda_j^t+\beta_t\left[\E\!\left[C_j(\bw_j^*(\bx),\by_j^*(\bx);\xi_j)\right]+\frac{1}{2\gamma_j}\norm{\bw_j^*(\bx)-\bx}^2\right]\right)\frac{\bx-\bw_j^*(\bx)}{\gamma_j},
\end{equation*}
we replace $\nabla g(\bx)$ with $\nabla G_0(\bx;\xi_0)$ and the exact solution
$(\bw_j^*(\bx),\by_j^*(\bx))$ of \eqref{eq:stoch-minimax} with an approximate pair
$(\bw_j,\by_j)\in\R^d\times\cY_j$. Also, we replace the expectation $\E[C_j(\bw_j,\by_j;\xi_j)]$ with its sample average.
Notably, the replacement of the exact solution introduces a bias, and the other two replacements introduce variance.
In the subsequent analysis, we have to control both error sources to obtain a fast rate.

\subsection{Inexact PStorm method with stochastic minimax subroutine}\label{sec:ipstorm}
We present \Cref{alg:ipstorm} to find an approximate stationary point of
$\E_t\!\left[\cL_{\beta_t}^{\bgamma}(\cdot,\bl^t)\right]$. Line 5 updates $\bx^{t,k+1}$ by a proximal gradient step, similar to
Line~\ref{line:prox} of \Cref{alg:ipg}.
The key step in \Cref{alg:ipstorm} is Line 8, a standard STORM-type update
\cite{cutkosky2019momentum,xu2023momentum} that builds the gradient estimator
$\bd^{t,k+1}$ from $\bv^{t,k}$ and $\bu^{t,k}$.
We construct $\bu^{t,k}$ and $\bv^{t,k}$ by evaluating $\cA(\cdot)$ at $\bx^{t,k}$
and $\bx^{t,k+1}$ with the same sample $\zeta^{t,k}$. Consequently, the variance-reduction
analysis of STORM-type methods applies.
To evaluate $\cA(\cdot)$, we need a pair $(\bw_j,\by_j)\in\R^d\times\cY_j$ from a minimax subroutine
for each $j\in[K]$. We first state the precision criterion \eqref{eq:minimax-precision} that such a pair must satisfy. \Cref{lem:lanli} then gives the stochastic gradient complexity of Catalyst-Minimax \cite{lan2026novel} to attain \eqref{eq:minimax-precision}, and \Cref{lem:out-stab} establishes the stability of two consecutive pairs returned by the minimax subroutine. Finally, \Cref{thm:ipstorm} establishes the convergence of \Cref{alg:ipstorm}.

\begin{algorithm}[t]
\caption{Inexact PStorm method for $\E_t\!\left[\cL_{\beta_t}^{\bgamma}(\cdot,\bl^t)\right]$}
\label{alg:ipstorm}
\begin{algorithmic}[1]
\STATE {\bf Input:} penalty $\beta_t$, multiplier $\bl^t$, iteration number $N_t$, step size $s_t$, momentum $a_t\in(0,1]$, batch sizes $m_{0,t}$ and $m_t$, tolerance $\{\varepsilon_j^t\}_{j=1}^K$, and warm start $\bx^{t,0}=\bx^t\in\cX$.
\STATE For each $j\in[K]$, obtain $(\bw_j^{t,0},\by_j^{t,0})$ by applying the algorithm of \cite{lan2026novel} to \eqref{eq:stoch-minimax} at $\bx^{t,0}$ up to precision $\varepsilon_j^t$, and set $\bz^{t,0}=(\bw_1^{t,0},\by_1^{t,0},\dots,\bw_K^{t,0},\by_K^{t,0})\in\cZ$.
\STATE Draw i.i.d.\ samples $\zeta_1,\dots,\zeta_{m_{0,t}}$ and set
\begin{align*}
	\bd^{t,0}=\frac{1}{m_{0,t}}\sum_{i=1}^{m_{0,t}}\cA(\bx^{t,0},\bz^{t,0};\zeta_i).
\end{align*}
\FOR{$k=0,1,\dots,N_t-1$}
\STATE Update
\begin{align}
	\bx^{t,k+1}=\argmin_{\bx\in\R^d}\left\{(\bd^{t,k})^\top(\bx-\bx^{t,k})
	+\frac{1}{2s_t}\norm{\bx-\bx^{t,k}}^2+h(\bx)\right\}.
	\label{eq:pstorm-update}
\end{align}
\STATE For each $j\in[K]$, obtain $(\bw_j^{t,k+1},\by_j^{t,k+1})$ at $\bx^{t,k+1}$ up to precision $\varepsilon_j^t$, and set $\bz^{t,k+1}=(\bw_1^{t,k+1},\by_1^{t,k+1},\dots,\bw_K^{t,k+1},\by_K^{t,k+1})\in\cZ$.
\STATE Draw a fresh sample $\zeta^{t,k}$ and set
\begin{align*}
	\bu^{t,k}=\cA(\bx^{t,k},\bz^{t,k};\zeta^{t,k}),
	\qquad
	\bv^{t,k}=\cA(\bx^{t,k+1},\bz^{t,k+1};\zeta^{t,k}).
\end{align*}
\STATE Set
\begin{align}
	\bd^{t,k+1}=\bv^{t,k}+(1-a_t)\left(\bd^{t,k}-\bu^{t,k}\right).
	\label{eq:pstorm-momentum}
\end{align}
\ENDFOR
\STATE {\bf Output:} $\bx^{t+1}=\bx^{t,\tau+1}$, where $\tau$ is drawn uniformly from $\{0,1,\dots,N_t-1\}$.
\end{algorithmic}
\end{algorithm}

To proceed, we introduce the filtration generated by \Cref{alg:ipstorm}. Let
\begin{align*}
	\cF_{t,0}\coloneqq\sigma\left(\bl^t,\bx^{t,0},\bz^{t,0},\zeta_1,\dots,\zeta_{m_{0,t}}\right)
	\quad\text{and}\quad
	\cF_{t,k+1}\coloneqq\cF_{t,k}\vee\sigma\left(\bz^{t,k+1},\zeta^{t,k}\right),
	\quad k\ge0,
\end{align*}
and write $\E_{t,k}[\cdot]\coloneqq\E[\cdot\mid\cF_{t,k}]$. Then by construction $\bd^{t,k}$ is $\cF_{t,k}$-measurable, and \eqref{eq:pstorm-update} implies that $\bx^{t,k+1}$ is $\cF_{t,k}$-measurable as well. Notably, the samples used by the minimax subroutine at $\bx^{t,k+1}$ are independent of $\cF_{t,k}$, whereas $\zeta^{t,k}$ is independent of $\cF_{t,k}\vee\sigma(\bz^{t,k+1})$. With the filtration defined, we now make Lines 2 and 6 of \Cref{alg:ipstorm} explicit. Let $\gamma_j\le1/(2\rho_j)$ for each $j\in[K]$. For $\bx\in\cX$, let $\cW_j(\bx)\coloneqq\{\bw_j\in\R^d:\norm{\bw_j-\bx}\le2\gamma_jB_j\}$. Since $\bw_j^*(\bx)-\bx=-\gamma_j\nabla c_j^{\gamma_j}(\bx)$ and $\norm{\nabla c_j^{\gamma_j}(\bx)}\le B_j/(1-\gamma_j\rho_j)\le2B_j$ by \eqref{eq:jacobian-bound}, the minimizer in \eqref{eq:moreau} lies in $\cW_j(\bx)$. Restricting $\bw_j$ to $\cW_j(\bx)$ therefore preserves $c_j^{\gamma_j}(\bx)$. Moreover, it bounds the factor $(\bx-\bw_j)/\gamma_j$ in \eqref{eq:inexact-oracle} by $2B_j$, independently of $\gamma_j$. Without this restriction, the variance of \eqref{eq:inexact-oracle} would carry a factor $\beta_t^2/\gamma_j^2$, which grows with $\beta_t$. Recall from \Cref{sec:ipg} that $\psi_j^{\bx}(\bw_j,\by_j)=\phi_j(\bw_j,\by_j)+\frac{1}{2\gamma_j}\norm{\bw_j-\bx}^2$ is $\mu_{w,j}$-strongly convex in $\bw_j$. Define $m_j^{\bx}\colon\cY_j\to\R$ and $\bw_j^-\colon\cX\times\cY_j\to\R^d$~by
\begin{align*}
	m_j^{\bx}(\by_j)\coloneqq\min_{\bw_j\in\cW_j(\bx)}\psi_j^{\bx}(\bw_j,\by_j),
	\qquad
	\bw_j^-(\bx,\by_j)\coloneqq\argmin_{\bw_j\in\cW_j(\bx)}\psi_j^{\bx}(\bw_j,\by_j),
\end{align*}
both of which are well defined by this strong convexity. By Sion's minimax theorem, it holds that $c_j^{\gamma_j}(\bx)=\max_{\by_j\in\cY_j}m_j^{\bx}(\by_j)$. For $\bx\in\cX$ and $(\bw_j,\by_j)\in\cW_j(\bx)\times\cY_j$, \Cref{ass:smooth} gives
\begin{align}
	\norm{\nabla_{\bx}\phi_j(\bw_j,\by_j)}
	&\le\norm{\nabla_{\bx}\phi_j(\bx,\by_j)}
	+\norm{\nabla_{\bx}\phi_j(\bw_j,\by_j)
	-\nabla_{\bx}\phi_j(\bx,\by_j)}\nonumber\\
	&\le B_j+\rho_j\norm{\bw_j-\bx}
	\le B_j+2\gamma_j\rho_jB_j\le2B_j,
	\label{eq:phi-grad-ball}
\end{align}
where the last two steps use $\norm{\bw_j-\bx}\le2\gamma_jB_j$ and $\gamma_j\rho_j\le1/2$. By \eqref{eq:phi-grad-ball} and $\abs{\phi_j(\bx,\by_j)}\le B_j^0$, we have $\abs{\phi_j(\bw_j,\by_j)}\le B_j^0+2B_j\norm{\bw_j-\bx}\le B_j^0+4\gamma_jB_j^2$. Moreover, $\norm{\bw_j-\bx}^2/(2\gamma_j)\le2\gamma_jB_j^2$ implies $\abs{\psi_j^{\bx}(\bw_j,\by_j)}\le B_j^0+6\gamma_jB_j^2$, and consequently
\begin{align}
	0\le c_j^{\gamma_j}(\bx)-m_j^{\bx}(\by_j)
	\le\Gamma_j\coloneqq2B_j^0+12\gamma_jB_j^2.
	\label{eq:gap-bound}
\end{align}
At $\bx^{t,k+1}$, a minimax subroutine returns a possibly random pair $(\bw_j^{t,k+1},\by_j^{t,k+1})\in\R^d\times\cY_j$ such~that
\begin{align}
	\E_{t,k}\!\left[c_j^{\gamma_j}(\bx^{t,k+1})-m_j^{\bx^{t,k+1}}(\by_j^{t,k+1})
	+\frac{\mu_{w,j}}{6}\norm{\bw_j^-(\bx^{t,k+1},\by_j^{t,k+1})-\bw_j^{t,k+1}}^2\right]
	\le\varepsilon_j^t
	\label{eq:minimax-precision}
\end{align}
almost surely for each $j\in[K]$. This is exactly what Line 6 of \Cref{alg:ipstorm} requires. Similarly, at the initial point $\bx^{t,0}$, Line 2 returns a pair $(\bw_j^{t,0},\by_j^{t,0})\in\R^d\times\cY_j$ satisfying the same bound with $\E_{t,k}[\cdot]$ replaced by $\E[\cdot\mid\bl^t,\bx^{t,0}]$.

We next apply the stochastic minimax method of \cite{lan2026novel} to attain \eqref{eq:minimax-precision} with a stochastic gradient complexity guarantee. To this end, we make the following assumptions on the sampled mapping $G_0(\cdot;\xi_0)$ and $C_j(\cdot,\cdot;\xi_j)$.
\begin{assumption}\label{ass:oracle}
There exist positive constants $\sigma_G$, $L_g$, $\sigma_{C_j}^0$, and
$\sigma_{C_j}^1$ such that, for each $j\in[K]$, all $\bx,\bx'\in\R^d$, and all
$(\bw_j,\by_j)\in\R^d\times\cY_j$,
\begin{alignat*}{2}
	\E\!\left[\nabla G_0(\bx;\xi_0)\right]&=\nabla g(\bx),
	&\quad\E\!\left[\norm{\nabla G_0(\bx;\xi_0)-\nabla g(\bx)}^2\right]&\le\sigma_G^2,\\*
	\E\!\left[C_j(\bw_j,\by_j;\xi_j)\right]&=\phi_j(\bw_j,\by_j),
	&\quad\E\!\left[\abs{C_j(\bw_j,\by_j;\xi_j)-\phi_j(\bw_j,\by_j)}^2\right]&\le\left(\sigma_{C_j}^0\right)^2,\\*
	\E\!\left[\nabla C_j(\bw_j,\by_j;\xi_j)\right]&=\nabla\phi_j(\bw_j,\by_j),
	&\quad\E\!\left[\norm{\nabla C_j(\bw_j,\by_j;\xi_j)-\nabla\phi_j(\bw_j,\by_j)}^2\right]&\le\left(\sigma_{C_j}^1\right)^2,
\end{alignat*}
and
\begin{equation*}
	\E\!\left[\norm{\nabla G_0(\bx;\xi_0)-\nabla G_0(\bx';\xi_0)}^2\right]\le L_g^2\norm{\bx-\bx'}^2.
\end{equation*}
\end{assumption}

\Cref{ass:oracle} imposes unbiasedness and bounded variance on $\nabla G_0(\cdot;\xi_0)$, $C_j(\cdot, \cdot;\xi_j)$, and $\nabla C_j(\cdot, \cdot;\xi_j)$, together with mean-square smoothness of $G_0(\cdot;\xi_0)$. By Jensen's inequality, \Cref{ass:oracle} implies that $\nabla g(\cdot)$ is $L_g$-Lipschitz, which is the smoothness of $g(\cdot)$ used in \Cref{sec:ipg}. However, we impose no mean-square smoothness on $\nabla C_j(\cdot,\cdot;\xi_j)$ and instead rely on the population smoothness of $\phi_j(\cdot,\cdot)$ in \Cref{ass:smooth}.

Let $(\bw_{j,0},\by_{j,0})\in\cW_j(\bx)\times\cY_j$ be the initial point of Catalyst-Minimax \cite{lan2026novel} and let $D_{w,j}\coloneqq\sup_{\bx\in\cX}\norm{\bw_j^-(\bx,\by_{j,0})-\bw_{j,0}}$ be the initial distance. By the definition of $\cW_j(\bx)$, it satisfies $D_{w,j}\le4\gamma_jB_j$. Set
\begin{align*}
	D_{0,j}\coloneqq D_{y,j}^2+D_{w,j}^2,
	\qquad
	\Delta_{0,j}(\bx)\coloneqq c_j^{\gamma_j}(\bx)-m_j^{\bx}(\by_{j,0})
	+\frac{\mu_{w,j}}{12}\norm{\bw_j^-(\bx,\by_{j,0})-\bw_{j,0}}^2.
\end{align*}
The next lemma gives the stochastic gradient complexity of Catalyst-Minimax \cite{lan2026novel} in the two concavity regimes.

\begin{lemma}[Catalyst-Minimax]\label{lem:lanli}
Let $\bx\in\cX$ be fixed. Catalyst-Minimax returns a pair $(\hat{\bw}_j,\hat{\by}_j)\in\cW_j(\bx)\times\cY_j$ satisfying \eqref{eq:minimax-precision} within
\begin{align}
	\cO\Bigg(&\sqrt{\kappa_{y,j}}
	\log\!\left(\frac{\mu_{w,j}}{\mu_{y,j}}\right)
	\log_2\!\left(\frac{\Delta_{0,j}(\bx)}{\varepsilon_j^t}\right)\nonumber\\
	&+\frac{\left(\sigma_{C_j}^1\right)^2}{\mu_{y,j}\varepsilon_j^t}
	\left[\log\!\left(\frac{\gamma_j^2\mu_{w,j}^2B_j^2}{\left(\sigma_{C_j}^1\right)^2}\right)
	+2+\log\!\left(\frac{\left(\sigma_{C_j}^1\right)^2\mu_{w,j}}{\Delta_{0,j}(\bx)\mu_{y,j}}\right)\right]
	+\frac{\left(\sigma_{C_j}^1\right)^2}{\mu_{y,j}\varepsilon_j^t}
	\log_2\!\left(\frac{\Delta_{0,j}(\bx)}{\varepsilon_j^t}\right)\Bigg)
	\label{eq:lanli-sc}
\end{align}
stochastic gradient evaluations if $\phi_j(\bw_j,\cdot)$ is $\mu_{y,j}$-strongly concave for each $\bw_j\in\R^d$, and within
\begin{align}
	\cO\Bigg(D_{0,j}\sqrt{\frac{L_{\psi,j}}{\varepsilon_j^t}}
	\log\!\left(\frac{\mu_{w,j}D_{0,j}}{\varepsilon_j^t}\right)
	+\frac{\left(\sigma_{C_j}^1\right)^2D_{0,j}}{\left(\varepsilon_j^t\right)^2}
	\left(\log\!\left(\frac{\left(\sigma_{C_j}^1\right)^2}{\mu_{w,j}\varepsilon_j^t}\right)
	+\log\!\left(\frac{\gamma_j^2\mu_{w,j}^2B_j^2}{\left(\sigma_{C_j}^1\right)^2}\right)\right)\Bigg)
	\label{eq:lanli-c}
\end{align}
stochastic gradient evaluations if $\phi_j(\bw_j,\cdot)$ is concave-only for each $\bw_j\in\R^d$.
\end{lemma}

\begin{proof}
To apply \cite{lan2026novel}, we interchange the minimization and maximization in \eqref{eq:stoch-minimax} and negate the objective to obtain the following optimization problem
\begin{align*}
	-c_j^{\gamma_j}(\bx)=\min_{\by_j\in\cY_j}\max_{\bw_j\in\cW_j(\bx)}
	\left(-\psi_j^{\bx}(\bw_j,\by_j)\right),
\end{align*}
a minimax problem with primal variable $\by_j$ over the compact convex set $\cY_j$ and dual variable $\bw_j$ over the ball $\cW_j(\bx)$. In the strongly concave case, we apply \cite[Theorem 7]{lan2026novel} with $f(\by_j)=-m_j^{\bx}(\by_j)$, $\mu_p=\mu_{y,j}$, $\mu_d=\mu_{w,j}$, $L=L_{\psi,j}$, and $\sigma^2=\left(\sigma_{C_j}^1\right)^2$, which gives \eqref{eq:lanli-sc}. Similarly, in the concave-only case  \cite[Theorem 6]{lan2026novel} gives \eqref{eq:lanli-c}.
\end{proof}

Variance reduction in STORM-type analysis \cite{cutkosky2019momentum,xu2023momentum} requires $\cA(\cdot,\cdot\,;\zeta)$ to be mean-square smooth. Specifically, $\norm{\bv^{t,k}-\bu^{t,k}}$ must be proportional to the change of the input of $\cA(\cdot;\zeta^{t,k})$ from iteration $k$ to iteration $k+1$. For the term $\nabla G_0(\bx;\xi_0)$ in \eqref{eq:inexact-oracle}, the mean-square smoothness in \Cref{ass:oracle} bounds its change by $\norm{\bx^{t,k+1}-\bx^{t,k}}$. The remaining terms of \eqref{eq:inexact-oracle} depend on $(\bw_j^{t,k},\by_j^{t,k})$ in addition to $\bx^{t,k}$, and the same bound is needed for the change of this pair. However, this requirement raises two difficulties. First, the pair $(\bw_j^{t,k},\by_j^{t,k})$ is only an approximate solution of \eqref{eq:stoch-minimax} returned by a stochastic subroutine, and it inherits no Lipschitz continuity in $\bx^{t,k}$. Second, even the exact solution is only partially Lipschitz: although $\bw_j^*(\cdot)$ is Lipschitz as the proximal mapping of the $\rho_j$-weakly convex function $c_j(\cdot)$ in \eqref{eq:moreau}, the maximizer $\by_j^*(\cdot)$ of the concave function $m_j^{\bx}(\cdot)$ is unique and Lipschitz in general only under strong concavity. The next lemma overcomes the first difficulty by bounding the change of the pair by that of $\bx^{t,k}$ up to the precision $\varepsilon_j^t$, for the $\bw_j$-part in general and for the $\by_j$-part under strong concavity. In the concave-only case, the proof of \Cref{thm:ipstorm} bounds the change of the $\by_j$-part through the variance directly, at the cost of a larger $m_t$. The proof of \Cref{lem:out-stab} is deferred to \Cref{sec:proof-out-stab}.

\begin{lemma}[Minimax output stability]\label{lem:out-stab}
Let Assumption~\ref{ass:smooth} hold, let $j\in[K]$ and $\gamma_j\in(0,(2\rho_j)^{-1}]$, and let each $(\bw_j^{t,k},\by_j^{t,k})\in\cW_j(\bx^{t,k})\times\cY_j$ satisfy \eqref{eq:minimax-precision}. Then it holds that
\begin{align}
	\E_{t,k}\!\left[\norm{\bw_j^{t,k+1}-\bw_j^*(\bx^{t,k+1})}^2\right]
	&\le\frac{8\varepsilon_j^t}{\mu_{w,j}},
	\label{eq:w-distance}\\
	\E_t\!\left[\norm{\bw_j^{t,k+1}-\bw_j^{t,k}}^2\right]
	&\le12\,\E_t\!\left[\norm{\bx^{t,k+1}-\bx^{t,k}}^2\right]
	+\frac{48\varepsilon_j^t}{\mu_{w,j}}.
	\label{eq:w-difference}
\end{align}
If in addition $\phi_j(\bw_j,\cdot)$ is $\mu_{y,j}$-strongly concave for each $\bw_j\in\R^d$, then, with $\by_j^*(\bx)\coloneqq\argmax_{\by_j\in\cY_j}m_j^{\bx}(\by_j)$, we obtain
\begin{align}
	\E_{t,k}\!\left[\norm{\by_j^{t,k+1}-\by_j^*(\bx^{t,k+1})}^2\right]
	&\le\frac{2\varepsilon_j^t}{\mu_{y,j}},
	\label{eq:y-distance}\\
	\E_t\!\left[\norm{\by_j^{t,k+1}-\by_j^{t,k}}^2\right]
	&\le12\kappa_{y,j}^2
	\E_t\!\left[\norm{\bx^{t,k+1}-\bx^{t,k}}^2\right]
	+\frac{12\varepsilon_j^t}{\mu_{y,j}}.
	\label{eq:y-difference}
\end{align}
\end{lemma}
Now we are ready to present the convergence of \Cref{alg:ipstorm} in the two concavity regimes.

\begin{theorem}[Inexact PStorm subroutine]\label{thm:ipstorm}
Suppose \Cref{ass:smooth,ass:oracle} hold and $\gamma_j\le1/(2\rho_j)$ for each $j\in[K]$. Let $t\ge0$ be fixed, $s_t\le1/(2L_t)$, and $\bx^{t+1}$ be returned by \Cref{alg:ipstorm}. If $\phi_j(\bw_j,\cdot)$ is concave-only for each $j\in[K]$ and $\bw_j\in\R^d$ and the following holds
\begin{align}
	\frac{8s_t^2}{a_t}\left[L_g^2+\frac{52\beta_t^2K}{m_t}
	\sum_{j=1}^K\frac{\left(\sigma_{C_j}^0\right)^2}{\gamma_j^2}\right]
	\le\frac12,
	\label{eq:step-size-c}
\end{align}
then
\begin{align}
	&\E_t\!\left[\dist^2\!\left(\bzero,\partial_{\bx}
	\cL_{\beta_t}^{\bgamma}(\bx^{t+1},\bl^t)\right)\right]\nonumber\\
	&\le\frac{57D_t}{N_ts_t}
	+\left(\frac{120}{N_ta_tm_{0,t}}+120a_t\right)
	\left[\sigma_G^2+\frac{4\beta_t^2K}{m_t}\sum_{j=1}^KB_j^2
	\left(\sigma_{C_j}^0\right)^2\right]\nonumber\\
	&\qquad+\frac{60\beta_t^2K}{a_tm_t}\sum_{j=1}^K
	\left[64B_j^2\left(\sigma_{C_j}^0\right)^2
	+\frac{384\left(\sigma_{C_j}^0\right)^2\varepsilon_j^t}
	{\mu_{w,j}\gamma_j^2}\right]\nonumber\\
	&\qquad+120K\sum_{j=1}^K\left[
	\frac{8\left(\abs{\lambda_j^t}+\beta_t\bar B_j\right)^2}
	{\mu_{w,j}\gamma_j^2}
	+4\beta_t^2B_j^2\left(\frac{192B_j^2}{\mu_{w,j}}
	+2\Gamma_j\right)\right]\varepsilon_j^t.
	\label{eq:ipstorm-rate-c}
\end{align}
If instead $\phi_j(\bw_j,\cdot)$ is $\mu_{y,j}$-strongly concave for each $j\in[K]$ and $\bw_j\in\R^d$ and the following holds
\begin{align}
	\frac{8s_t^2}{a_t}\left[L_g^2+\frac{\beta_t^2K}{m_t}
	\sum_{j=1}^K\left(96B_j^2\left(\sigma_{C_j}^1\right)^2
	\left(1+\kappa_{y,j}^2\right)
	+\frac{52\left(\sigma_{C_j}^0\right)^2}{\gamma_j^2}\right)\right]
	\le\frac12,
	\label{eq:step-size-sc}
\end{align}
then
\begin{align}
	&\E_t\!\left[\dist^2\!\left(\bzero,\partial_{\bx}
	\cL_{\beta_t}^{\bgamma}(\bx^{t+1},\bl^t)\right)\right]\nonumber\\
	&\le\frac{57D_t}{N_ts_t}
	+\left(\frac{120}{N_ta_tm_{0,t}}+120a_t\right)
	\left[\sigma_G^2+\frac{4\beta_t^2K}{m_t}\sum_{j=1}^KB_j^2
	\left(\sigma_{C_j}^0\right)^2\right]\nonumber\\
	&\qquad+\frac{120\beta_t^2K}{a_tm_t}\sum_{j=1}^K\left[
	\frac{384B_j^2\left(\sigma_{C_j}^1\right)^2}{\mu_{w,j}}
	+\frac{96B_j^2\left(\sigma_{C_j}^1\right)^2}{\mu_{y,j}}
	+\frac{192\left(\sigma_{C_j}^0\right)^2}
	{\mu_{w,j}\gamma_j^2}\right]\varepsilon_j^t\nonumber\\
	&\qquad+120K\sum_{j=1}^K\left[
	\frac{8\left(\abs{\lambda_j^t}+\beta_t\bar B_j\right)^2}
	{\mu_{w,j}\gamma_j^2}
	+4\beta_t^2B_j^2\left(\frac{192B_j^2}{\mu_{w,j}}
	+2\Gamma_j\right)\right]\varepsilon_j^t.
	\label{eq:ipstorm-rate-sc}
\end{align}
\end{theorem}

\Cref{thm:ipstorm} is the stochastic counterpart of \Cref{thm:ipg}, bounding the stationarity of $\E_t\!\left[\cL_{\beta_t}^{\bgamma}(\cdot,\bl^t)\right]$ at the output of \Cref{alg:ipstorm} under the inexact stochastic gradient estimator \eqref{eq:inexact-oracle}. Compared with PStorm \cite{xu2023momentum}, the bounds \eqref{eq:ipstorm-rate-c} and \eqref{eq:ipstorm-rate-sc} carry additional terms proportional to $\varepsilon_j^t$, due to the inexact solution of \eqref{eq:stoch-minimax}. The step-size conditions \eqref{eq:step-size-c} and \eqref{eq:step-size-sc} are the analog of \cite[(2.10)]{xu2023momentum} in PStorm. They keep the step size $s_t$ small relative to $a_t$ and $m_t$, such that the decrease of $\cL_{\beta_t}^{\bgamma}(\cdot,\bl^t)$ from each proximal step outweighs the growth of the gradient estimation error. In \Cref{thm:stoch-overall}, the step size $s_t$, the momentum $a_t$, and the batch size $m_t$ are chosen such that both conditions hold. The proof of \Cref{thm:ipstorm} follows the structure in the analysis of PStorm \cite{xu2023momentum}. The main difficulty is the bias--variance tradeoff in the inexact stochastic gradient estimator \eqref{eq:inexact-oracle}. To handle the bias, the tracked error \eqref{eq:tracked-error} measures $\bd^{t,k}$ against $\nabla F_t(\bx^{t,k})+\cB(\bx^{t,k},\bz^{t,k})$ rather than against $\nabla F_t(\bx^{t,k})$ as in PStorm. Here, $\cB(\cdot, \cdot)$ defined in \eqref{eq:plugin-bias} is the bias induced by the approximate pair $(\bw_j^{t,k},\by_j^{t,k})$. This is essential: by \eqref{eq:bias-moment}, the bias is controlled by the precision $\varepsilon_j^t$ alone, uniformly in $k$, and therefore does not accumulate over the $N_t$ inner iterations. By contrast, treating $\cB(\cdot, \cdot)$ as a perturbation of the gradient estimator would let the bias accumulate over the inner iterations, tightening the required precision from $\varepsilon_j^t=\Theta(\epsilon_c\epsilon_{\cL}^2)$ to $\Theta(\epsilon_{\cL}^6)$. For the variance, a bound in terms of $\sigma_G$ and $\sigma_{C_j}^0$ alone would force the batch size to grow as $m_t=\Theta(N_t^{2/3}\epsilon_{\cL}^{-2})$, whereas $m_t$ in \eqref{eq:stoch-para-choice} is independent of $N_t$. By contrast, we tie $(\bw_j^{t,k},\by_j^{t,k})$ to $\bx^{t,k}$ through the stability estimates \eqref{eq:w-difference} and \eqref{eq:y-difference}. The increment of the variance term $\cV(\cdot, \cdot; \zeta)$ defined in \eqref{eq:value-noise} between two consecutive iterations is then controlled by $\norm{\bx^{t,k+1}-\bx^{t,k}}$ and $\varepsilon_j^t$, which is what variance reduction requires. In addition, restricting $\bw_j$ from $\R^d$ to $\cW_j(\bx)$ removes the factor $\gamma_j^{-2}$ from the variance bound \eqref{eq:value-point}. Combining the bias control with the variance reduction yields the total sample complexity in \Cref{thm:stoch-overall}.

\begin{proof}
\underline{Step 1.} Let $t\ge0$ be fixed. Given a sample $\zeta$ as in \eqref{eq:inexact-oracle}, let $\cU(\cdot\,;\xi_0)\colon\R^d\to\R^d$ and $\cV(\cdot,\cdot\,;\zeta),\cB\colon\R^d\times\cZ\to\R^d$ be given by
\begin{align}
	\cU(\bx;\xi_0)&\coloneqq\nabla G_0(\bx;\xi_0)-\nabla g(\bx),
	\nonumber\\
	\cV(\bx,\bz;\zeta)&\coloneqq\beta_t\sum_{j=1}^K
	\left[\frac{1}{m_t}\sum_{i=1}^{m_t}C_j(\bw_j,\by_j;\xi_{j,i})
	-\phi_j(\bw_j,\by_j)\right]\frac{\bx-\bw_j}{\gamma_j},
	\label{eq:value-noise}\\
	\cB(\bx,\bz)&\coloneqq\sum_{j=1}^K
	\left(\lambda_j^t+\beta_t\psi_j^{\bx}(\bw_j,\by_j)\right)\frac{\bx-\bw_j}{\gamma_j}
	-\sum_{j=1}^K\left(\lambda_j^t+\beta_tc_j^{\gamma_j}(\bx)\right)\nabla c_j^{\gamma_j}(\bx).
	\label{eq:plugin-bias}
\end{align}
By the definition of $\psi_j^{\bx}$ and \eqref{eq:value-noise}, the sum in \eqref{eq:inexact-oracle} satisfies
\begin{align*}
	&\sum_{j=1}^K\left(\lambda_j^t+\beta_t\left[\frac{1}{m_t}\sum_{i=1}^{m_t}
	C_j(\bw_j,\by_j;\xi_{j,i})+\frac{1}{2\gamma_j}\norm{\bw_j-\bx}^2\right]\right)
	\frac{\bx-\bw_j}{\gamma_j}\\
	&\qquad=\sum_{j=1}^K\left(\lambda_j^t+\beta_t\psi_j^{\bx}(\bw_j,\by_j)\right)
	\frac{\bx-\bw_j}{\gamma_j}+\cV(\bx,\bz;\zeta).
\end{align*}
Since $\nabla F_t(\bx)=\nabla g(\bx)+\sum_{j=1}^K\left(\lambda_j^t+\beta_tc_j^{\gamma_j}(\bx)\right)\nabla c_j^{\gamma_j}(\bx)$, the estimator \eqref{eq:inexact-oracle} admits the following~decomposition
\begin{align}
	\cA(\bx,\bz;\zeta)=\nabla F_t(\bx)+\cB(\bx,\bz)
	+\cU(\bx;\xi_0)+\cV(\bx,\bz;\zeta).
	\label{eq:oracle-split}
\end{align}
For $k=0,\dots,N_t$, define
\begin{align}
	\be^{t,k}\coloneqq\bd^{t,k}-\nabla F_t(\bx^{t,k})-\cB(\bx^{t,k},\bz^{t,k}).
	\label{eq:tracked-error}
\end{align}
\underline{Step 2.} The optimality condition of \eqref{eq:pstorm-update} gives us
\begin{align}
	\frac{\bx^{t,k}-\bx^{t,k+1}}{s_t}-\bd^{t,k}\in\partial h(\bx^{t,k+1}),
	\label{eq:pstorm-opt}
\end{align}
and the convexity of $h(\cdot)$ implies
\begin{align}
	h(\bx^{t,k})\ge h(\bx^{t,k+1})
	+\left(\frac{\bx^{t,k}-\bx^{t,k+1}}{s_t}-\bd^{t,k}\right)^\top
	\left(\bx^{t,k}-\bx^{t,k+1}\right).
	\label{eq:h-subgrad}
\end{align}
Since $\nabla g(\cdot)$ is $L_g$-Lipschitz by \Cref{ass:oracle}, calculation in \Cref{lem:smooth-para} implies that $\nabla F_t(\cdot)$ is $L_t$-Lipschitz, and the descent lemma gives us
\begin{align}
	F_t(\bx^{t,k+1})\le F_t(\bx^{t,k})
	+\nabla F_t(\bx^{t,k})^\top\left(\bx^{t,k+1}-\bx^{t,k}\right)
	+\frac{L_t}{2}\norm{\bx^{t,k+1}-\bx^{t,k}}^2.
	\label{eq:descent-lemma}
\end{align}
Adding \eqref{eq:h-subgrad} and \eqref{eq:descent-lemma} and substituting the definition of $\bd^{t,k}$ from \eqref{eq:tracked-error}, we obtain
\begin{align*}
	&\cL_{\beta_t}^{\bgamma}(\bx^{t,k+1},\bl^t)
	-\cL_{\beta_t}^{\bgamma}(\bx^{t,k},\bl^t)\\
	&\quad\le-\left(\frac{1}{s_t}-\frac{L_t}{2}\right)
	\norm{\bx^{t,k+1}-\bx^{t,k}}^2
	+\left(\be^{t,k}+\cB(\bx^{t,k},\bz^{t,k})\right)^\top
	\left(\bx^{t,k}-\bx^{t,k+1}\right).
\end{align*}
The Young's inequality $(\ba+\bb)^\top\br\le s_t\norm{\ba}^2+s_t\norm{\bb}^2+\frac{1}{2s_t}\norm{\br}^2$ and $s_t\le1/(2L_t)$ give us
\begin{align}
	&\cL_{\beta_t}^{\bgamma}(\bx^{t,k+1},\bl^t)
	-\cL_{\beta_t}^{\bgamma}(\bx^{t,k},\bl^t)\nonumber\\
	&\quad\le-\frac{1}{4s_t}\norm{\bx^{t,k+1}-\bx^{t,k}}^2
	+s_t\norm{\be^{t,k}}^2
	+s_t\norm{\cB(\bx^{t,k},\bz^{t,k})}^2.
	\label{eq:descent-step}
\end{align}
Taking conditional expectation $\E_t[\cdot]$ over \eqref{eq:descent-step}, summing over $k=0,\dots,N_t-1$, we obtain
\begin{align}
	\frac{1}{4s_t}\sum_{k=0}^{N_t-1}
	\E_t\!\left[\norm{\bx^{t,k+1}-\bx^{t,k}}^2\right]
	&\le D_t+s_t\sum_{k=0}^{N_t-1}\E_t\!\left[\norm{\be^{t,k}}^2\right]
	+s_t\sum_{k=0}^{N_t-1}
	\E_t\!\left[\norm{\cB(\bx^{t,k},\bz^{t,k})}^2\right],
	\label{eq:descent-sum}
\end{align}
where we recall $D_t\coloneqq\cL_{\beta_t}^{\bgamma}(\bx^{t},\bl^t)-\inf_{\bx\in\R^d}\cL_{\beta_t}^{\bgamma}(\bx,\bl^t)$.

\underline{Step 3.} Since $\cL_{\beta_t}^{\bgamma}(\cdot,\bl^t)=F_t(\cdot)+h(\cdot)$ with $F_t(\cdot)$ differentiable, \eqref{eq:tracked-error} and \eqref{eq:pstorm-opt} give
\begin{align}
	\nabla F_t(\bx^{t,k+1})
	+\frac{\bx^{t,k}-\bx^{t,k+1}}{s_t}-\bd^{t,k}
	&=\nabla F_t(\bx^{t,k+1})-\nabla F_t(\bx^{t,k})
	+\frac{\bx^{t,k}-\bx^{t,k+1}}{s_t}\nonumber\\
	&\quad-\cB(\bx^{t,k},\bz^{t,k})-\be^{t,k}
	\in\partial_{\bx}\cL_{\beta_t}^{\bgamma}(\bx^{t,k+1},\bl^t).
	\label{eq:subdiff-element}
\end{align}
It follows from \eqref{eq:subdiff-element} that
\begin{align}
	\dist\!\left(\bzero,\partial_{\bx}
	\cL_{\beta_t}^{\bgamma}(\bx^{t,k+1},\bl^t)\right)
	\le\left(L_t+\frac{1}{s_t}\right)
	\norm{\bx^{t,k+1}-\bx^{t,k}}
	+\norm{\cB(\bx^{t,k},\bz^{t,k})}
	+\norm{\be^{t,k}}.
	\label{eq:stationarity-conversion}
\end{align}
Since $\bx^{t+1}=\bx^{t,\tau+1}$ with $\tau$ uniform on $\{0,1,\dots,N_t-1\}$, taking square and conditional expectation $\E_t[\cdot]$ over \eqref{eq:stationarity-conversion} leads to 
\begin{align}
	&\E_t\!\left[\dist^2\!\left(\bzero,\partial_{\bx}
	\cL_{\beta_t}^{\bgamma}(\bx^{t+1},\bl^t)\right)\right]\nonumber\\
	&\le\frac{3}{N_t}\left(L_t+\frac{1}{s_t}\right)^2
	\sum_{k=0}^{N_t-1}\E_t\!\left[\norm{\bx^{t,k+1}-\bx^{t,k}}^2\right]
	+\frac{3}{N_t}\sum_{k=0}^{N_t-1}
	\E_t\!\left[\norm{\cB(\bx^{t,k},\bz^{t,k})}^2\right]\nonumber\\
	&\qquad+\frac{3}{N_t}\sum_{k=0}^{N_t-1}
	\E_t\!\left[\norm{\be^{t,k}}^2\right].
	\label{eq:stationarity-average}
\end{align}

\underline{Step 4.} We next bound the last term in \eqref{eq:descent-sum} involving $\cB(\cdot, \cdot)$. Adding and subtracting in \eqref{eq:plugin-bias} the sum of $\left(\lambda_j^t+\beta_tc_j^{\gamma_j}(\bx^{t,k})\right)\gamma_j^{-1}(\bx^{t,k}-\bw_j^{t,k})$ over $j\in[K]$, and using $\nabla c_j^{\gamma_j}(\bx^{t,k})=\gamma_j^{-1}(\bx^{t,k}-\bw_j^*(\bx^{t,k}))$, we obtain
\begin{align}
	\cB(\bx^{t,k},\bz^{t,k})
	={}&\sum_{j=1}^K\left(\lambda_j^t+\beta_tc_j^{\gamma_j}(\bx^{t,k})\right)
	\frac{\bw_j^*(\bx^{t,k})-\bw_j^{t,k}}{\gamma_j}\nonumber\\
	&+\beta_t\sum_{j=1}^K\left(
	\psi_j^{\bx^{t,k}}(\bw_j^{t,k},\by_j^{t,k})
	-c_j^{\gamma_j}(\bx^{t,k})\right)
	\frac{\bx^{t,k}-\bw_j^{t,k}}{\gamma_j}.
	\label{eq:bias-split}
\end{align}
Recall that $\abs{c_j^{\gamma_j}(\bx^{t,k})}\le\bar B_j$, and by \eqref{eq:w-distance}, it holds that
\begin{align}
	\E_t\bigg[\Big\|\sum_{j=1}^K\left(\lambda_j^t
	+\beta_tc_j^{\gamma_j}(\bx^{t,k})\right)
	\frac{\bw_j^*(\bx^{t,k})-\bw_j^{t,k}}{\gamma_j}\Big\|^2\bigg]
	\le8K\sum_{j=1}^K\frac{\left(\abs{\lambda_j^t}
	+\beta_t\bar B_j\right)^2\varepsilon_j^t}{\mu_{w,j}\gamma_j^2}.
	\label{eq:bias-grad}
\end{align}
For the second sum in \eqref{eq:bias-split}, we decompose
\begin{align}
	\psi_j^{\bx^{t,k}}(\bw_j^{t,k},\by_j^{t,k})
	-c_j^{\gamma_j}(\bx^{t,k})
	={}&\left(\psi_j^{\bx^{t,k}}(\bw_j^{t,k},\by_j^{t,k})
	-m_j^{\bx^{t,k}}(\by_j^{t,k})\right)\nonumber\\
	&-\left(c_j^{\gamma_j}(\bx^{t,k})
	-m_j^{\bx^{t,k}}(\by_j^{t,k})\right).
	\label{eq:value-error-split}
\end{align}
Note that for $\bx\in\cX$ and $(\bw_j,\by_j)\in\cW_j(\bx)\times\cY_j$,
\begin{align}
	\norm{\nabla_{\bw_j}\psi_j^{\bx}(\bw_j,\by_j)}
	\le\norm{\nabla_{\bx}\phi_j(\bw_j,\by_j)}
	+\frac{\norm{\bw_j-\bx}}{\gamma_j}
	\le4B_j,
	\label{eq:psi-grad-bound}
\end{align}
where the last step uses \eqref{eq:phi-grad-ball} and $\norm{\bw_j-\bx}\le2\gamma_jB_j$. The definition of $\bw_j^-$ gives $m_j^{\bx^{t,k}}(\by_j^{t,k})=\psi_j^{\bx^{t,k}}\!\left(\bw_j^-(\bx^{t,k},\by_j^{t,k}),\by_j^{t,k}\right)$. Taking square and conditional expectation $\E_t[\cdot]$ over \eqref{eq:value-error-split}, and using \eqref{eq:gap-bound}, \eqref{eq:minimax-precision}, and \eqref{eq:psi-grad-bound}, we obtain
\begin{align}
	&\E_t\!\left[\abs{\psi_j^{\bx^{t,k}}(\bw_j^{t,k},\by_j^{t,k})
	-c_j^{\gamma_j}(\bx^{t,k})}^2\right]\nonumber\\
	&\quad\le32B_j^2\,\E_t\!\left[\norm{\bw_j^{t,k}
	-\bw_j^-(\bx^{t,k},\by_j^{t,k})}^2\right]
	+2\Gamma_j\,\E_t\!\left[c_j^{\gamma_j}(\bx^{t,k})
	-m_j^{\bx^{t,k}}(\by_j^{t,k})\right]\nonumber\\
	&\quad\le\frac{192B_j^2\varepsilon_j^t}{\mu_{w,j}}
	+2\Gamma_j\varepsilon_j^t.
	\label{eq:value-error-moment}
\end{align}
Since $\gamma_j^{-1}\norm{\bx^{t,k}-\bw_j^{t,k}}\le2B_j$, \eqref{eq:value-error-moment} gives us
\begin{align}
	&\E_t\bigg[\Big\|\beta_t\sum_{j=1}^K\left(
	\psi_j^{\bx^{t,k}}(\bw_j^{t,k},\by_j^{t,k})
	-c_j^{\gamma_j}(\bx^{t,k})\right)
	\frac{\bx^{t,k}-\bw_j^{t,k}}{\gamma_j}\Big\|^2\bigg]\nonumber\\
	&\quad\le4\beta_t^2K\sum_{j=1}^KB_j^2
	\left(\frac{192B_j^2}{\mu_{w,j}}+2\Gamma_j\right)\varepsilon_j^t.
	\label{eq:bias-value}
\end{align}
Combining \eqref{eq:bias-split}, \eqref{eq:bias-grad}, and \eqref{eq:bias-value}, we obtain
\begin{align}
	\E_t\!\left[\norm{\cB(\bx^{t,k},\bz^{t,k})}^2\right]
	\le2K\sum_{j=1}^K\left[
	\frac{8\left(\abs{\lambda_j^t}+\beta_t\bar B_j\right)^2}
	{\mu_{w,j}\gamma_j^2}
	+4\beta_t^2B_j^2\left(\frac{192B_j^2}{\mu_{w,j}}
	+2\Gamma_j\right)\right]\varepsilon_j^t.
	\label{eq:bias-moment}
\end{align}

\underline{Step 5.} It remains to bound $\sum_{k=0}^{N_t-1}\E_t[\norm{\be^{t,k}}^2]$ in \eqref{eq:stationarity-average}. By \eqref{eq:pstorm-momentum} and \eqref{eq:tracked-error},
\begin{align*}
	\be^{t,k+1}=\bv^{t,k}+(1-a_t)\left(\bd^{t,k}-\bu^{t,k}\right)
	-\nabla F_t(\bx^{t,k+1})-\cB(\bx^{t,k+1},\bz^{t,k+1}).
\end{align*}
Applying \eqref{eq:oracle-split} to $\bu^{t,k}$ and $\bv^{t,k}$, and substituting $\bd^{t,k}=\nabla F_t(\bx^{t,k})+\cB(\bx^{t,k},\bz^{t,k})+\be^{t,k}$, we obtain
\begin{align}
	\be^{t,k+1}={}&(1-a_t)\be^{t,k}
	+\cU(\bx^{t,k+1};\xi_0^{t,k})-(1-a_t)\cU(\bx^{t,k};\xi_0^{t,k})\nonumber\\
	&+\cV(\bx^{t,k+1},\bz^{t,k+1};\zeta^{t,k})
	-(1-a_t)\cV(\bx^{t,k},\bz^{t,k};\zeta^{t,k}),
	\label{eq:error-recursion}
\end{align}
where $\zeta^{t,k}=\left(\xi_0^{t,k},\{\xi_{j,i}^{t,k}\}_{j\in[K],\,i\in[m_t]}\right)$. Taking square and conditional expectation $\E_{t,k}[\cdot]$ over \eqref{eq:error-recursion}, and using the $\cF_{t,k}$-measurability of $\be^{t,k}$, we obtain
\begin{align}
	\E_{t,k}\!\left[\norm{\be^{t,k+1}}^2\right]={}&(1-a_t)^2\norm{\be^{t,k}}^2\nonumber\\
	&+\E_{t,k}\!\left[\norm{\cU(\bx^{t,k+1};\xi_0^{t,k})
	-(1-a_t)\cU(\bx^{t,k};\xi_0^{t,k})}^2\right]\nonumber\\
	&+\E_{t,k}\!\left[\norm{\cV(\bx^{t,k+1},\bz^{t,k+1};\zeta^{t,k})
	-(1-a_t)\cV(\bx^{t,k},\bz^{t,k};\zeta^{t,k})}^2\right]\nonumber\\
	&+2(1-a_t)\left(\be^{t,k}\right)^\top\E_{t,k}\!\left[
	\cU(\bx^{t,k+1};\xi_0^{t,k})-(1-a_t)\cU(\bx^{t,k};\xi_0^{t,k})\right]\nonumber\\
	&+2(1-a_t)\left(\be^{t,k}\right)^\top\E_{t,k}\!\left[
	\cV(\bx^{t,k+1},\bz^{t,k+1};\zeta^{t,k})
	-(1-a_t)\cV(\bx^{t,k},\bz^{t,k};\zeta^{t,k})\right]\nonumber\\
	&+2\E_{t,k}\Big[\left(\cU(\bx^{t,k+1};\xi_0^{t,k})
	-(1-a_t)\cU(\bx^{t,k};\xi_0^{t,k})\right)^\top\nonumber\\
	&\qquad\times\Big(\cV(\bx^{t,k+1},\bz^{t,k+1};\zeta^{t,k})
	-(1-a_t)\cV(\bx^{t,k},\bz^{t,k};\zeta^{t,k})\Big)\Big].
	\label{eq:error-square}
\end{align}
Since $\bx^{t,k}$ and $\bx^{t,k+1}$ are $\cF_{t,k}$-measurable and $\zeta^{t,k}$ is independent of $\cF_{t,k}\vee\sigma(\bz^{t,k+1})$, \Cref{ass:oracle}~gives
\begin{align}
	\E_{t,k}\!\left[\cU(\bx^{t,k+r};\xi_0^{t,k})\right]=\bzero,
	\qquad
	\E_{t,k}\!\left[\cV(\bx^{t,k+r},\bz^{t,k+r};\zeta^{t,k})\right]=\bzero
	\label{eq:centering}
\end{align}
for $r\in\{0,1\}$. Substituting \eqref{eq:centering} with $r=1$ and $r=0$ into the fourth and the fifth terms of \eqref{eq:error-square}, we have
\begin{align*}
	&2(1-a_t)\left(\be^{t,k}\right)^\top\E_{t,k}\!\left[
	\cU(\bx^{t,k+1};\xi_0^{t,k})-(1-a_t)\cU(\bx^{t,k};\xi_0^{t,k})\right]=0,\\
	&2(1-a_t)\left(\be^{t,k}\right)^\top\E_{t,k}\!\left[
	\cV(\bx^{t,k+1},\bz^{t,k+1};\zeta^{t,k})
	-(1-a_t)\cV(\bx^{t,k},\bz^{t,k};\zeta^{t,k})\right]=0.
\end{align*}
Set $\cH_{t,k}\coloneqq\cF_{t,k}\vee\sigma(\bz^{t,k+1})$ and then both $\cV(\bx^{t,k+1},\bz^{t,k+1};\zeta^{t,k})$ and $\cV(\bx^{t,k},\bz^{t,k};\zeta^{t,k})$ are $\cH_{t,k}\vee\sigma(\{\xi_{j,i}^{t,k}\})$-measurable, whereas $\xi_0^{t,k}$ is independent of $\cH_{t,k}\vee\sigma(\{\xi_{j,i}^{t,k}\})$. The tower property and \Cref{ass:oracle} imply
\begin{align*}
	&\E_{t,k}\Big[\left(\cU(\bx^{t,k+1};\xi_0^{t,k})
	-(1-a_t)\cU(\bx^{t,k};\xi_0^{t,k})\right)^\top\\
	&\qquad\times\Big(\cV(\bx^{t,k+1},\bz^{t,k+1};\zeta^{t,k})
	-(1-a_t)\cV(\bx^{t,k},\bz^{t,k};\zeta^{t,k})\Big)\Big]\\
	&\quad=\E_{t,k}\bigg[\E\!\left[\cU(\bx^{t,k+1};\xi_0^{t,k})
	-(1-a_t)\cU(\bx^{t,k};\xi_0^{t,k})\ \Big|\ \cH_{t,k}\vee\sigma(\{\xi_{j,i}^{t,k}\})\right]^\top\\
	&\qquad\times\Big(\cV(\bx^{t,k+1},\bz^{t,k+1};\zeta^{t,k})
	-(1-a_t)\cV(\bx^{t,k},\bz^{t,k};\zeta^{t,k})\Big)\bigg]=0.
\end{align*}
Therefore \eqref{eq:error-square} becomes
\begin{align}
	\E_{t,k}\!\left[\norm{\be^{t,k+1}}^2\right]={}&(1-a_t)^2\norm{\be^{t,k}}^2\nonumber\\
	&+\E_{t,k}\!\left[\norm{\cU(\bx^{t,k+1};\xi_0^{t,k})
	-(1-a_t)\cU(\bx^{t,k};\xi_0^{t,k})}^2\right]\nonumber\\
	&+\E_{t,k}\!\left[\norm{\cV(\bx^{t,k+1},\bz^{t,k+1};\zeta^{t,k})
	-(1-a_t)\cV(\bx^{t,k},\bz^{t,k};\zeta^{t,k})}^2\right].
	\label{eq:error-exact}
\end{align}

The bounded variance and the mean-square smoothness in \Cref{ass:oracle} imply
\begin{align}
	&\E_{t,k}\!\left[\norm{\cU(\bx^{t,k+1};\xi_0^{t,k})
	-(1-a_t)\cU(\bx^{t,k};\xi_0^{t,k})}^2\right]\nonumber\\
	&\quad\le2a_t^2\E_{t,k}\!\left[\norm{\cU(\bx^{t,k+1};\xi_0^{t,k})}^2\right]
	+2(1-a_t)^2\E_{t,k}\!\left[\norm{\cU(\bx^{t,k+1};\xi_0^{t,k})
	-\cU(\bx^{t,k};\xi_0^{t,k})}^2\right]\nonumber\\
	&\quad\le2a_t^2\sigma_G^2+2(1-a_t)^2L_g^2\norm{\bx^{t,k+1}-\bx^{t,k}}^2.
	\label{eq:grad-noise-bound}
\end{align}
Splitting the third term in \eqref{eq:error-exact} at $a_t\cV(\bx^{t,k+1},\bz^{t,k+1};\zeta^{t,k})$,
\begin{align}
	&\E_{t,k}\!\left[\norm{\cV(\bx^{t,k+1},\bz^{t,k+1};\zeta^{t,k})
	-(1-a_t)\cV(\bx^{t,k},\bz^{t,k};\zeta^{t,k})}^2\right]\nonumber\\
	&\quad\le2a_t^2\E_{t,k}\!\left[\norm{\cV(\bx^{t,k+1},\bz^{t,k+1};\zeta^{t,k})}^2\right]\nonumber\\
	&\qquad+2(1-a_t)^2\E_{t,k}\!\left[\norm{\cV(\bx^{t,k+1},\bz^{t,k+1};\zeta^{t,k})
	-\cV(\bx^{t,k},\bz^{t,k};\zeta^{t,k})}^2\right].
	\label{eq:value-split}
\end{align}
By definition of $ \cV(\cdot) $, \Cref{ass:oracle} together with $\norm{\bx^{t,k+1}-\bw_j^{t,k+1}}\le2\gamma_jB_j$, we obtain
\begin{align}
	&\E_{t,k}\!\left[\norm{\cV(\bx^{t,k+1},\bz^{t,k+1};\zeta^{t,k})}^2\right]\nonumber\\
	&\quad\le\beta_t^2K\sum_{j=1}^K\E_{t,k}\bigg[
	\abs{\frac{1}{m_t}\sum_{i=1}^{m_t}
	C_j(\bw_j^{t,k+1},\by_j^{t,k+1};\xi_{j,i}^{t,k})
	-\phi_j(\bw_j^{t,k+1},\by_j^{t,k+1})}^2
	\norm{\frac{\bx^{t,k+1}-\bw_j^{t,k+1}}{\gamma_j}}^2\bigg]\nonumber\\
	&\quad\le4\beta_t^2K\sum_{j=1}^KB_j^2\,\E_{t,k}\bigg[
	\E\bigg[\abs{\frac{1}{m_t}\sum_{i=1}^{m_t}
	C_j(\bw_j^{t,k+1},\by_j^{t,k+1};\xi_{j,i}^{t,k})
	-\phi_j(\bw_j^{t,k+1},\by_j^{t,k+1})}^2
	\ \Big|\ \cH_{t,k}\bigg]\bigg]\nonumber\\
	&\quad=\frac{4\beta_t^2K}{m_t^2}\sum_{j=1}^KB_j^2\,\E_{t,k}\bigg[
	\sum_{i=1}^{m_t}\E\bigg[
	\abs{C_j(\bw_j^{t,k+1},\by_j^{t,k+1};\xi_{j,i}^{t,k})
	-\phi_j(\bw_j^{t,k+1},\by_j^{t,k+1})}^2
	\ \Big|\ \cH_{t,k}\bigg]\bigg]\nonumber\\
	&\quad\le\frac{4\beta_t^2K}{m_t}\sum_{j=1}^KB_j^2
	\left(\sigma_{C_j}^0\right)^2.
	\label{eq:value-point}
\end{align}
Next, by definition of $ \cV(\cdot) $, we have
\begin{align*}
	&\cV(\bx^{t,k+1},\bz^{t,k+1};\zeta^{t,k})-\cV(\bx^{t,k},\bz^{t,k};\zeta^{t,k})\\
	&\quad=\beta_t\sum_{j=1}^K\bigg[\frac{1}{m_t}\sum_{i=1}^{m_t}
	C_j(\bw_j^{t,k+1},\by_j^{t,k+1};\xi_{j,i}^{t,k})
	-\phi_j(\bw_j^{t,k+1},\by_j^{t,k+1})\\
	&\qquad\qquad-\frac{1}{m_t}\sum_{i=1}^{m_t}
	C_j(\bw_j^{t,k},\by_j^{t,k};\xi_{j,i}^{t,k})
	+\phi_j(\bw_j^{t,k},\by_j^{t,k})\bigg]
	\frac{\bx^{t,k+1}-\bw_j^{t,k+1}}{\gamma_j}\\
	&\qquad+\beta_t\sum_{j=1}^K\bigg[\frac{1}{m_t}\sum_{i=1}^{m_t}
	C_j(\bw_j^{t,k},\by_j^{t,k};\xi_{j,i}^{t,k})
	-\phi_j(\bw_j^{t,k},\by_j^{t,k})\bigg]
	\left(\frac{\bx^{t,k+1}-\bw_j^{t,k+1}}{\gamma_j}
	-\frac{\bx^{t,k}-\bw_j^{t,k}}{\gamma_j}\right).
\end{align*}
Taking square and conditional expectation $\E_t[\cdot]$ on both sides, we obtain
\begin{align}
	&\E_t\!\left[\norm{\cV(\bx^{t,k+1},\bz^{t,k+1};\zeta^{t,k})
	-\cV(\bx^{t,k},\bz^{t,k};\zeta^{t,k})}^2\right]\nonumber\\
	&\quad\le8\beta_t^2K\sum_{j=1}^KB_j^2\,\E_t\bigg[
	\bigg|\frac{1}{m_t}\sum_{i=1}^{m_t}
	C_j(\bw_j^{t,k+1},\by_j^{t,k+1};\xi_{j,i}^{t,k})
	-\phi_j(\bw_j^{t,k+1},\by_j^{t,k+1})\nonumber\\
	&\qquad\qquad-\frac{1}{m_t}\sum_{i=1}^{m_t}
	C_j(\bw_j^{t,k},\by_j^{t,k};\xi_{j,i}^{t,k})
	+\phi_j(\bw_j^{t,k},\by_j^{t,k})\bigg|^2\bigg]\nonumber\\
	&\qquad+2\beta_t^2K\sum_{j=1}^K\E_t\bigg[
	\bigg|\frac{1}{m_t}\sum_{i=1}^{m_t}
	C_j(\bw_j^{t,k},\by_j^{t,k};\xi_{j,i}^{t,k})
	-\phi_j(\bw_j^{t,k},\by_j^{t,k})\bigg|^2\nonumber\\
	&\qquad\qquad\times\norm{\frac{\bx^{t,k+1}-\bw_j^{t,k+1}}{\gamma_j}
	-\frac{\bx^{t,k}-\bw_j^{t,k}}{\gamma_j}}^2\bigg].
	\label{eq:value-diff-split}
\end{align}
Since $\bw_j^{t,k+1}$, $\bw_j^{t,k}$, and $\by_j^{t,k}$ are $\cH_{t,k}$-measurable, \Cref{ass:oracle} and the tower property give us
\begin{align}
	&\E_t\bigg[\bigg|\frac{1}{m_t}\sum_{i=1}^{m_t}
	C_j(\bw_j^{t,k},\by_j^{t,k};\xi_{j,i}^{t,k})
	-\phi_j(\bw_j^{t,k},\by_j^{t,k})\bigg|^2
	\norm{\frac{\bx^{t,k+1}-\bw_j^{t,k+1}}{\gamma_j}
	-\frac{\bx^{t,k}-\bw_j^{t,k}}{\gamma_j}}^2\bigg]\nonumber\\
	&\quad=\E_t\bigg[\norm{\frac{\bx^{t,k+1}-\bw_j^{t,k+1}}{\gamma_j}
	-\frac{\bx^{t,k}-\bw_j^{t,k}}{\gamma_j}}^2\nonumber\\
	&\qquad\qquad\times\E\bigg[\bigg|\frac{1}{m_t}\sum_{i=1}^{m_t}
	C_j(\bw_j^{t,k},\by_j^{t,k};\xi_{j,i}^{t,k})
	-\phi_j(\bw_j^{t,k},\by_j^{t,k})\bigg|^2
	\ \Big|\ \cH_{t,k}\bigg]\bigg]\nonumber\\
	&\quad\le\frac{\left(\sigma_{C_j}^0\right)^2}{m_t}\,
	\E_t\!\left[\norm{\frac{\bx^{t,k+1}-\bw_j^{t,k+1}}{\gamma_j}
	-\frac{\bx^{t,k}-\bw_j^{t,k}}{\gamma_j}}^2\right]\nonumber\\
	&\quad\le\frac{\left(\sigma_{C_j}^0\right)^2}{m_t}
	\left(\frac{26}{\gamma_j^2}\E_t\!\left[\norm{\bx^{t,k+1}-\bx^{t,k}}^2\right]
	+\frac{96\varepsilon_j^t}{\mu_{w,j}\gamma_j^2}\right),
	\label{eq:value-diff-second}
\end{align}
where the last step uses $\norm{\ba+\bb}^2\le2\norm{\ba}^2+2\norm{\bb}^2$ and \eqref{eq:w-difference}.

\underline{Step 6.} If $\phi_j(\bw_j,\cdot)$ is concave-only for each $\bw_j\in\R^d$, then \Cref{ass:oracle} give us
\begin{align}
	&\E_t\bigg[\bigg|\frac{1}{m_t}\sum_{i=1}^{m_t}
	C_j(\bw_j^{t,k+1},\by_j^{t,k+1};\xi_{j,i}^{t,k})
	-\phi_j(\bw_j^{t,k+1},\by_j^{t,k+1})\nonumber\\
	&\qquad\qquad-\frac{1}{m_t}\sum_{i=1}^{m_t}
	C_j(\bw_j^{t,k},\by_j^{t,k};\xi_{j,i}^{t,k})
	+\phi_j(\bw_j^{t,k},\by_j^{t,k})\bigg|^2\bigg]
	\le\frac{4\left(\sigma_{C_j}^0\right)^2}{m_t}.
	\label{eq:value-diff-first-c}
\end{align}
Substituting \eqref{eq:value-diff-second} and \eqref{eq:value-diff-first-c} into \eqref{eq:value-diff-split}, we obtain
\begin{align}
	&\E_t\!\left[\norm{\cV(\bx^{t,k+1},\bz^{t,k+1};\zeta^{t,k})
	-\cV(\bx^{t,k},\bz^{t,k};\zeta^{t,k})}^2\right]\nonumber\\
	&\quad\le\frac{52\beta_t^2K}{m_t}\sum_{j=1}^K
	\frac{\left(\sigma_{C_j}^0\right)^2}{\gamma_j^2}
	\E_t\!\left[\norm{\bx^{t,k+1}-\bx^{t,k}}^2\right]\nonumber\\
	&\qquad+\frac{32\beta_t^2K}{m_t}\sum_{j=1}^KB_j^2
	\left(\sigma_{C_j}^0\right)^2
	+\frac{192\beta_t^2K}{m_t}\sum_{j=1}^K
	\frac{\left(\sigma_{C_j}^0\right)^2\varepsilon_j^t}{\mu_{w,j}\gamma_j^2}.
	\label{eq:value-diff-c}
\end{align}
Taking conditional expectation $\E_t[\cdot]$ of \eqref{eq:error-exact} and substituting \eqref{eq:grad-noise-bound}, \eqref{eq:value-split}, \eqref{eq:value-point}, and \eqref{eq:value-diff-c}, we deduce that
\begin{align}
	\E_t\!\left[\norm{\be^{t,k+1}}^2\right]
	&\le(1-a_t)^2\E_t\!\left[\norm{\be^{t,k}}^2\right]
	+2a_t^2\sigma_G^2
	+\frac{8a_t^2\beta_t^2K}{m_t}\sum_{j=1}^KB_j^2
	\left(\sigma_{C_j}^0\right)^2\nonumber\\
	&\qquad+2(1-a_t)^2\left[L_g^2+\frac{52\beta_t^2K}{m_t}\sum_{j=1}^K
	\frac{\left(\sigma_{C_j}^0\right)^2}{\gamma_j^2}\right]
	\E_t\!\left[\norm{\bx^{t,k+1}-\bx^{t,k}}^2\right]\nonumber\\
	&\qquad+\frac{64(1-a_t)^2\beta_t^2K}{m_t}\sum_{j=1}^KB_j^2
	\left(\sigma_{C_j}^0\right)^2
	+\frac{384(1-a_t)^2\beta_t^2K}{m_t}\sum_{j=1}^K
	\frac{\left(\sigma_{C_j}^0\right)^2\varepsilon_j^t}{\mu_{w,j}\gamma_j^2}.
	\label{eq:error-recursion-c}
\end{align}
Since $(1-a_t)^2\le1-a_t$, rearranging \eqref{eq:error-recursion-c} and summing over $k=0,\dots,N_t-1$ give us
\begin{align}
	a_t\sum_{k=0}^{N_t-1}\E_t\!\left[\norm{\be^{t,k}}^2\right]
	&\le\E_t\!\left[\norm{\be^{t,0}}^2\right]
	+2N_ta_t^2\sigma_G^2
	+\frac{8N_ta_t^2\beta_t^2K}{m_t}\sum_{j=1}^KB_j^2
	\left(\sigma_{C_j}^0\right)^2\nonumber\\
	&\qquad+2\left[L_g^2+\frac{52\beta_t^2K}{m_t}\sum_{j=1}^K
	\frac{\left(\sigma_{C_j}^0\right)^2}{\gamma_j^2}\right]
	\sum_{k=0}^{N_t-1}\E_t\!\left[\norm{\bx^{t,k+1}-\bx^{t,k}}^2\right]\nonumber\\
	&\qquad+\frac{64N_t\beta_t^2K}{m_t}\sum_{j=1}^KB_j^2
	\left(\sigma_{C_j}^0\right)^2
	+\frac{384N_t\beta_t^2K}{m_t}\sum_{j=1}^K
	\frac{\left(\sigma_{C_j}^0\right)^2\varepsilon_j^t}{\mu_{w,j}\gamma_j^2}.
	\label{eq:error-sum-c}
\end{align}
By \eqref{eq:oracle-split}, \eqref{eq:tracked-error}, and the initialization $\bd^{t, 0}$ in \Cref{alg:ipstorm},
\begin{align}
	\E_t\!\left[\norm{\be^{t,0}}^2\right]
	&=\E_t\bigg[\Big\|\frac{1}{m_{0,t}}\sum_{i=1}^{m_{0,t}}
	\left(\cU(\bx^{t,0};\xi_{0,i})
	+\cV(\bx^{t,0},\bz^{t,0};\zeta_i)\right)\Big\|^2\bigg]\nonumber\\
	&=\frac{1}{m_{0,t}}
	\E_t\!\left[\norm{\cU(\bx^{t,0};\xi_{0,1})
	+\cV(\bx^{t,0},\bz^{t,0};\zeta_1)}^2\right]\nonumber\\
	&\le\frac{2}{m_{0,t}}
	\E_t\!\left[\norm{\cU(\bx^{t,0};\xi_{0,1})}^2\right]
	+\frac{2}{m_{0,t}}
	\E_t\!\left[\norm{\cV(\bx^{t,0},\bz^{t,0};\zeta_1)}^2\right]\nonumber\\
	&\le\frac{2\sigma_G^2}{m_{0,t}}
	+\frac{8\beta_t^2K}{m_{0,t}m_t}\sum_{j=1}^KB_j^2
	\left(\sigma_{C_j}^0\right)^2.
	\label{eq:error-init}
\end{align}
Substituting \eqref{eq:error-init} into \eqref{eq:error-sum-c}, dividing by $a_t$, and applying \eqref{eq:descent-sum}, we obtain
\begin{align}
	&\left(\frac{1}{4s_t}-\frac{2s_t}{a_t}\left[L_g^2
	+\frac{52\beta_t^2K}{m_t}\sum_{j=1}^K
	\frac{\left(\sigma_{C_j}^0\right)^2}{\gamma_j^2}\right]\right)
	\sum_{k=0}^{N_t-1}\E_t\!\left[\norm{\bx^{t,k+1}-\bx^{t,k}}^2\right]\nonumber\\
	&\le D_t+s_t\sum_{k=0}^{N_t-1}
	\E_t\!\left[\norm{\cB(\bx^{t,k},\bz^{t,k})}^2\right]
	+\frac{s_t}{a_t}\bigg[\frac{2\sigma_G^2}{m_{0,t}}
	+\frac{8\beta_t^2K}{m_{0,t}m_t}\sum_{j=1}^KB_j^2
	\left(\sigma_{C_j}^0\right)^2\nonumber\\
	&\qquad+2N_ta_t^2\sigma_G^2
	+\frac{8N_ta_t^2\beta_t^2K}{m_t}\sum_{j=1}^KB_j^2
	\left(\sigma_{C_j}^0\right)^2
	+\frac{64N_t\beta_t^2K}{m_t}\sum_{j=1}^KB_j^2
	\left(\sigma_{C_j}^0\right)^2\nonumber\\
	&\qquad+\frac{384N_t\beta_t^2K}{m_t}\sum_{j=1}^K
	\frac{\left(\sigma_{C_j}^0\right)^2\varepsilon_j^t}
	{\mu_{w,j}\gamma_j^2}\bigg].
	\label{eq:displacement-collect-c}
\end{align}
By \eqref{eq:step-size-c}, the coefficient on the left of \eqref{eq:displacement-collect-c} is at least $1/(8s_t)$. Substituting \eqref{eq:bias-moment}, \eqref{eq:error-sum-c}, and \eqref{eq:displacement-collect-c} into \eqref{eq:stationarity-average}, we obtain \eqref{eq:ipstorm-rate-c}. The proof for the strongly concave case is similar and is deferred to \Cref{sec:proof-ipstorm-sc}.
\end{proof}

\subsection{Stochastic overall complexity}\label{sec:stoch-overall}

We are ready to state the overall complexity of \Cref{alg:imeal} with
\Cref{alg:ipstorm} as its subroutine.

\begin{theorem}[Stochastic overall complexity]\label{thm:stoch-overall}
Let Assumptions~\ref{ass:smooth}, \ref{ass:regularity},
\ref{ass:bounded-D}, and~\ref{ass:oracle} hold, let
$\epsilon_c,\epsilon_{\cL}\in(0,1]$, let $\{\gamma_j\}_{j=1}^K$ and $\eta$ be given by \eqref{eq:eta-choice}, and let $T$ be chosen as in \Cref{thm:outer}. Set the parameters in
\Cref{alg:ipstorm} as
\begin{align}
	a_t&=\frac{\epsilon_{\cL}^2}{600\left(1+\sigma_G^2\right)},
	\qquad
	m_t=\left\lceil\frac{38400\beta_t^2K}{a_t\epsilon_{\cL}^2}
	\sum_{j=1}^KB_j^2\left(\sigma_{C_j}^0\right)^2\right\rceil,
	\nonumber\\
	s_t&=\min\left\{\frac{1}{2L_t},\ \frac14\left[
	\frac{a_t}{L_g^2+\frac{52\beta_t^2K}{m_t}
	\sum_{j=1}^K\left(\sigma_{C_j}^0\right)^2\gamma_j^{-2}}
	\right]^{1/2}\right\},
	\nonumber\\
	N_t&=\left\lceil\frac{285\bar D}{s_t\epsilon_{\cL}^2}\right\rceil,
	\qquad
	m_{0,t}=\left\lceil\frac{1}{N_ta_t^2}\right\rceil,
	\nonumber\\
	\varepsilon_j^t&=\min\left\{
	\frac{a_tm_t\gamma_j\epsilon_{\cL}^2}
	{460800\beta_t^2K^2\left(\sigma_{C_j}^0\right)^2},\
	\frac{\gamma_j\epsilon_{\cL}^2}
	{19200K^2\left(t\eta+\beta_t\bar B_j\right)^2},\
	\frac{\epsilon_{\cL}^2}
	{9600K^2\beta_t^2B_j^2\left(192\gamma_jB_j^2+\Gamma_j\right)}
	\right\},
	\label{eq:stoch-para-choice}
\end{align}
if $\phi_j(\bw_j,\cdot)$ is concave-only for each $j\in[K]$, and as
\begin{align}
	a_t&=\frac{\epsilon_{\cL}^2}
	{600\left(1+\sigma_G^2+\beta_t\epsilon_{\cL}\right)},
	\qquad
	m_t=\left\lceil\frac{4\beta_tK}{\epsilon_{\cL}}
	\sum_{j=1}^KB_j^2\left(\sigma_{C_j}^0\right)^2
	+\frac{1+\sigma_G^2+\beta_t\epsilon_{\cL}}{\epsilon_{\cL}^2}\right\rceil,
	\nonumber\\
	s_t&=\min\left\{\frac{1}{2L_t},\ \frac14\left[
	\frac{a_t}{L_g^2+\frac{\beta_t^2K}{m_t}\sum_{j=1}^K
	\left(96B_j^2\left(\sigma_{C_j}^1\right)^2
	\left(1+\kappa_{y,j}^2\right)
	+\frac{52\left(\sigma_{C_j}^0\right)^2}{\gamma_j^2}\right)}
	\right]^{1/2}\right\},\nonumber\\
	N_t&=\left\lceil\frac{285\bar D}{s_t\epsilon_{\cL}^2}\right\rceil,
	\qquad
	m_{0,t}=\left\lceil\frac{1}{N_ta_t^2}\right\rceil,
	\nonumber\\
	\varepsilon_j^t&=\min\left\{
	\frac{\epsilon_{\cL}^2}{8640000K^2\beta_t^2
	\left[32\gamma_jB_j^2\left(\sigma_{C_j}^1\right)^2
	+\frac{4B_j^2\left(\sigma_{C_j}^1\right)^2}{\mu_{y,j}}
	+\frac{16\left(\sigma_{C_j}^0\right)^2}{\gamma_j}\right]},\
	\frac{\gamma_j\epsilon_{\cL}^2}
	{19200K^2\left(t\eta+\beta_t\bar B_j\right)^2},\right.\nonumber\\
	&\qquad\qquad\left.
	\frac{\epsilon_{\cL}^2}
	{9600K^2\beta_t^2B_j^2\left(192\gamma_jB_j^2+\Gamma_j\right)}
	\right\},
	\label{eq:stoch-para-choice-sc}
\end{align}
if $\phi_j(\bw_j,\cdot)$ is strongly concave for each $j\in[K]$. Let each
subproblem \eqref{eq:stoch-minimax} be solved by Catalyst-Minimax. Then $\bx^{T+1}$ is an $(\epsilon_c,\epsilon_{\cL})$-KKT
point in expectation of \eqref{eq:problem}, and the total number of samples is
\begin{align}
	&\cO\Bigg(\frac{\bar DK^2}{\epsilon_{\cL}^4}
	\left(\frac{1+\nu^2\epsilon_c^{4\theta}}{\nu\epsilon_c^{2\theta}}\right)^2
	\log^3\!\left(\frac{1}{\nu\epsilon_c^{2\theta}}\right)
	\max\Bigg\{L_g+\frac{K\left(\nu^2\epsilon_c^{4\theta}+\sqrt K\right)}
	{\nu\epsilon_c^{2\theta+1}}
	\log\!\left(\frac{1}{\nu\epsilon_c^{2\theta}}\right),\nonumber\\
	&\qquad\qquad\frac{1}{\epsilon_{\cL}}
	\left[1+\sigma_G^2+\frac{\epsilon_{\cL}}{\nu\epsilon_c^{2\theta}}
	\log\!\left(\frac{1}{\nu\epsilon_c^{2\theta}}\right)\right]^{1/2}
	\left[L_g^2+\frac{\epsilon_{\cL}}{\nu\epsilon_c^{2\theta}}
	\log\!\left(\frac{1}{\nu\epsilon_c^{2\theta}}\right)
	\left(\frac{K}{\epsilon_c^2}\right.\right.\nonumber\\
	&\qquad\qquad\qquad\left.\left.
	+\frac{\sum_{j=1}^K\left(\sigma_{C_j}^1\right)^2
	\left(1+\kappa_{y,j}^2\right)}
	{\sum_{j=1}^K\left(\sigma_{C_j}^0\right)^2}\right)\right]^{1/2}\Bigg\}
	\nonumber\\
	&\qquad\times\sum_{j=1}^K\frac{\left(\sigma_{C_j}^1\right)^2}{\mu_{y,j}}
	\max\left\{\frac{\epsilon_c\left(\sigma_{C_j}^1\right)^2}{\sqrt K}
	+\frac{\left(\sigma_{C_j}^1\right)^2}{\mu_{y,j}}
	+\frac{\sqrt K\left(\sigma_{C_j}^0\right)^2}{\epsilon_c},\
	\frac{\sqrt K}{\epsilon_c}\right\}\nonumber\\
	&\qquad\qquad\times\log\!\left(\frac{K^{5/2}}
	{\mu_{y,j}\epsilon_c\epsilon_{\cL}^2}
	\left(\frac{1+\nu^2\epsilon_c^{4\theta}}{\nu\epsilon_c^{2\theta}}\right)^2
	\log^2\!\left(\frac{1}{\nu\epsilon_c^{2\theta}}\right)\right)\Bigg)
	\label{eq:total-stoch-sc}
\end{align}
if $\phi_j(\bw_j,\cdot)$ is strongly concave for each $j\in[K]$, and
\begin{align}
	&\cO\Bigg(\frac{\bar DK^5}{\epsilon_c^2\epsilon_{\cL}^6}
	\left(\frac{1+\nu^2\epsilon_c^{4\theta}}{\nu\epsilon_c^{2\theta}}\right)^4
	\log^5\!\left(\frac{1}{\nu\epsilon_c^{2\theta}}\right)
	\left[\sum_{j=1}^K\left(\sigma_{C_j}^1\right)^2
	\left(D_{y,j}^2+D_{w,j}^2\right)\right]\nonumber\\
	&\qquad\times\log\!\left(\frac{K^2}{\epsilon_{\cL}^2}
	\left(\frac{1+\nu^2\epsilon_c^{4\theta}}{\nu\epsilon_c^{2\theta}}\right)^2
	\log^2\!\left(\frac{1}{\nu\epsilon_c^{2\theta}}\right)\right)\nonumber\\
	&\qquad\times\max\left\{L_g
	+\frac{K\left(\nu^2\epsilon_c^{4\theta}+\sqrt K\right)}
	{\nu\epsilon_c^{2\theta+1}}
	\log\!\left(\frac{1}{\nu\epsilon_c^{2\theta}}\right),\
	\frac{L_g\sqrt{1+\sigma_G^2}}{\epsilon_{\cL}}
	+\frac{\epsilon_{\cL}\sqrt K}{\epsilon_c}\right\}\Bigg)
	\label{eq:total-stoch-c}
\end{align}
if $\phi_j(\bw_j,\cdot)$ is concave-only for each $j\in[K]$.
\end{theorem}

Given $\epsilon_{\cL}>0$, \Cref{thm:ipstorm} gives the inner iteration number $N_t=\Theta(\epsilon_{\cL}^{-2}\max\{\sigma^t\epsilon_c^{-1},\epsilon_{\cL}^{-1}\})$ and the accuracy $\varepsilon_j^t=\cO(\sigma^{-2t}\epsilon_c\epsilon_{\cL}^2)$ required of each minimax subproblem. \Cref{thm:ipstorm} also fixes the momentum weight $a_t=\Theta(\epsilon_{\cL}^2)$ and the initial batch size $m_{0,t}=\Theta(\epsilon_{\cL}^{-2}\min\{\sigma^{-t}\epsilon_c,\epsilon_{\cL}\})$. The sample size $m_t$ separates the two regimes, $\Theta(\sigma^{2t}\epsilon_{\cL}^{-4})$ in the concave-only case against $\Theta(\sigma^t\epsilon_{\cL}^{-1}+\epsilon_{\cL}^{-2})$ under strong concavity. At iteration $t$ of \Cref{alg:imeal}, \Cref{alg:ipstorm} draws $\widetilde\cO(N_tKm_t)$ samples in \eqref{eq:inexact-oracle} and $\widetilde\cO(N_t\sum_{j=1}^K(\varepsilon_j^t)^{-2})$ in \eqref{eq:stoch-minimax}. This count grows linearly in $m_t$ and quadratically in $1/\varepsilon_j^t$. Consequently, a larger $m_t$ or a smaller $\varepsilon_j^t$ propagates directly into \eqref{eq:total-stoch-sc} and \eqref{eq:total-stoch-c}. Overall, \Cref{thm:stoch-overall} gives the total sample complexities $\widetilde{\cO}(\epsilon_c^{-(6\theta+2)}\epsilon_{\cL}^{-4})$ in the strongly concave case and $\widetilde{\cO}(\epsilon_c^{-(8\theta+2)}\epsilon_{\cL}^{-6}\max\{\epsilon_c^{-(2\theta+1)},\epsilon_{\cL}^{-1}\})$ in the concave-only case. In particular, when $\theta=1/2$ and $\epsilon_c=\epsilon_{\cL}=\epsilon$, the complexities reduce to $\widetilde{\cO}(\epsilon^{-9})$ and $\widetilde{\cO}(\epsilon^{-14})$, respectively. The separation of $\epsilon^{-5}$ between the two complexities is attributable to the strong concavity of $\phi_j(\bw_j,\cdot)$. Under strong concavity, the accuracy dependence of \eqref{eq:stoch-minimax} improves from $(\varepsilon_j^t)^{-2}$ in \eqref{eq:lanli-c} to $(\varepsilon_j^t)^{-1}$ in \eqref{eq:lanli-sc}, which contributes a factor $\epsilon^{-3}$. Strong concavity also admits the variance reduction that lowers $m_t$ from $\Theta(\epsilon_{\cL}^{-4})$ to $\Theta(\epsilon_{\cL}^{-2})$, accounting for the remaining factor $\epsilon^{-2}$. The proof is similar to that of \Cref{thm:det-overall} in the deterministic case and is deferred to \Cref{sec:proof-stoch-overall}.
\bibliographystyle{plainnat}
\bibliography{references}

\appendix
\crefalias{section}{appendix}
\crefalias{subsection}{appendix}

\section{Sufficient conditions for \Cref{ass:regularity,ass:bounded-D}}\label{sec:examples}
In this section, we discuss sufficient conditions for \Cref{ass:regularity} and \Cref{ass:bounded-D}.

\subsection{Examples satisfying \Cref{ass:regularity}}

\emph{Affine equalities.} Consider $h(\cdot)=\delta_{\cX}(\cdot)$ and $c_j(\bx)=\ba_j^\top\bx-b_j$, and let $\bA = (\ba_1, \dots, \ba_K)^\top \in\R^{K\times d}$. Direct calculation shows $c_j^{\gamma_j}(\bx)=\ba_j^\top\bx-b_j-\frac{\gamma_j}{2}\norm{\ba_j}^2$ and thus $J_{\bc^{\bgamma}}(\bx)=\bA$. If $\bx^t\in\operatorname{int}(\cX)$ and $\bA$ has full row rank, then $\cN_{\cX}(\bx^t)=\{\bzero\}$ and
\begin{equation*}
 \dist\!\left(-\bA^\top\bc^{\bgamma}(\bx^t),\cN_{\cX}(\bx^t)\right)
 =\norm{\bA^\top\bc^{\bgamma}(\bx^t)}
 \ge\sigma_{\min}(\bA)\norm{\bc^{\bgamma}(\bx^t)}.
\end{equation*}
Thus, we have $(\nu_t,\theta_t)=(\sigma_{\min}(\bA),1/2)$.

\emph{Robust norm equalities.} Consider $h(\cdot)=\delta_{\cX}(\cdot)$ and
\begin{equation*}
 c_j(\bx)=\max_{\norm{\by_j}\le1}
 \left\langle\by_j,\bA_j\bx-\bb_j\right\rangle
 =\norm{\bA_j\bx-\bb_j},
\end{equation*}
and suppose that there exists $\bar\bx\in\cX$ such that $\bA_j\bar\bx=\bb_j$ for each $j\in[K]$. Since each $c_j(\cdot)$ is nonnegative and convex, it follows that $c_j^{\gamma_j}(\cdot)$ is nonnegative and convex with $c_j^{\gamma_j}(\bar\bx)=0$. For every $\bx\in\cX$ and $\bv\in\cN_{\cX}(\bx)$,the convexity of $c_j^{\gamma_j}(\cdot)$ together with property of normal cone lead to
\begin{align*}
 \operatorname{diam}(\cX)
 \norm{J_{\bc^{\bgamma}}(\bx)^\top\bc^{\bgamma}(\bx)+\bv}
 &\ge\left\langle J_{\bc^{\bgamma}}(\bx)^\top\bc^{\bgamma}(\bx)
 +\bv,\bx-\bar\bx\right\rangle\ge\norm{\bc^{\bgamma}(\bx)}^2.
\end{align*}
Taking infimum over all $\bv\in\cN_{\cX}(\bx)$ gives us $(\nu_t,\theta_t)=(1/\operatorname{diam}(\cX),1)$.

\emph{Robust homogeneous quadratic equalities.} Consider $h(\cdot)=\delta_{\cX}(\cdot)$ and a mapping $\bQ_j\colon\cY_j\to\bS^d$, where $\bS^d$ denotes the set of symmetric matrices in $\R^{d\times d}$, satisfying $2\bQ_j(\by_j)\succeq-\rho_j\bI$ for every $\by_j\in\cY_j$. Let $\bar\bx\in\cX$ be fixed and consider
\begin{equation*}
 c_j(\bx)=\max_{\by_j\in\cY_j}
 (\bx-\bar\bx)^\top\bQ_j(\by_j)(\bx-\bar\bx).
\end{equation*}
Note that $c_j^{\gamma_j}(\bar\bx+\tau\bu)=\tau^2c_j^{\gamma_j}(\bar\bx+\bu)$ and $c_j^{\gamma_j}(\bar\bx)=0$. Differentiating this identity at $\tau=1$ gives $\left\langle\nabla c_j^{\gamma_j}(\bx),\bx-\bar\bx\right\rangle=2c_j^{\gamma_j}(\bx)$. Similar to the previous example, for every $\bx\in\cX$ and $\bv\in\cN_{\cX}(\bx)$, it holds that
\begin{align*}
 \operatorname{diam}(\cX)
 \norm{J_{\bc^{\bgamma}}(\bx)^\top\bc^{\bgamma}(\bx)+\bv}
 &\ge\left\langle J_{\bc^{\bgamma}}(\bx)^\top\bc^{\bgamma}(\bx)
 +\bv,\bx-\bar\bx\right\rangle\ge2\norm{\bc^{\bgamma}(\bx)}^2.
\end{align*}
Hence, we have $(\nu_t,\theta_t)=(2/\operatorname{diam}(\cX),1)$.

\emph{Semialgebraic constraints.} Our last example is the semialgebraic case, established by \Cref{prop:semialgebraic-regularity}.

\begin{proposition}\label{prop:semialgebraic-regularity}
Let $h(\cdot) = \delta_{\cX}(\cdot)$ be the indicator function of a nonempty compact convex semialgebraic set $\cX$, let $\gamma_j \in (0, \rho_j^{-1})$ and let each $\phi_j(\cdot, \cdot)$ and each $\cY_j$ be semialgebraic. Suppose that
\begin{align}\label{eq:stat-implies-feas}
    \bzero \in J_{\bc^\bgamma}(\bx)^\top \bc^\bgamma(\bx) + \cN_\cX(\bx) \implies \bc^\bgamma(\bx) = \bzero, \qquad \forall \bx \in \cX.
\end{align}
Then \Cref{ass:regularity} holds with a constant $\nu > 0$ and an exponent $\theta \in [1/2, 1)$.
\end{proposition}

\begin{proof}
\underline{Step 1.} Since $c_j^{\gamma_j}(\cdot)$ is $C^1$ for $\gamma_j \in (0, \rho_j^{-1})$ and $\partial h(\bx) = \cN_\cX(\bx)$, the sum rule for a $C^1$ function plus a proper closed function gives, for every $\bx \in \cX$,
\begin{align}\label{eq:kl-subdiff}
    \partial\parenthesis{\norm{\bc^\bgamma(\bx)}^2 + h(\bx)} = 2\sum_{j=1}^K c_j^{\gamma_j}(\bx)\nabla c_j^{\gamma_j}(\bx) + \cN_\cX(\bx) = 2J_{\bc^\bgamma}(\bx)^\top\bc^\bgamma(\bx) + \cN_\cX(\bx).
\end{align}
The cone property $\cN_\cX(\bx)/2 = \cN_\cX(\bx)$ and the definition of the distance give
\begin{align}\label{eq:kl-slope}
    \dist\parenthesis{\bzero, \partial\parenthesis{\norm{\bc^\bgamma(\bx)}^2 + h(\bx)}}
    &= \inf_{\bv \in \cN_\cX(\bx)}\norm{2J_{\bc^\bgamma}(\bx)^\top\bc^\bgamma(\bx) + \bv} \nonumber\\
    &= 2\inf_{\bv \in \cN_\cX(\bx)}\norm{J_{\bc^\bgamma}(\bx)^\top\bc^\bgamma(\bx) + \bv/2} \nonumber\\
    &= 2\inf_{\bv \in \cN_\cX(\bx)}\norm{-J_{\bc^\bgamma}(\bx)^\top\bc^\bgamma(\bx) - \bv} \nonumber\\
    &= 2\dist\parenthesis{-J_{\bc^\bgamma}(\bx)^\top\bc^\bgamma(\bx), \cN_\cX(\bx)}.
\end{align}
\underline{Step 2.} Continuity of $\bc^\bgamma(\cdot)$ and compactness of $\cX$ give a minimizer $\bar{\bx}$ of $\norm{\bc^\bgamma(\cdot)}^2 + h(\cdot)$, at which Fermat's rule gives $\bzero \in \partial(\norm{\bc^\bgamma(\bar{\bx})}^2 + h(\bar{\bx}))$. Combining this inclusion with \eqref{eq:stat-implies-feas} and \eqref{eq:kl-subdiff} yields $\bc^\bgamma(\bar{\bx}) = \bzero$. Consequently, the feasible set $\curly{\bx \in \cX: \bc^\bgamma(\bx) = \bzero}$ is nonempty, and it is compact as a closed subset of $\cX$.

\underline{Step 3.} By the Tarski--Seidenberg projection theorem \cite[Theorem 2.2]{attouch2013convergence}, each $c_j(\cdot)$ and each $c_j^{\gamma_j}(\cdot)$ is semialgebraic. It follows that $\bx \mapsto \norm{\bc^\bgamma(\bx)}^2 + h(\bx)$ is semialgebraic and continuous on its closed domain $\cX$. By \cite[\S2.1]{bolte2007lojasiewicz}, semialgebraic functions are globally subanalytic. At the $\bar{\bx}$ from Step 2, \cite[Theorem 3.1]{bolte2007lojasiewicz} implies that there exist $r(\bar{\bx}), a(\bar{\bx}) > 0$ and $\alpha(\bar{\bx}) \in [0, 1)$ such that
\begin{align}\label{eq:kl-local}
    \dist\parenthesis{\bzero, \partial\parenthesis{\norm{\bc^\bgamma(\bx)}^2 + h(\bx)}} \geq a(\bar{\bx})\norm{\bc^\bgamma(\bx)}^{2\alpha(\bar{\bx})}, \quad \forall \bx \in \cX \cap \B_{r(\bar{\bx})}(\bar{\bx}) \text{ with } \bc^\bgamma(\bx) \neq \bzero.
\end{align}
By continuity of $\bc^\bgamma(\cdot)$ and $\bc^\bgamma(\bar{\bx}) = \bzero$, we assume without loss of generality that $r(\bar{\bx})$ is small enough that $\norm{\bc^\bgamma(\bx)} \leq 1$ on $\cX \cap \B_{r(\bar{\bx})}(\bar{\bx})$.

\underline{Step 4.} By compactness, there exist finitely many points $\bar{\bx}_1, \dots, \bar{\bx}_n \in \cX$ with $\bc^\bgamma(\bar{\bx}_i) = \bzero$ for every $i$ such that $\curly{\bx \in \cX: \bc^\bgamma(\bx) = \bzero} \subset \bigcup_{i=1}^n \B_{r(\bar{\bx}_i)}(\bar{\bx}_i)$. Take $\theta \coloneqq \max\curly{1/2, \alpha(\bar{\bx}_1), \dots, \alpha(\bar{\bx}_n)} \in [1/2, 1)$. Let $\bx \in \cX \cap \B_{r(\bar{\bx}_i)}(\bar{\bx}_i)$ with $\bc^\bgamma(\bx) \neq \bzero$ be given. Since $\norm{\bc^\bgamma(\bx)} \leq 1$ and $\alpha(\bar{\bx}_i) \leq \theta$, substituting \eqref{eq:kl-slope} into \eqref{eq:kl-local} yields
\begin{align}\label{eq:kl-near}
    2\dist\parenthesis{-J_{\bc^\bgamma}(\bx)^\top\bc^\bgamma(\bx), \cN_\cX(\bx)} \geq a(\bar{\bx}_i)\norm{\bc^\bgamma(\bx)}^{2\alpha(\bar{\bx}_i)} \geq \parenthesis{\min_{1 \leq i \leq n}a(\bar{\bx}_i)}\norm{\bc^\bgamma(\bx)}^{2\theta}.
\end{align}
If instead $\bc^\bgamma(\bx) = \bzero$, then $\nu\norm{\bc^\bgamma(\bx)}^{2\theta} = 0$ and the inequality in \Cref{ass:regularity} holds for every $\nu > 0$. Therefore it holds on $\cX \cap \bigcup_{i=1}^n \B_{r(\bar{\bx}_i)}(\bar{\bx}_i)$ with $\nu = \parenthesis{\min_{1 \leq i \leq n}a(\bar{\bx}_i)}/2$.

\underline{Step 5.} We check that $\bx \mapsto \dist(-J_{\bc^\bgamma}(\bx)^\top\bc^\bgamma(\bx), \cN_\cX(\bx))$ is lower semicontinuous on $\cX$. Let $\bx^k \to \bx$ in $\cX$. The function $\bz \mapsto \norm{-J_{\bc^\bgamma}(\bx^k)^\top\bc^\bgamma(\bx^k) - \bz}$ is continuous and coercive, and $\cN_\cX(\bx^k)$ is nonempty and closed. Hence there exists $\bz^k \in \cN_\cX(\bx^k)$ with $\norm{-J_{\bc^\bgamma}(\bx^k)^\top\bc^\bgamma(\bx^k) - \bz^k} = \dist(-J_{\bc^\bgamma}(\bx^k)^\top\bc^\bgamma(\bx^k), \cN_\cX(\bx^k))$. As $\bzero \in \cN_\cX(\bx^k)$, it follows~that
\begin{align}\label{eq:kl-normal-bounded}
    \norm{\bz^k} \leq \norm{-J_{\bc^\bgamma}(\bx^k)^\top\bc^\bgamma(\bx^k) - \bz^k} + \norm{J_{\bc^\bgamma}(\bx^k)^\top\bc^\bgamma(\bx^k)} \leq 2\norm{J_{\bc^\bgamma}(\bx^k)^\top\bc^\bgamma(\bx^k)}.
\end{align}
By continuity and compactness, the right-hand side of \eqref{eq:kl-normal-bounded} is uniformly bounded over $k$. By the definition of the lower limit, there is a subsequence $\curly{\bx^{k_l}}$ of $\curly{\bx^k}$ such that $\dist(-J_{\bc^\bgamma}(\bx^{k_l})^\top\bc^\bgamma(\bx^{k_l}), \cN_\cX(\bx^{k_l})) \xrightarrow{l \to \infty} \liminf_{k \to \infty}\dist(-J_{\bc^\bgamma}(\bx^k)^\top\bc^\bgamma(\bx^k), \cN_\cX(\bx^k))$. Since $\curly{\bz^{k_l}}$ is bounded, by the Bolzano--Weierstrass theorem there exist a subsequence $\curly{\bz^{k_{l_m}}}$ of $\curly{\bz^{k_l}}$ and a point $\bz \in \R^d$ such that $\bz^{k_{l_m}} \xrightarrow{m \to \infty} \bz$. By the property of the normal cone, $\inpro{\bz^{k_{l_m}}, \by - \bx^{k_{l_m}}} \leq 0$ for every $\by \in \cX$. Letting $m \to \infty$ gives $\inpro{\bz, \by - \bx} \leq 0$ and thus $\bz \in \cN_\cX(\bx)$. Consequently, it holds~that
\begin{align*}
    \dist\parenthesis{-J_{\bc^\bgamma}(\bx)^\top\bc^\bgamma(\bx), \cN_\cX(\bx)} &\leq \norm{-J_{\bc^\bgamma}(\bx)^\top\bc^\bgamma(\bx) - \bz} \\
    &= \lim_{m \to \infty}\norm{-J_{\bc^\bgamma}(\bx^{k_{l_m}})^\top\bc^\bgamma(\bx^{k_{l_m}}) - \bz^{k_{l_m}}} \\
    &= \liminf_{k \to \infty}\dist\parenthesis{-J_{\bc^\bgamma}(\bx^k)^\top\bc^\bgamma(\bx^k), \cN_\cX(\bx^k)}.
\end{align*}
Consequently, $\bx \mapsto \dist(-J_{\bc^\bgamma}(\bx)^\top\bc^\bgamma(\bx), \cN_\cX(\bx))$ is lower semicontinuous on $\cX$.

\underline{Step 6.} The set $\cX \setminus \bigcup_{i=1}^n\B_{r(\bar{\bx}_i)}(\bar{\bx}_i)$ is compact and disjoint from the set $\curly{\bx \in \cX: \bc^\bgamma(\bx) = \bzero}$. Let $\bx \in \cX \setminus \bigcup_{i=1}^n\B_{r(\bar{\bx}_i)}(\bar{\bx}_i)$ be given. If $\dist(-J_{\bc^\bgamma}(\bx)^\top\bc^\bgamma(\bx), \cN_\cX(\bx)) = 0$, then $-J_{\bc^\bgamma}(\bx)^\top\bc^\bgamma(\bx) \in \cN_\cX(\bx)$ by closedness of $\cN_\cX(\bx)$, and $\bc^\bgamma(\bx) = \bzero$ by \eqref{eq:stat-implies-feas}, contradicting the disjointness above. Hence $\dist(-J_{\bc^\bgamma}(\bx)^\top\bc^\bgamma(\bx), \cN_\cX(\bx)) > 0$. By lower semicontinuity and compactness, $\min_{\bx' \in \cX \setminus \bigcup_{i=1}^n\B_{r(\bar{\bx}_i)}(\bar{\bx}_i)}\dist(-J_{\bc^\bgamma}(\bx')^\top\bc^\bgamma(\bx'), \cN_\cX(\bx')) > 0$. Hence, for every $\bx \in \cX \setminus \bigcup_{i=1}^n\B_{r(\bar{\bx}_i)}(\bar{\bx}_i)$, we deduce
\begin{align}\label{eq:kl-far}
    &\dist\parenthesis{-J_{\bc^\bgamma}(\bx)^\top\bc^\bgamma(\bx), \cN_\cX(\bx)} \nonumber \\
    &\qquad \geq \frac{\min_{\bx' \in \cX \setminus \bigcup_{i=1}^n\B_{r(\bar{\bx}_i)}(\bar{\bx}_i)}\dist\parenthesis{-J_{\bc^\bgamma}(\bx')^\top\bc^\bgamma(\bx'), \cN_\cX(\bx')}}{\parenthesis{\max_{\bx' \in \cX}\norm{\bc^\bgamma(\bx')}}^{2\theta}}\norm{\bc^\bgamma(\bx)}^{2\theta}.
\end{align}
By \eqref{eq:kl-near} and \eqref{eq:kl-far}, we prove \Cref{ass:regularity} with
\begin{align*}
    \nu \coloneqq \min\curly{\frac{1}{2}\min_{1 \leq i \leq n}a(\bar{\bx}_i), \; \frac{\min_{\bx' \in \cX \setminus \bigcup_{i=1}^n\B_{r(\bar{\bx}_i)}(\bar{\bx}_i)}\dist\parenthesis{-J_{\bc^\bgamma}(\bx')^\top\bc^\bgamma(\bx'), \cN_\cX(\bx')}}{\parenthesis{\max_{\bx' \in \cX}\norm{\bc^\bgamma(\bx')}}^{2\theta}}} > 0.
\end{align*}
\end{proof}

\subsection{Sufficient condition for \Cref{ass:bounded-D}}\label{sec:bounded-D}

\begin{proposition}[Sufficient condition for \Cref{ass:bounded-D}]\label{prop:bounded-D}
Suppose there exists a point $\bx^0\in\cX$ such that
$\bc^{\bgamma}(\bx^0)=\bzero$ and
$\inf_{\bx\in\cX}f_0(\bx)>-\infty$. If we set $\bx^{t,0}\in\argmin_{\bx\in\{\bx^t,\bx^0\}}
 \cL_{\beta_t}^{\bgamma}(\bx,\bl^t)$ for all $t \geq 0$, 
then \Cref{ass:bounded-D} holds with
\begin{align*}
 \bar D=f_0(\bx^0)-\inf_{\bx\in\cX}f_0(\bx)
 +\frac{2\eta^2}{\beta_0e^2(\ln\sigma)^2}.
\end{align*}
\end{proposition}

\begin{proof}
Since $\bc^{\bgamma}(\bx^0)=\bzero$, it holds that
\begin{align*}
 \cL_{\beta_t}^{\bgamma}(\bx^{t,0},\bl^t)
 \le \cL_{\beta_t}^{\bgamma}(\bx^0,\bl^t)
 =f_0(\bx^0).
\end{align*}
Moreover, for each $\bx\in\cX$, completing the square yields
\begin{align*}
 \cL_{\beta_t}^{\bgamma}(\bx,\bl^t)
 &=f_0(\bx)+\frac{\beta_t}{2}
 \left\|\bc^{\bgamma}(\bx)+\frac{\bl^t}{\beta_t}\right\|^2
 -\frac{\|\bl^t\|^2}{2\beta_t}\ge \inf_{\bx'\in\cX}f_0(\bx')-\frac{\|\bl^t\|^2}{2\beta_t}.
\end{align*}
It follows that
\begin{align*}
 D_t =  \cL_{\beta_t}^{\bgamma}(\bx^{t,0},\bl^t) - \inf_{\bx \in \cX}\cL_{\beta_t}^{\bgamma}(\bx,\bl^t)
 \le f_0(\bx^0)-\inf_{\bx\in\cX}f_0(\bx)
 +\frac{\|\bl^t\|^2}{2\beta_t}.
\end{align*}
Recall that $\|\bl^t\|\le t\eta$, we have
\begin{align*}
 \frac{\|\bl^t\|^2}{2\beta_t}
 \le \frac{\eta^2}{2\beta_0}\cdot \frac{t^2}{\sigma^t}
 \le \frac{2\eta^2}{\beta_0e^2(\ln\sigma)^2},
\end{align*}
where the last inequality follows from
$\sup_{s\ge0}s^2\sigma^{-s}=4/(e^2(\ln\sigma)^2)$. This completes the proof. 
\end{proof}

\section{Omitted proofs}\label{sec:omitted-proofs}

We devote this section to the proofs omitted from \Cref{sec:imeal,sec:det,sec:stoch}.

\subsection{Proof of \Cref{thm:outer}}\label{sec:proof-outer}

\begin{proof}
  Fix $t\ge0$ and define $\bar{\bl}^{t+1}\coloneqq\bl^t+\beta_t\bc^{\bgamma}(\bx^{t+1})$.
By \eqref{eq:MEAL}, we have
\begin{align}
 \partial_{\bx}\cL_{\beta_t}^{\bgamma}(\bx^{t+1},\bl^t)
 &=\nabla g(\bx^{t+1})+\partial h(\bx^{t+1})
 +J_{\bc^{\bgamma}}(\bx^{t+1})^\top\left(\bl^t+\beta_t\bc^{\bgamma}(\bx^{t+1})\right)
 \label{eq:subdiff-MEAL}\\
 &=\partial_{\bx}\cL^{\bgamma}(\bx^{t+1},\bar{\bl}^{t+1}).
 \nonumber
\end{align}
Taking the total expectation in Line~\ref{line:inner} of \Cref{alg:imeal} yields
\begin{equation}
 \E\!\left[\dist^2\!\left(\bzero,
 \partial_{\bx}\cL^{\bgamma}(\bx^{t+1},\bar{\bl}^{t+1})\right)\right]
 \le\epsilon_{\cL}^2.
 \label{eq:outer-stationarity}
\end{equation}
Hence the second condition in \eqref{eq:kkt} holds at $\bx^{T+1}$ with multiplier $\bar{\bl}^{T+1}$.

We next establish the first condition in \eqref{eq:kkt}. Rearranging \eqref{eq:subdiff-MEAL} to have
\begin{align*}
 \frac{\partial h(\bx^{t+1})}{\beta_t}
 =\frac{1}{\beta_t}\left(\partial_{\bx}\cL_{\beta_t}^{\bgamma}(\bx^{t+1},\bl^t)
 -\nabla g(\bx^{t+1})-J_{\bc^{\bgamma}}(\bx^{t+1})^\top\bl^t\right)
 -J_{\bc^{\bgamma}}(\bx^{t+1})^\top\bc^{\bgamma}(\bx^{t+1}).
\end{align*}
Consequently, it holds that
\begin{align*}
 & \dist\!\left(-J_{\bc^{\bgamma}}(\bx^{t+1})^\top\bc^{\bgamma}(\bx^{t+1}),
 \frac{\partial h(\bx^{t+1})}{\beta_t}\right) \\ &  =\frac{1}{\beta_t}\dist\!\left(\bzero,
 \partial_{\bx}\cL_{\beta_t}^{\bgamma}(\bx^{t+1},\bl^t)
 -\nabla g(\bx^{t+1})-J_{\bc^{\bgamma}}(\bx^{t+1})^\top\bl^t\right).
\end{align*}
By Line~\ref{line:dual} of \Cref{alg:imeal}, it follows $\norm{\bl^t}\le t\eta$. We apply \Cref{ass:regularity} at $\bx^{t+1}$ to deduce that
\begin{align}
 \nu_{t+1}\norm{\bc^{\bgamma}(\bx^{t+1})}^{2\theta_{t+1}}
 &\le\frac{1}{\beta_t}\dist\!\left(\bzero,
 \partial_{\bx}\cL_{\beta_t}^{\bgamma}(\bx^{t+1},\bl^t)
 -\nabla g(\bx^{t+1})-J_{\bc^{\bgamma}}(\bx^{t+1})^\top\bl^t\right)\nonumber\\
 &\le\frac{1}{\beta_t}\left(
 \dist\!\left(\bzero,\partial_{\bx}\cL_{\beta_t}^{\bgamma}(\bx^{t+1},\bl^t)\right)
 +\norm{\nabla g(\bx^{t+1})}
 +\norm{J_{\bc^{\bgamma}}(\bx^{t+1})^\top\bl^t}\right)\nonumber\\
 &\le\frac{1}{\beta_t}\left(
 \dist\!\left(\bzero,\partial_{\bx}\cL_{\beta_t}^{\bgamma}(\bx^{t+1},\bl^t)\right)
 +B_g+B_Jt\eta\right),
 \label{eq:feas-raw}
\end{align}
where we use the facts that $\norm{\nabla g(\bx^{t+1})}\le B_g$ and \eqref{eq:jacobian-bound}. 
Taking square on both sides of \eqref{eq:feas-raw} to~have
\begin{align}
 \nu_{t+1}^2\norm{\bc^{\bgamma}(\bx^{t+1})}^{4\theta_{t+1}}
 \le\frac{3}{\beta_t^2}\left(
 \dist^2\!\left(\bzero,\partial_{\bx}\cL_{\beta_t}^{\bgamma}(\bx^{t+1},\bl^t)\right)
 +B_g^2+B_J^2t^2\eta^2\right).
 \label{eq:feas-squared}
\end{align}
Taking expectation on both sides of \eqref{eq:feas-squared} and using $\nu_{t+1}\ge\nu$ from \Cref{ass:regularity}, we have
\begin{align}
 \E\!\left[\norm{\bc^{\bgamma}(\bx^{t+1})}^{4\theta_{t+1}}\right]
 \le\frac{3}{\nu^2\beta_t^2}
 \left(\epsilon_{\cL}^2+B_g^2+B_J^2t^2\eta^2\right).
 \label{eq:feas-bound}
\end{align}
At $t=T$, the first term in the maximum in \eqref{eq:outer-T} implies $\nu\beta_T(\epsilon_c/2)^{2\theta}\ge\sqrt6\sqrt{\epsilon_{\cL}^2+B_g^2}$, and~\mbox{equivalently}
\begin{align}
 \frac{3\left(\epsilon_{\cL}^2+B_g^2\right)}{\nu^2\beta_T^2}
 \le\frac{1}{2}\left(\frac{\epsilon_c}{2}\right)^{4\theta}.
 \label{eq:beta-first}
\end{align}
Let $\alpha\coloneqq\sqrt6B_J\eta/(\nu\beta_0(\epsilon_c/2)^{2\theta})$. The condition on $\eta$ gives $\alpha\ge e\ln\sigma$, hence $-\ln\sigma/\alpha\in[-e^{-1},0)$ and $W_{-1}(-\ln\sigma/\alpha)$ is well defined. The second term in the maximum in \eqref{eq:outer-T} gives $T\ge-W_{-1}(-\ln\sigma/\alpha)/\ln\sigma$, equivalently $\sigma^T/T\ge\alpha$, and we have
\begin{align}
 \frac{3B_J^2T^2\eta^2}{\nu^2\beta_T^2}
 =\frac{3B_J^2T^2\eta^2}{\nu^2\beta_0^2\sigma^{2T}}
 \le\frac{3B_J^2\eta^2}{\nu^2\beta_0^2\alpha^2}
 =\frac{1}{2}\left(\frac{\epsilon_c}{2}\right)^{4\theta}.
 \label{eq:beta-second}
\end{align}
Adding \eqref{eq:beta-first} and \eqref{eq:beta-second} bounds the right-hand side of \eqref{eq:feas-bound} at $t=T$ by $(\epsilon_c/2)^{4\theta}$. Since $\epsilon_c\le1$ and $\theta_{T+1}\le\theta$, it holds that
\begin{align}
 \E\!\left[\norm{\bc^{\bgamma}(\bx^{T+1})}^{4\theta_{T+1}}\right]
 \le\left(\frac{\epsilon_c}{2}\right)^{4\theta}
 \le\left(\frac{\epsilon_c}{2}\right)^{4\theta_{T+1}}.
 \label{eq:feas-target}
\end{align}
Since $\theta_{T+1}\ge1/2$, Jensen's inequality applied to \eqref{eq:feas-target} gives $\E[\norm{\bc^{\bgamma}(\bx^{T+1})}^{2}]\le\epsilon_c^2/4$.

It remains to relate $\bc(\cdot)$ to $\bc^{\bgamma}(\cdot)$. Since $\dist(\bzero,\partial c_j(\bx^{T+1}))\le B_j$, \cite[Proposition 4.2]{deng2025smooth} and $\gamma_j\rho_j\le1/2$ imply $0\le c_j(\bx^{T+1})-c_j^{\gamma_j}(\bx^{T+1})\le\gamma_jB_j^2/(2(1-\gamma_j\rho_j))\le\gamma_jB_j^2$, and therefore
\begin{align*}
 \norm{\bc(\bx^{T+1})-\bc^{\bgamma}(\bx^{T+1})}^2
 =\sum_{j=1}^K\left(c_j(\bx^{T+1})-c_j^{\gamma_j}(\bx^{T+1})\right)^2
 \le\sum_{j=1}^K\left(\gamma_jB_j^2\right)^2
 \le\frac{\epsilon_c^2}{4},
\end{align*}
where the last step uses the choice of $\gamma_j$. Consequently, it holds that
\begin{align*}
 \E\!\left[\norm{\bc(\bx^{T+1})}^2\right]
 \le2\E\!\left[\norm{\bc^{\bgamma}(\bx^{T+1})}^2\right]
 +2\norm{\bc(\bx^{T+1})-\bc^{\bgamma}(\bx^{T+1})}^2
 \le\epsilon_c^2.
\end{align*}
Together with \eqref{eq:outer-stationarity}, both conditions in \eqref{eq:kkt} hold at $\bx^{T+1}$.
\end{proof}

\subsection{Proof of \Cref{lem:smooth-para}}\label{sec:proof-smooth-para}

\begin{proof}
Direct calculation leads to
\begin{align*}
 \nabla F_t(\bx)=\nabla g(\bx)
 +\sum_{j=1}^K\left(\lambda_j^t+\beta_tc_j^{\gamma_j}(\bx)\right)\nabla c_j^{\gamma_j}(\bx).
\end{align*}
Recall that $\nabla c_j^{\gamma_j}(\cdot)$ is $\gamma_j^{-1}$-Lipschitz \cite[Lemma 2.2]{davis2019stochastic}. Let $\bx,\bx'\in\cX$ be fixed. Then
\begin{align*}
 &\norm{c_j^{\gamma_j}(\bx)\nabla c_j^{\gamma_j}(\bx)-c_j^{\gamma_j}(\bx')\nabla c_j^{\gamma_j}(\bx')}\\
 &\qquad\le\abs{c_j^{\gamma_j}(\bx)}\norm{\nabla c_j^{\gamma_j}(\bx)-\nabla c_j^{\gamma_j}(\bx')}
 +\abs{c_j^{\gamma_j}(\bx)-c_j^{\gamma_j}(\bx')}\norm{\nabla c_j^{\gamma_j}(\bx')}\\
 &\qquad\le\left(\frac{\bar B_j}{\gamma_j}
 +\frac{B_j^2}{(1-\gamma_j\rho_j)^2}\right)\norm{\bx-\bx'},
\end{align*}
where the last step uses \eqref{eq:jacobian-bound}. Therefore, we obtain
\begin{align*}
 \norm{\nabla F_t(\bx)-\nabla F_t(\bx')}&\le\norm{\nabla g(\bx)-\nabla g(\bx')}
 +\sum_{j=1}^K\abs{\lambda_j^t}\norm{\nabla c_j^{\gamma_j}(\bx)-\nabla c_j^{\gamma_j}(\bx')}\\
 &\qquad\quad
 +\beta_t\sum_{j=1}^K\norm{c_j^{\gamma_j}(\bx)\nabla c_j^{\gamma_j}(\bx)
 -c_j^{\gamma_j}(\bx')\nabla c_j^{\gamma_j}(\bx')}
 \le L_t\norm{\bx-\bx'}.
\end{align*}
\end{proof}

\subsection{Proof of \Cref{thm:ipg}}\label{sec:proof-ipg}

\begin{proof}
Consider the $k$-th iteration of \Cref{alg:ipg}. By the definition of $\bd^{t,k}$ in \Cref{alg:ipg} and the definition of $F_t(\cdot)$, it follows that
\begin{align}
 \bd^{t,k}-\nabla F_t(\bx^{t,k})
 &=\sum_{j=1}^K\lambda_j^t\left(\frac{\bx^{t,k}-\bw_j^{t,k}}{\gamma_j}
 -\nabla c_j^{\gamma_j}(\bx^{t,k})\right)\nonumber\\
 &\qquad\quad+\beta_t\sum_{j=1}^K\left(\psi_j^{\bx^{t,k}}(\bw_j^{t,k},\by_j^{t,k})
 \frac{\bx^{t,k}-\bw_j^{t,k}}{\gamma_j}
 -c_j^{\gamma_j}(\bx^{t,k})\nabla c_j^{\gamma_j}(\bx^{t,k})\right).
 \label{eq:grad-decomp}
\end{align}
We bound the two sums in \eqref{eq:grad-decomp} separately. By \eqref{eq:approx-C} and the $\mu_{w,j}$-strong convexity of $\max_{\by_j\in\cY_j}\psi_j^{\bx^{t,k}}(\cdot,\by_j)$, we have
\begin{align}
 \frac{\mu_{w,j}}{2}\norm{\bw_j^{t,k}-\bw_j^*(\bx^{t,k})}^2
 \le\max_{\by_j\in\cY_j}\psi_j^{\bx^{t,k}}(\bw_j^{t,k},\by_j)-c_j^{\gamma_j}(\bx^{t,k})
 \le\epsilon_j^t.
 \label{eq:prox-gap}
\end{align}
Since $\nabla c_j^{\gamma_j}(\bx^{t,k})=\gamma_j^{-1}(\bx^{t,k}-\bw_j^*(\bx^{t,k}))$, it follows from \eqref{eq:prox-gap} that
\begin{align}
 \norm{\frac{\bx^{t,k}-\bw_j^{t,k}}{\gamma_j}-\nabla c_j^{\gamma_j}(\bx^{t,k})}
 =\frac{\norm{\bw_j^{t,k}-\bw_j^*(\bx^{t,k})}}{\gamma_j}
 \le\frac{1}{\gamma_j}\sqrt{\frac{2\epsilon_j^t}{\mu_{w,j}}}
 =\delta_j^t.
 \label{eq:grad-gap}
\end{align}
For the second sum in \eqref{eq:grad-decomp}, we recall $\abs{\psi_j^{\bx^{t,k}}(\bw_j^{t,k},\by_j^{t,k})}\le\bar B_j+\epsilon_j^t$ by \eqref{eq:approx-C}, and hence
\begin{align}
 & \norm{\psi_j^{\bx^{t,k}}(\bw_j^{t,k},\by_j^{t,k})\frac{\bx^{t,k}-\bw_j^{t,k}}{\gamma_j}
 -c_j^{\gamma_j}(\bx^{t,k})\nabla c_j^{\gamma_j}(\bx^{t,k})} \nonumber \\
 &\le\abs{\psi_j^{\bx^{t,k}}(\bw_j^{t,k},\by_j^{t,k})-c_j^{\gamma_j}(\bx^{t,k})}
 \norm{\nabla c_j^{\gamma_j}(\bx^{t,k})}\nonumber\\
 &\qquad+\abs{\psi_j^{\bx^{t,k}}(\bw_j^{t,k},\by_j^{t,k})}
 \norm{\frac{\bx^{t,k}-\bw_j^{t,k}}{\gamma_j}-\nabla c_j^{\gamma_j}(\bx^{t,k})}\nonumber\\
 &\le\frac{\epsilon_j^tB_j}{1-\gamma_j\rho_j}+\delta_j^t(\epsilon_j^t+\bar B_j),
 \label{eq:prod-bound}
\end{align}
where we use $\norm{\nabla c_j^{\gamma_j}(\bx^{t,k})}\le B_j/(1-\gamma_j\rho_j)$ from \eqref{eq:jacobian-bound} and the bound \eqref{eq:grad-gap}. Combining \eqref{eq:grad-gap} and \eqref{eq:prod-bound} yields
\begin{align}
 \norm{\bd^{t,k}-\nabla F_t(\bx^{t,k})}
 \le\sum_{j=1}^K\abs{\lambda_j^t}\delta_j^t
 +\beta_t\sum_{j=1}^K\left(\frac{\epsilon_j^tB_j}{1-\gamma_j\rho_j}
 +\delta_j^t(\epsilon_j^t+\bar B_j)\right)
 =\hat{\epsilon}_t.
 \label{eq:grad-error}
\end{align}
Since $\bx^{t,k+1}$ is a minimizer to problem \eqref{eq:prox-update}, it follows that
\begin{align}
 & (\bd^{t,k})^\top(\bx^{t,k+1}-\bx^{t,k})
 +L_t\norm{\bx^{t,k+1}-\bx^{t,k}}^2+h(\bx^{t,k+1})\nonumber\\
 &\le(\bd^{t,k})^\top(\bx^{t,k}-\bx^{t,k})
 +L_t\norm{\bx^{t,k}-\bx^{t,k}}^2+h(\bx^{t,k})
 =h(\bx^{t,k}).
 \label{eq:prox-opt}
\end{align}
Since $\nabla F_t(\cdot)$ is $L_t$-Lipschitz by \Cref{lem:smooth-para}, the descent lemma and \eqref{eq:prox-opt} leads to
\begin{align}
 F_t(\bx^{t,k+1})
 &\le F_t(\bx^{t,k})+\nabla F_t(\bx^{t,k})^\top(\bx^{t,k+1}-\bx^{t,k})
 +\frac{L_t}{2}\norm{\bx^{t,k+1}-\bx^{t,k}}^2\nonumber\\
 &=F_t(\bx^{t,k})+(\bd^{t,k})^\top(\bx^{t,k+1}-\bx^{t,k})
 +\left(\nabla F_t(\bx^{t,k})-\bd^{t,k}\right)^\top(\bx^{t,k+1}-\bx^{t,k})\nonumber\\
 &\qquad\quad+\frac{L_t}{2}\norm{\bx^{t,k+1}-\bx^{t,k}}^2\nonumber\\
 &\le F_t(\bx^{t,k})+h(\bx^{t,k})-h(\bx^{t,k+1})
 +\left(\nabla F_t(\bx^{t,k})-\bd^{t,k}\right)^\top(\bx^{t,k+1}-\bx^{t,k})\nonumber\\
 &\qquad\quad-\frac{L_t}{2}\norm{\bx^{t,k+1}-\bx^{t,k}}^2.
 \label{eq:descent}
\end{align}
By Young's inequality and \eqref{eq:grad-error}, we have
\begin{align}
 &\left(\nabla F_t(\bx^{t,k})-\bd^{t,k}\right)^\top(\bx^{t,k+1}-\bx^{t,k})\nonumber\\
 &\le\frac{\norm{\nabla F_t(\bx^{t,k})-\bd^{t,k}}^2}{L_t}
 +\frac{L_t}{4}\norm{\bx^{t,k+1}-\bx^{t,k}}^2
 \le\frac{\hat{\epsilon}_t^2}{L_t}+\frac{L_t}{4}\norm{\bx^{t,k+1}-\bx^{t,k}}^2.
 \label{eq:young}
\end{align}
Substituting \eqref{eq:young} into \eqref{eq:descent} and adding $h(\bx^{t,k+1})$ to both sides, we deduce that
\begin{align}
 \cL_{\beta_t}^{\bgamma}(\bx^{t,k+1},\bl^t)
 \le\cL_{\beta_t}^{\bgamma}(\bx^{t,k},\bl^t)
 +\frac{\hat{\epsilon}_t^2}{L_t}
 -\frac{L_t}{4}\norm{\bx^{t,k+1}-\bx^{t,k}}^2.
 \label{eq:one-step}
\end{align}
Summing \eqref{eq:one-step} over $k=0,\dots,N_t-1$ and using $\bx^{t,0}=\bx^t$, we obtain
\begin{align*}
 \frac{L_t}{4}\sum_{k=0}^{N_t-1}\norm{\bx^{t,k+1}-\bx^{t,k}}^2
 \le\cL_{\beta_t}^{\bgamma}(\bx^{t},\bl^t)-\cL_{\beta_t}^{\bgamma}(\bx^{t,N_t},\bl^t)
 +\frac{N_t\hat{\epsilon}_t^2}{L_t}
 \le D_t+\frac{N_t\hat{\epsilon}_t^2}{L_t},
\end{align*}
where the last step uses $\cL_{\beta_t}^{\bgamma}(\bx^{t,N_t},\bl^t)\ge\inf_{\bx\in\R^d}\cL_{\beta_t}^{\bgamma}(\bx,\bl^t)$ and the definition of $D_t$. It follows that
\begin{align}
 \min_{1\le k\le N_t}\norm{\bx^{t,k}-\bx^{t,k-1}}^2
 \le\frac{1}{N_t}\sum_{k=0}^{N_t-1}\norm{\bx^{t,k+1}-\bx^{t,k}}^2
 \le\frac{4D_t}{L_tN_t}+\frac{4\hat{\epsilon}_t^2}{L_t^2}.
 \label{eq:min-step}
\end{align}
The optimality condition of \eqref{eq:prox-update} gives $\bzero\in\bd^{t,k}+2L_t(\bx^{t,k+1}-\bx^{t,k})+\partial h(\bx^{t,k+1})$, and therefore
\begin{align*}
 \nabla F_t(\bx^{t,k+1})-\bd^{t,k}-2L_t(\bx^{t,k+1}-\bx^{t,k})
 \in\partial_{\bx}\cL_{\beta_t}^{\bgamma}(\bx^{t,k+1},\bl^t).
\end{align*}
Bounding the distance by the norm of this element and using \Cref{lem:smooth-para} and \eqref{eq:grad-error}, we obtain
\begin{align}
 &\dist\left(\bzero,\partial_{\bx}\cL_{\beta_t}^{\bgamma}(\bx^{t,k+1},\bl^t)\right)\nonumber\\
 &\le\norm{\nabla F_t(\bx^{t,k+1})-\nabla F_t(\bx^{t,k})}
 +\norm{\nabla F_t(\bx^{t,k})-\bd^{t,k}}
 +2L_t\norm{\bx^{t,k+1}-\bx^{t,k}}\nonumber\\
 &\le3L_t\norm{\bx^{t,k+1}-\bx^{t,k}}+\hat{\epsilon}_t.
 \label{eq:dist-step}
\end{align}
Taking square on both sides of \eqref{eq:dist-step}, and recalling $\bx^{t+1}=\bx^{t,k^*}$ from \Cref{alg:ipg}, we deduce from \eqref{eq:min-step} that
\begin{align*}
 \dist^2\left(\bzero,\partial_{\bx}\cL_{\beta_t}^{\bgamma}(\bx^{t+1},\bl^t)\right)
 &\le18L_t^2\norm{\bx^{t,k^*}-\bx^{t,k^*-1}}^2+2\hat{\epsilon}_t^2
 \leq \frac{72D_tL_t}{N_t}+74\hat{\epsilon}_t^2,
\end{align*}
which completes the proof.
\end{proof}

\subsection{Proof of \Cref{thm:det-overall}}\label{sec:proof-det-overall}

\begin{proof}
Let $t\ge0$ be fixed. By \eqref{eq:ipg-rate}, it suffices to have
\begin{align}
 \frac{72D_tL_t}{N_t}\le\frac{\epsilon_{\cL}^2}{2},
 \qquad
 74\hat{\epsilon}_t^2\le\frac{\epsilon_{\cL}^2}{2}.
 \label{eq:budget-split}
\end{align}
Recall from \eqref{eq:smooth-para} that
\begin{align*}
 L_t= L_g+\sum_{j=1}^K\frac{\abs{\lambda_j^t}}{\gamma_j}
 +\beta_t\sum_{j=1}^K\left(\frac{\bar B_j}{\gamma_j}
 +\frac{B_j^2}{(1-\gamma_j\rho_j)^2}\right).
\end{align*}
Since $\norm{\bl^t}\le t\eta$ and $\gamma_j\rho_j\le1/2$, we obtain
\begin{align*}
 L_t\le L_g+t\eta\norm{\bgamma^{-1}}
 +\beta_0\sigma^t\sum_{j=1}^K\left(\frac{\bar B_j}{\gamma_j}+4B_j^2\right).
\end{align*}
Together with \Cref{ass:bounded-D}, the first inequality in
\eqref{eq:budget-split} is satisfied by the choice \eqref{eq:N-choice}.

We turn to the second inequality in \eqref{eq:budget-split}. Recall from
\Cref{thm:ipg} that
\begin{align*}
 \hat{\epsilon}_t=\sum_{j=1}^K\abs{\lambda_j^t}\delta_j^t
 +\beta_t\sum_{j=1}^K\left(\frac{\epsilon_j^tB_j}{1-\gamma_j\rho_j}
 +\delta_j^t(\epsilon_j^t+\bar B_j)\right),
 \qquad
 \delta_j^t=\frac{1}{\gamma_j}\sqrt{\frac{2\epsilon_j^t}{\mu_{w,j}}}.
\end{align*}
Since $\gamma_j\rho_j\le1/2$, it holds that
$\mu_{w,j}=\gamma_j^{-1}-\rho_j\ge\gamma_j^{-1}/2$, which gives
$\delta_j^t\le2\sqrt{\epsilon_j^t/\gamma_j}$ and
$B_j/(1-\gamma_j\rho_j)\le2B_j$. The choice \eqref{eq:eps-choice} enforces
$\epsilon_j^t\le1$, and therefore $\epsilon_j^t+\bar B_j\le1+\bar B_j$. Applying the
Cauchy--Schwarz inequality to the first sum together with
$\norm{\bl^t}\le t\eta$, we deduce
\begin{align}
 \hat{\epsilon}_t\le2t\eta
 \left(\sum_{j=1}^K\frac{\epsilon_j^t}{\gamma_j}\right)^{1/2}
 +2\beta_0\sigma^t\sum_{j=1}^K\left(B_j\epsilon_j^t
 +(1+\bar B_j)\sqrt{\frac{\epsilon_j^t}{\gamma_j}}\right).
 \label{eq:eps-hat-bound}
\end{align}
Each of the three groups in \eqref{eq:eps-hat-bound} is bounded by
$\epsilon_{\cL}/39$ under the choice \eqref{eq:eps-choice}, which gives
$\hat{\epsilon}_t\le\epsilon_{\cL}/13$ and therefore
$74\hat{\epsilon}_t^2\le74\epsilon_{\cL}^2/169\le\epsilon_{\cL}^2/2$.

At iteration $t$ of \Cref{alg:imeal}, the subroutine \Cref{alg:ipg} performs
$N_t$ inner iterations, each of which solves $K$ subproblems
\eqref{eq:moreau-minimax} to accuracy $\epsilon_j^t$. By \eqref{eq:appa-sc},
the number of gradient evaluations at iteration $t$ is
\begin{align}
 N_t\sum_{j=1}^K\cO\!\left(\sqrt{\kappa_{y,j}}\,
 \log^3\!\left(\frac{\kappa_{y,j}L_{\psi,j}
 \left(D_{w,j}^2+D_{y,j}^2\right)}{\epsilon_j^t}\right)\right)
 \label{eq:cost-t-sc}
\end{align}
in the strongly-concave case. We carry out the argument in that case and
return to the concave-only case at the end of the proof.
By \eqref{eq:eps-choice}, we have
\begin{align}
 \frac{1}{\epsilon_j^t}
 =\cO\!\left(\frac{K^2\beta_0^2(1+\bar B_j)^2\sigma^{2t}}
 {\gamma_j\epsilon_{\cL}^2}\right).
 \label{eq:eps-order}
\end{align}
Let
\begin{align}
 A_j\coloneqq\frac{L_{\psi,j}\left(D_{w,j}^2+D_{y,j}^2\right)
 K^2\beta_0^2(1+\bar B_j)^2}{\gamma_j\epsilon_{\cL}^2}.
 \label{eq:A-def}
\end{align}
Substituting \eqref{eq:eps-order} into \eqref{eq:cost-t-sc} and summing over
$t=0,\dots,T$, the total number of gradient evaluations is
\begin{align}
 &\sum_{t=0}^{T}
 \left\lceil\frac{144\bar D}{\epsilon_{\cL}^2}
 \left(L_g+t\eta\norm{\bgamma^{-1}}
 +\beta_0\sigma^t\sum_{j=1}^K
 \left(\frac{\bar B_j}{\gamma_j}+4B_j^2\right)\right)\right\rceil\nonumber\\
 &\qquad\times
 \sum_{j=1}^K\cO\!\left(\sqrt{\kappa_{y,j}}\,
 \log^3\!\left(\kappa_{y,j}A_j\sigma^{2t}\right)\right).
 \label{eq:cost-sum-sc}
\end{align}

Exchanging the order of summation and expanding
$\log^3(\kappa_{y,j}A_j\sigma^{2t})
=(\log(\kappa_{y,j}A_j)+2t\log\sigma)^3$, we obtain, for each $j\in[K]$,
\begin{align}
 \sum_{t=0}^{T}\log^3\!\left(\kappa_{y,j}A_j\sigma^{2t}\right)
 &=\cO\!\left(T\log^3\!\left(\kappa_{y,j}A_j\sigma^{2T}\right)\right),\nonumber\\
 \sum_{t=0}^{T}t\log^3\!\left(\kappa_{y,j}A_j\sigma^{2t}\right)
 &=\cO\!\left(T^2\log^3\!\left(\kappa_{y,j}A_j\sigma^{2T}\right)\right),\nonumber\\
 \sum_{t=0}^{T}\sigma^t\log^3\!\left(\kappa_{y,j}A_j\sigma^{2t}\right)
 &=\cO\!\left(\sigma^T\log^3\!\left(\kappa_{y,j}A_j\sigma^{2T}\right)\right).
 \label{eq:t-sums}
\end{align}

We turn to the choice of $T$ given by \eqref{eq:outer-T}. Recall
$\alpha=\sqrt6B_J\eta/(\nu\beta_0(\epsilon_c/2)^{2\theta})$. Since
$-W_{-1}(-z)=\ln(1/z)+\ln\ln(1/z)+o(1)$ as $z\downarrow0$, the second term in
the maximum in \eqref{eq:outer-T} satisfies
\begin{align*}
 T=\frac{1}{\ln\sigma}\left(\ln\frac{\alpha}{\ln\sigma}
 +\ln\ln\frac{\alpha}{\ln\sigma}\right)+\cO(1),
 \qquad
 \sigma^T=\cO\!\left(\alpha\ln\alpha\right),
\end{align*}
whereas the first term gives
$\sigma^T=\cO(\sqrt{\epsilon_{\cL}^2+B_g^2}/(\nu\beta_0(\epsilon_c/2)^{2\theta}))$.
Since $\epsilon_{\cL}\le1$, both are bounded~with
\begin{align}
 T=\cO\!\left(\log_\sigma\!\left(\frac{1}{\nu\epsilon_c^{2\theta}}\right)\right),
 \qquad
 \sigma^T=\cO\!\left(\frac{1}{\nu\epsilon_c^{2\theta}}
 \log\!\left(\frac{1}{\nu\epsilon_c^{2\theta}}\right)\right).
 \label{eq:T-order}
\end{align}
Applying \eqref{eq:t-sums} to \eqref{eq:cost-sum-sc} and then substituting
\eqref{eq:T-order}, the total number of gradient evaluations in the
strongly-concave case is
\begin{align}
 &\sum_{j=1}^K\cO\!\left(\sqrt{\kappa_{y,j}}\,
 \log^3\!\left(\frac{\kappa_{y,j}A_j}{\nu^2\epsilon_c^{4\theta}}\right)\right)
 \Bigg(\left(1+\frac{\bar DL_g}{\epsilon_{\cL}^2}\right)
 \log_\sigma\!\left(\frac{1}{\nu\epsilon_c^{2\theta}}\right)
 +\frac{\bar D\eta\norm{\bgamma^{-1}}}{\epsilon_{\cL}^2}
 \log_\sigma^2\!\left(\frac{1}{\nu\epsilon_c^{2\theta}}\right)\nonumber\\
 &\qquad
 +\frac{\bar D\beta_0}{\nu\epsilon_{\cL}^2\epsilon_c^{2\theta}}
 \log\!\left(\frac{1}{\nu\epsilon_c^{2\theta}}\right)
 \sum_{i=1}^K\left(\frac{\bar B_i}{\gamma_i}+4B_i^2\right)\Bigg).
 \label{eq:cost-T-sc}
\end{align}

Since $\gamma_j^{-1}=\max\{2\rho_j,\,2B_j^2\sqrt K/\epsilon_c\}$,
we have $\gamma_j^{-1}=\cO(\sqrt K/\epsilon_c)$ and, by \eqref{eq:barB-bound},
$\bar B_j\le B_j^0+\epsilon_c/(2\sqrt K)=\cO(1)$. Hence
$L_{\psi,j}=\rho_j+\gamma_j^{-1}=\cO(\sqrt K/\epsilon_c)$,
$\norm{\bgamma^{-1}}=\cO(K/\epsilon_c)$ and
$\sum_{i=1}^K(\bar B_i/\gamma_i+4B_i^2)=\cO(K^{3/2}/\epsilon_c)$, whereas
$\kappa_{y,j}=\rho_j/\mu_{y,j}=\cO(1)$. Moreover,
$\eta=\cO(\nu\beta_0\epsilon_c^{2\theta})$ by \eqref{eq:eta-choice}.
Substituting these bounds into \eqref{eq:cost-T-sc} and recalling $A_j$ in
\eqref{eq:A-def}, we have the complexity
\begin{align*}
 &\cO\!\left(\sum_{j=1}^K\sqrt{\kappa_{y,j}}\,
 \log^3\!\left(\frac{\kappa_{y,j}
 \left(D_{w,j}^2+D_{y,j}^2\right)K^{3}}
 {\nu^2\epsilon_c^{4\theta+2}\epsilon_{\cL}^2}\right)\right)\\
 &\qquad\times
 \Bigg(\left(1+\frac{\bar DL_g}{\epsilon_{\cL}^2}\right)
 \log\!\left(\frac{1}{\nu\epsilon_c^{2\theta}}\right)
 +\frac{\bar D\nu K\epsilon_c^{2\theta-1}}{\epsilon_{\cL}^2}
 \log^2\!\left(\frac{1}{\nu\epsilon_c^{2\theta}}\right)
 +\frac{\bar DK^{3/2}}{\nu\epsilon_{\cL}^2\epsilon_c^{2\theta+1}}
 \log\!\left(\frac{1}{\nu\epsilon_c^{2\theta}}\right)\Bigg).
\end{align*}

The concave-only case is analogous. By \eqref{eq:appa-c} and
\eqref{eq:eps-order}, the cost of one subroutine at outer iteration $t$ is
\begin{align*}
 \cO\!\left(\frac{D_{y,j}K\beta_0(1+\bar B_j)}{\epsilon_{\cL}}
 \sqrt{\frac{L_{\psi,j}}{\gamma_j}}\,\sigma^t\,
 \log^3\!\left(A_j\sigma^{2t}\right)\right),
\end{align*}
which carries an extra factor $\sigma^t$ relative to \eqref{eq:cost-t-sc}. Repeating
the calculation above gives
\begin{align*}
 \cO\!\left(\frac{\bar DK^{3}}{\nu^2\epsilon_{\cL}^3\epsilon_c^{4\theta+2}}
 \log^2\!\left(\frac{1}{\nu\epsilon_c^{2\theta}}\right)
 \sum_{j=1}^KD_{y,j}
 \log^3\!\left(\frac{\left(D_{w,j}^2+D_{y,j}^2\right)K^3}
 {\nu^2\epsilon_c^{4\theta+2}\epsilon_{\cL}^2}\right)\right).
\end{align*}

\end{proof}

\subsection{Proof of \Cref{lem:out-stab}}\label{sec:proof-out-stab}

\begin{proof}
Fix $j\in[K]$ and $k\ge0$. Consider the following decomposition
\begin{align}
	\bw_j^{t,k+1}-\bw_j^{t,k}
	=\left(\bw_j^{t,k+1}-\bw_j^*(\bx^{t,k+1})\right)
	+\left(\bw_j^*(\bx^{t,k+1})-\bw_j^*(\bx^{t,k})\right)
	+\left(\bw_j^*(\bx^{t,k})-\bw_j^{t,k}\right),
	\label{eq:w-split}
\end{align}
and we will bound the three terms one by one. Note that the function $\psi_j^{\bx^{t,k+1}}(\cdot,\by_j^{t,k+1})$ is $\mu_{w,j}$-strongly convex on $\cW_j(\bx^{t,k+1})$ with minimizer $\bw_j^-(\bx^{t,k+1},\by_j^{t,k+1})$, while
\begin{align*}
	c_j^{\gamma_j}(\bx^{t,k+1})
	&=c_j\!\left(\bw_j^*(\bx^{t,k+1})\right)
	+\frac{1}{2\gamma_j}\norm{\bw_j^*(\bx^{t,k+1})-\bx^{t,k+1}}^2\\
	&=\max_{\by_j\in\cY_j}\phi_j\!\left(\bw_j^*(\bx^{t,k+1}),\by_j\right)
	+\frac{1}{2\gamma_j}\norm{\bw_j^*(\bx^{t,k+1})-\bx^{t,k+1}}^2\\
	&=\max_{\by_j\in\cY_j}\left\{\phi_j\!\left(\bw_j^*(\bx^{t,k+1}),\by_j\right)
	+\frac{1}{2\gamma_j}\norm{\bw_j^*(\bx^{t,k+1})-\bx^{t,k+1}}^2\right\}\\
	&=\max_{\by_j\in\cY_j}
	\psi_j^{\bx^{t,k+1}}\!\left(\bw_j^*(\bx^{t,k+1}),\by_j\right)
	\ge\psi_j^{\bx^{t,k+1}}\!\left(\bw_j^*(\bx^{t,k+1}),\by_j^{t,k+1}\right).
\end{align*}
Consequently, we have
\begin{align}
	\frac{\mu_{w,j}}{2}
	\norm{\bw_j^*(\bx^{t,k+1})-\bw_j^-(\bx^{t,k+1},\by_j^{t,k+1})}^2
	&\le\psi_j^{\bx^{t,k+1}}\!\left(\bw_j^*(\bx^{t,k+1}),\by_j^{t,k+1}\right)
	-m_j^{\bx^{t,k+1}}(\by_j^{t,k+1})\nonumber\\
	&\le c_j^{\gamma_j}(\bx^{t,k+1})-m_j^{\bx^{t,k+1}}(\by_j^{t,k+1}).
	\label{eq:w-response-gap}
\end{align}
Applying Young's inequality $\norm{\ba+\bb}^2\le4\norm{\ba}^2+\frac43\norm{\bb}^2$ to the following decomposition
\begin{align*}
	\bw_j^{t,k+1}-\bw_j^*(\bx^{t,k+1})
	=\left(\bw_j^-(\bx^{t,k+1},\by_j^{t,k+1})-\bw_j^*(\bx^{t,k+1})\right)
	+\left(\bw_j^{t,k+1}-\bw_j^-(\bx^{t,k+1},\by_j^{t,k+1})\right),
\end{align*}
it follows from \eqref{eq:w-response-gap} that 
\begin{align*}
	\norm{\bw_j^{t,k+1}-\bw_j^*(\bx^{t,k+1})}^2
	\le\frac{8}{\mu_{w,j}}\bigg(&c_j^{\gamma_j}(\bx^{t,k+1})
	-m_j^{\bx^{t,k+1}}(\by_j^{t,k+1})\\
	&+\frac{\mu_{w,j}}{6}
	\norm{\bw_j^-(\bx^{t,k+1},\by_j^{t,k+1})-\bw_j^{t,k+1}}^2\bigg),
\end{align*}
and taking conditional expectation $\E_{t,k}[\cdot]$ gives \eqref{eq:w-distance} by \eqref{eq:minimax-precision}.

Next, the optimality conditions in \eqref{eq:moreau} give $\gamma_j^{-1}(\bx^{t,k+1}-\bw_j^*(\bx^{t,k+1}))\in\partial c_j(\bw_j^*(\bx^{t,k+1}))$ and $\gamma_j^{-1}(\bx^{t,k}-\bw_j^*(\bx^{t,k}))\in\partial c_j(\bw_j^*(\bx^{t,k}))$. Since $c_j(\cdot)+\frac{1}{2\gamma_j}\norm{\cdot}^2$ is $\mu_{w,j}$-strongly convex, the strong monotonicity of the operator $\partial c_j(\cdot)+\gamma_j^{-1}\mathrm{I}$ and the Cauchy--Schwarz inequality imply
\begin{align*}
	\mu_{w,j}\norm{\bw_j^*(\bx^{t,k+1})-\bw_j^*(\bx^{t,k})}^2
	&\le\frac{1}{\gamma_j}\left(\bx^{t,k+1}-\bx^{t,k}\right)^\top
	\left(\bw_j^*(\bx^{t,k+1})-\bw_j^*(\bx^{t,k})\right)\\
	&\le\frac{1}{\gamma_j}\norm{\bx^{t,k+1}-\bx^{t,k}}
	\norm{\bw_j^*(\bx^{t,k+1})-\bw_j^*(\bx^{t,k})}.
\end{align*}
Consequently, we have
\begin{align}
	\norm{\bw_j^*(\bx^{t,k+1})-\bw_j^*(\bx^{t,k})}
	\le\frac{1}{1-\gamma_j\rho_j}\norm{\bx^{t,k+1}-\bx^{t,k}}
	\le2\norm{\bx^{t,k+1}-\bx^{t,k}},
	\label{eq:w-star-lip}
\end{align}
where the last step uses $\gamma_j\rho_j\le1/2$. Taking conditional expectation $\E_t[\cdot]$ over \eqref{eq:w-split} along with \eqref{eq:w-distance} and \eqref{eq:w-star-lip} leads to
\begin{align*}
	\E_t\!\left[\norm{\bw_j^{t,k+1}-\bw_j^{t,k}}^2\right]
	\le3\left(\frac{8\varepsilon_j^t}{\mu_{w,j}}
	+4\,\E_t\!\left[\norm{\bx^{t,k+1}-\bx^{t,k}}^2\right]
	+\frac{8\varepsilon_j^t}{\mu_{w,j}}\right),
\end{align*}
which is \eqref{eq:w-difference}.

Suppose now $\phi_j(\bw_j,\cdot)$ is further $\mu_{y,j}$-strongly concave for each $\bw_j\in\R^d$, and hence so is $m_j^{\bx^{t,k+1}}(\cdot)$. Applying similar argument as \eqref{eq:w-response-gap}, we have
\begin{align*}
	\frac{\mu_{y,j}}{2}\norm{\by_j^{t,k+1}-\by_j^*(\bx^{t,k+1})}^2
	\le c_j^{\gamma_j}(\bx^{t,k+1})-m_j^{\bx^{t,k+1}}(\by_j^{t,k+1}).
\end{align*}
Taking conditional expectation $\E_{t,k}[\cdot]$ along with \eqref{eq:minimax-precision} gives \eqref{eq:y-distance}.

We apply the $\mu_{y,j}$-strong concavity of $\phi_j(\bw_j^*(\bx^{t,k+1}),\cdot)$ at $\by_j^*(\bx^{t,k+1})$ and at $\by_j^*(\bx^{t,k})$ to obtain
\begin{align}
	&\Big(\nabla_{\by_j}\phi_j\!\left(\bw_j^*(\bx^{t,k+1}),\by_j^*(\bx^{t,k+1})\right)
	-\nabla_{\by_j}\phi_j\!\left(\bw_j^*(\bx^{t,k+1}),\by_j^*(\bx^{t,k})\right)\Big)^\top
	\left(\by_j^*(\bx^{t,k+1})-\by_j^*(\bx^{t,k})\right)\nonumber\\
	&\quad\le-\mu_{y,j}\norm{\by_j^*(\bx^{t,k+1})-\by_j^*(\bx^{t,k})}^2.
	\label{eq:y-mono}
\end{align}
Since $\phi_j(\bw_j^*(\bx),\cdot)$ is maximized at $\by_j^*(\bx)$ over $\cY_j$ for each $ \bx \in \cX$, we have
\begin{align}
	\nabla_{\by_j}\phi_j\!\left(\bw_j^*(\bx^{t,k+1}),\by_j^*(\bx^{t,k+1})\right)^\top
	\left(\by_j^*(\bx^{t,k})-\by_j^*(\bx^{t,k+1})\right)&\le0,
	\label{eq:y-opt-new}\\
	\nabla_{\by_j}\phi_j\!\left(\bw_j^*(\bx^{t,k}),\by_j^*(\bx^{t,k})\right)^\top
	\left(\by_j^*(\bx^{t,k+1})-\by_j^*(\bx^{t,k})\right)&\le0.
	\label{eq:y-opt-old}
\end{align}
Adding \eqref{eq:y-opt-new} and \eqref{eq:y-opt-old} gives us
\begin{align}
	\Big(\nabla_{\by_j}\phi_j\!\left(\bw_j^*(\bx^{t,k+1}),\by_j^*(\bx^{t,k+1})\right)
	-\nabla_{\by_j}\phi_j\!\left(\bw_j^*(\bx^{t,k}),\by_j^*(\bx^{t,k})\right)\Big)^\top
	\left(\by_j^*(\bx^{t,k+1})-\by_j^*(\bx^{t,k})\right)\ge0.
	\label{eq:y-opt-sum}
\end{align}
We combine  \eqref{eq:y-mono}, and \eqref{eq:y-opt-sum} to obtain
\begin{align*}
	&\mu_{y,j}\norm{\by_j^*(\bx^{t,k+1})-\by_j^*(\bx^{t,k})}^2\\
	&\quad\le\Big(\nabla_{\by_j}\phi_j\!\left(\bw_j^*(\bx^{t,k+1}),\by_j^*(\bx^{t,k})\right)
	-\nabla_{\by_j}\phi_j\!\left(\bw_j^*(\bx^{t,k}),\by_j^*(\bx^{t,k})\right)\Big)^\top
	\left(\by_j^*(\bx^{t,k+1})-\by_j^*(\bx^{t,k})\right).
\end{align*}
The Cauchy--Schwarz inequality, \Cref{ass:smooth}, and \eqref{eq:w-star-lip} give us
\begin{align}
	\norm{\by_j^*(\bx^{t,k+1})-\by_j^*(\bx^{t,k})}
	\le\kappa_{y,j}\norm{\bw_j^*(\bx^{t,k+1})-\bw_j^*(\bx^{t,k})}
	\le2\kappa_{y,j}\norm{\bx^{t,k+1}-\bx^{t,k}}.
	\label{eq:y-star-lip}
\end{align}
Following a decomposition similar to \eqref{eq:w-split} and applying \eqref{eq:y-distance} and \eqref{eq:y-star-lip}, we conclude \eqref{eq:y-difference}.
\end{proof}

\subsection{Proof of \Cref{thm:ipstorm} in the strongly concave case}\label{sec:proof-ipstorm-sc}

\begin{proof}
We next consider the case when $\phi_j(\bw_j,\cdot)$ is $\mu_{y,j}$-strongly concave for each $\bw_j\in\R^d$. Cauchy-Schwarz inequality implies
\begin{align}
	&C_j(\bw_j^{t,k+1},\by_j^{t,k+1};\xi_{j,i}^{t,k})
	-\phi_j(\bw_j^{t,k+1},\by_j^{t,k+1})
	-C_j(\bw_j^{t,k},\by_j^{t,k};\xi_{j,i}^{t,k})
	+\phi_j(\bw_j^{t,k},\by_j^{t,k})\nonumber\\
	&\quad=\int_0^1\Big(\nabla C_j\!\left(\bw_j^{t,k}
	+s(\bw_j^{t,k+1}-\bw_j^{t,k}),
	\by_j^{t,k}+s(\by_j^{t,k+1}-\by_j^{t,k});\xi_{j,i}^{t,k}\right)\nonumber\\
	&\qquad\qquad-\nabla\phi_j\!\left(\bw_j^{t,k}
	+s(\bw_j^{t,k+1}-\bw_j^{t,k}),
	\by_j^{t,k}+s(\by_j^{t,k+1}-\by_j^{t,k})\right)\Big)^\top
	\begin{pmatrix}\bw_j^{t,k+1}-\bw_j^{t,k}\\
	\by_j^{t,k+1}-\by_j^{t,k}\end{pmatrix}\mathrm{d}s\nonumber\\
	&\quad\le\left(\norm{\bw_j^{t,k+1}-\bw_j^{t,k}}^2
	+\norm{\by_j^{t,k+1}-\by_j^{t,k}}^2\right)^{1/2}\nonumber\\
	&\qquad\times\int_0^1\Big\|\nabla C_j\!\left(\bw_j^{t,k}
	+s(\bw_j^{t,k+1}-\bw_j^{t,k}),
	\by_j^{t,k}+s(\by_j^{t,k+1}-\by_j^{t,k});\xi_{j,i}^{t,k}\right)\nonumber\\
	&\qquad\qquad-\nabla\phi_j\!\left(\bw_j^{t,k}
	+s(\bw_j^{t,k+1}-\bw_j^{t,k}),
	\by_j^{t,k}+s(\by_j^{t,k+1}-\by_j^{t,k})\right)\Big\|\,\mathrm{d}s.
	\label{eq:value-segment}
\end{align}
Taking square and conditional expectation $\E[\cdot\mid\cH_{t,k}]$ over \eqref{eq:value-segment}, Jensen's inequality and \Cref{ass:oracle} give us
\begin{align*}
	&\E\bigg[\bigg|C_j(\bw_j^{t,k+1},\by_j^{t,k+1};\xi_{j,i}^{t,k})
	-\phi_j(\bw_j^{t,k+1},\by_j^{t,k+1})\\
	&\qquad\qquad-C_j(\bw_j^{t,k},\by_j^{t,k};\xi_{j,i}^{t,k})
	+\phi_j(\bw_j^{t,k},\by_j^{t,k})\bigg|^2
	\ \Big|\ \cH_{t,k}\bigg]\\
	&\quad\le\left(\norm{\bw_j^{t,k+1}-\bw_j^{t,k}}^2
	+\norm{\by_j^{t,k+1}-\by_j^{t,k}}^2\right)\\
	&\qquad\times\int_0^1\E\bigg[\Big\|\nabla C_j\!\left(\bw_j^{t,k}
	+s(\bw_j^{t,k+1}-\bw_j^{t,k}),
	\by_j^{t,k}+s(\by_j^{t,k+1}-\by_j^{t,k});\xi_{j,i}^{t,k}\right)\\
	&\qquad\qquad-\nabla\phi_j\!\left(\bw_j^{t,k}
	+s(\bw_j^{t,k+1}-\bw_j^{t,k}),
	\by_j^{t,k}+s(\by_j^{t,k+1}-\by_j^{t,k})\right)\Big\|^2
	\ \Big|\ \cH_{t,k}\bigg]\mathrm{d}s\\
	&\quad\le\left(\sigma_{C_j}^1\right)^2
	\left(\norm{\bw_j^{t,k+1}-\bw_j^{t,k}}^2
	+\norm{\by_j^{t,k+1}-\by_j^{t,k}}^2\right).
\end{align*}
Averaging over $i\in[m_t]$, using the independence of $\{\xi_{j,i}^{t,k}\}_{i\in[m_t]}$ from $\cH_{t,k}$ and the tower property, and applying \eqref{eq:w-difference} and \eqref{eq:y-difference}, we obtain
\begin{align}
	&\E_t\bigg[\bigg|\frac{1}{m_t}\sum_{i=1}^{m_t}
	C_j(\bw_j^{t,k+1},\by_j^{t,k+1};\xi_{j,i}^{t,k})
	-\phi_j(\bw_j^{t,k+1},\by_j^{t,k+1})\nonumber\\
	&\qquad\qquad-\frac{1}{m_t}\sum_{i=1}^{m_t}
	C_j(\bw_j^{t,k},\by_j^{t,k};\xi_{j,i}^{t,k})
	+\phi_j(\bw_j^{t,k},\by_j^{t,k})\bigg|^2\bigg]\nonumber\\
	&\quad\le\frac{\left(\sigma_{C_j}^1\right)^2}{m_t}
	\E_t\!\left[\norm{\bw_j^{t,k+1}-\bw_j^{t,k}}^2
	+\norm{\by_j^{t,k+1}-\by_j^{t,k}}^2\right]\nonumber\\
	&\quad\le\frac{\left(\sigma_{C_j}^1\right)^2}{m_t}
	\left[\left(12+12\kappa_{y,j}^2\right)
	\E_t\!\left[\norm{\bx^{t,k+1}-\bx^{t,k}}^2\right]
	+\frac{48\varepsilon_j^t}{\mu_{w,j}}
	+\frac{12\varepsilon_j^t}{\mu_{y,j}}\right].
	\label{eq:value-diff-first-sc}
\end{align}
Similarly, substituting \eqref{eq:value-diff-second} and \eqref{eq:value-diff-first-sc} into \eqref{eq:value-diff-split}, we obtain in the strongly concave case
\begin{align}
	&\E_t\!\left[\norm{\cV(\bx^{t,k+1},\bz^{t,k+1};\zeta^{t,k})
	-\cV(\bx^{t,k},\bz^{t,k};\zeta^{t,k})}^2\right]\nonumber\\
	&\quad\le\frac{\beta_t^2K}{m_t}\sum_{j=1}^K
	\left[96B_j^2\left(\sigma_{C_j}^1\right)^2
	\left(1+\kappa_{y,j}^2\right)
	+\frac{52\left(\sigma_{C_j}^0\right)^2}{\gamma_j^2}\right]
	\E_t\!\left[\norm{\bx^{t,k+1}-\bx^{t,k}}^2\right]\nonumber\\
	&\qquad+\frac{\beta_t^2K}{m_t}\sum_{j=1}^K
	\left[\frac{384B_j^2\left(\sigma_{C_j}^1\right)^2\varepsilon_j^t}{\mu_{w,j}}
	+\frac{96B_j^2\left(\sigma_{C_j}^1\right)^2\varepsilon_j^t}{\mu_{y,j}}
	+\frac{192\left(\sigma_{C_j}^0\right)^2\varepsilon_j^t}{\mu_{w,j}\gamma_j^2}\right].
	\label{eq:value-diff-sc}
\end{align}
Similarly, taking conditional expectation $\E_t[\cdot]$ over \eqref{eq:error-exact} and substituting \eqref{eq:grad-noise-bound}, \eqref{eq:value-split}, \eqref{eq:value-point}, and \eqref{eq:value-diff-sc}, we obtain in the strongly concave case
\begin{align}
	&\E_t\!\left[\norm{\be^{t,k+1}}^2\right]\nonumber\\
	&\le(1-a_t)^2\E_t\!\left[\norm{\be^{t,k}}^2\right]
	+2a_t^2\sigma_G^2
	+\frac{8a_t^2\beta_t^2K}{m_t}\sum_{j=1}^KB_j^2
	\left(\sigma_{C_j}^0\right)^2\nonumber\\
	&\qquad+2(1-a_t)^2\bigg[L_g^2+\frac{\beta_t^2K}{m_t}\sum_{j=1}^K
	\bigg(96B_j^2\left(\sigma_{C_j}^1\right)^2
	\left(1+\kappa_{y,j}^2\right)
	+\frac{52\left(\sigma_{C_j}^0\right)^2}{\gamma_j^2}\bigg)\bigg]\nonumber\\
	&\qquad\qquad\times\E_t\!\left[\norm{\bx^{t,k+1}-\bx^{t,k}}^2\right]\nonumber\\
	&\qquad+\frac{2(1-a_t)^2\beta_t^2K}{m_t}\sum_{j=1}^K
	\bigg[\frac{384B_j^2\left(\sigma_{C_j}^1\right)^2\varepsilon_j^t}{\mu_{w,j}}
	+\frac{96B_j^2\left(\sigma_{C_j}^1\right)^2\varepsilon_j^t}{\mu_{y,j}}
	+\frac{192\left(\sigma_{C_j}^0\right)^2\varepsilon_j^t}{\mu_{w,j}\gamma_j^2}\bigg].
	\label{eq:error-recursion-sc}
\end{align}
Again by $(1-a_t)^2\le1-a_t$, rearranging \eqref{eq:error-recursion-sc} and summing over $k=0,\dots,N_t-1$ give us
\begin{align}
	a_t\sum_{k=0}^{N_t-1}\E_t\!\left[\norm{\be^{t,k}}^2\right]
	&\le\E_t\!\left[\norm{\be^{t,0}}^2\right]
	+2N_ta_t^2\sigma_G^2
	+\frac{8N_ta_t^2\beta_t^2K}{m_t}\sum_{j=1}^KB_j^2
	\left(\sigma_{C_j}^0\right)^2\nonumber\\
	&\qquad+2\bigg[L_g^2+\frac{\beta_t^2K}{m_t}\sum_{j=1}^K
	\bigg(96B_j^2\left(\sigma_{C_j}^1\right)^2
	\left(1+\kappa_{y,j}^2\right)
	+\frac{52\left(\sigma_{C_j}^0\right)^2}{\gamma_j^2}\bigg)\bigg]\nonumber\\
	&\qquad\qquad\times\sum_{k=0}^{N_t-1}
	\E_t\!\left[\norm{\bx^{t,k+1}-\bx^{t,k}}^2\right]\nonumber\\
	&\qquad+\frac{2N_t\beta_t^2K}{m_t}\sum_{j=1}^K
	\bigg[\frac{384B_j^2\left(\sigma_{C_j}^1\right)^2\varepsilon_j^t}{\mu_{w,j}}
	+\frac{96B_j^2\left(\sigma_{C_j}^1\right)^2\varepsilon_j^t}{\mu_{y,j}}\nonumber\\
	&\qquad\qquad\qquad+\frac{192\left(\sigma_{C_j}^0\right)^2\varepsilon_j^t}{\mu_{w,j}\gamma_j^2}\bigg].
	\label{eq:error-sum-sc}
\end{align}
Following the same calculation as in the concave-only case, now with \eqref{eq:step-size-sc} and \eqref{eq:error-sum-sc} in place of \eqref{eq:step-size-c} and \eqref{eq:error-sum-c}, we obtain \eqref{eq:ipstorm-rate-sc}.
\end{proof}

\subsection{Proof of \Cref{thm:stoch-overall}}\label{sec:proof-stoch-overall}

\begin{proof}
Let $t\ge0$ be fixed. We first treat the concave-only case. By
\eqref{eq:stoch-para-choice}, we have
\begin{align*}
	\frac{57D_t}{N_ts_t}&\le\frac{\epsilon_{\cL}^2}{5},\nonumber\\
	\frac{120}{N_ta_tm_{0,t}}\left[\sigma_G^2+\frac{4\beta_t^2K}{m_t}
	\sum_{j=1}^KB_j^2\left(\sigma_{C_j}^0\right)^2\right]
	&\le\frac{\epsilon_{\cL}^2}{5},\nonumber\\
	120a_t\left[\sigma_G^2+\frac{4\beta_t^2K}{m_t}
	\sum_{j=1}^KB_j^2\left(\sigma_{C_j}^0\right)^2\right]
	&\le\frac{\epsilon_{\cL}^2}{5},\nonumber\\
	\frac{60\beta_t^2K}{a_tm_t}\sum_{j=1}^K\left[
	64B_j^2\left(\sigma_{C_j}^0\right)^2
	+\frac{384\left(\sigma_{C_j}^0\right)^2\varepsilon_j^t}
	{\mu_{w,j}\gamma_j^2}\right]
	&\le\frac{\epsilon_{\cL}^2}{5},\nonumber\\
	120K\sum_{j=1}^K\left[
	\frac{8\left(\abs{\lambda_j^t}+\beta_t\bar B_j\right)^2}
	{\mu_{w,j}\gamma_j^2}
	+4\beta_t^2B_j^2\left(\frac{192B_j^2}{\mu_{w,j}}
	+2\Gamma_j\right)\right]\varepsilon_j^t
	&\le\frac{\epsilon_{\cL}^2}{5}.
\end{align*}
It follows by \Cref{thm:ipstorm} that
\begin{align*}
	\E_t\!\left[\dist^2\!\left(\bzero,\partial_{\bx}
	\cL_{\beta_t}^{\bgamma}(\bx^{t+1},\bl^t)\right)\right]
	\le\epsilon_{\cL}^2.
\end{align*}

At iteration $t$ of \Cref{alg:imeal}, the subroutine \Cref{alg:ipstorm}
performs $N_t$ inner iterations, each of which evaluates $\cA(\cdot)$ twice and
solves $K$ subproblems \eqref{eq:stoch-minimax} to accuracy $\varepsilon_j^t$.
Since each evaluation of $\cA(\cdot)$ uses $1+Km_t$ samples, \eqref{eq:lanli-c} gives
the number of samples at iteration $t$ as
\begin{align}
	&\cO\!\left(\left(N_t+m_{0,t}\right)Km_t\right)
	+\left(N_t+1\right)\sum_{j=1}^K\cO\Bigg(
	D_{0,j}\sqrt{\frac{L_{\psi,j}}{\varepsilon_j^t}}
	\log\!\left(\frac{\mu_{w,j}D_{0,j}}{\varepsilon_j^t}\right)\nonumber\\
	&\qquad+\frac{\left(\sigma_{C_j}^1\right)^2D_{0,j}}
	{\left(\varepsilon_j^t\right)^2}
	\left(\log\!\left(\frac{\left(\sigma_{C_j}^1\right)^2}
	{\mu_{w,j}\varepsilon_j^t}\right)
	+\log\!\left(\frac{\gamma_j^2\mu_{w,j}^2B_j^2}
	{\left(\sigma_{C_j}^1\right)^2}\right)\right)\Bigg).
	\label{eq:cost-t-c}
\end{align}
Moreover, by \eqref{eq:stoch-para-choice}, it holds that
\begin{align}
	m_t&=\cO\!\left(\frac{\left(1+\sigma_G^2\right)\sigma^{2t}K}
	{\epsilon_{\cL}^4}\sum_{j=1}^K\left(\sigma_{C_j}^0\right)^2\right),
	\nonumber\\
	\frac{1}{s_t}&=\cO\!\left(\max\left\{
	L_g+t\nu K\epsilon_c^{2\theta-1}+\frac{\sigma^tK^{3/2}}{\epsilon_c},\
	\frac{L_g\sqrt{1+\sigma_G^2}}{\epsilon_{\cL}}
	+\frac{\epsilon_{\cL}\sqrt K}{\epsilon_c}\right\}\right),\nonumber\\
	m_{0,t}&=\cO\!\left(\frac{\left(1+\sigma_G^2\right)^2}{\bar D\epsilon_{\cL}^2}
	\min\left\{\left[L_g+t\nu K\epsilon_c^{2\theta-1}
	+\frac{\sigma^tK^{3/2}}{\epsilon_c}\right]^{-1},\right.\right.\nonumber\\
	&\qquad\qquad\left.\left.
	\frac{\epsilon_{\cL}}{\sqrt{1+\sigma_G^2}}\left[L_g^2
	+\frac{K\epsilon_{\cL}^4}{\left(1+\sigma_G^2\right)\epsilon_c^2}
	\right]^{-1/2}\right\}\right),\nonumber\\
	\frac{1}{\varepsilon_j^t}&=\cO\!\left(\frac{K^{5/2}}
	{\epsilon_c\epsilon_{\cL}^2}
	\left(t\nu\epsilon_c^{2\theta}+\sigma^t\right)^2\right).
	\label{eq:stoch-para-order}
\end{align}
Substituting
\eqref{eq:stoch-para-order} into \eqref{eq:cost-t-c}, the number of samples at iteration $t$ is
\begin{align*}
	&\cO\Bigg(\frac{\bar DK^5}{\epsilon_c^2\epsilon_{\cL}^6}
	\max\left\{L_g+t\nu K\epsilon_c^{2\theta-1}
	+\frac{\sigma^tK^{3/2}}{\epsilon_c},\
	\frac{L_g\sqrt{1+\sigma_G^2}}{\epsilon_{\cL}}
	+\frac{\epsilon_{\cL}\sqrt K}{\epsilon_c}\right\}\nonumber\\
	&\qquad\times\sum_{j=1}^K\left(\sigma_{C_j}^1\right)^2
	\left(D_{y,j}^2+D_{w,j}^2\right)
	\left(t\nu\epsilon_c^{2\theta}+\sigma^t\right)^4
	\log\!\left(\frac{K^2}{\epsilon_{\cL}^2}
	\left(t\nu\epsilon_c^{2\theta}+\sigma^t\right)^2\right)\Bigg).
\end{align*}
Following the calculation in the proof of \Cref{thm:det-overall} gives the total number of samples as in \eqref{eq:total-stoch-c}.

We turn to the strongly concave case. By \eqref{eq:stoch-para-choice-sc}, it follows
\begin{align}
	m_t&=\cO\!\left(\frac{\sigma^tK}{\epsilon_{\cL}}
	\sum_{j=1}^K\left(\sigma_{C_j}^0\right)^2
	+\frac{1+\sigma_G^2+\sigma^t\epsilon_{\cL}}{\epsilon_{\cL}^2}\right),
	\nonumber\\
	\frac{1}{s_t}&=\cO\!\left(\max\left\{
	L_g+t\nu K\epsilon_c^{2\theta-1}+\frac{\sigma^tK^{3/2}}{\epsilon_c},\right.
	\right.\nonumber\\
	&\qquad\qquad\left.\left.
	\frac{\sqrt{1+\sigma_G^2+\sigma^t\epsilon_{\cL}}}{\epsilon_{\cL}}
	\left[L_g^2+\sigma^t\epsilon_{\cL}\left(\frac{K}{\epsilon_c^2}
	+\frac{\sum_{j=1}^K\left(\sigma_{C_j}^1\right)^2
	\left(1+\kappa_{y,j}^2\right)}
	{\sum_{j=1}^K\left(\sigma_{C_j}^0\right)^2}\right)\right]^{1/2}
	\right\}\right),\nonumber\\
	m_{0,t}&=\cO\!\left(\frac{\left(1+\sigma_G^2
	+\sigma^t\epsilon_{\cL}\right)^2}{\bar D\epsilon_{\cL}^2}
	\min\left\{\left[L_g+t\nu K\epsilon_c^{2\theta-1}
	+\frac{\sigma^tK^{3/2}}{\epsilon_c}\right]^{-1},\right.\right.
	\nonumber\\
	&\qquad\qquad\left.\left.
	\frac{\epsilon_{\cL}}{\sqrt{1+\sigma_G^2+\sigma^t\epsilon_{\cL}}}
	\left[L_g^2+\sigma^t\epsilon_{\cL}\left(\frac{K}{\epsilon_c^2}
	+\frac{\sum_{j=1}^K\left(\sigma_{C_j}^1\right)^2
	\left(1+\kappa_{y,j}^2\right)}
	{\sum_{j=1}^K\left(\sigma_{C_j}^0\right)^2}\right)\right]^{-1/2}
	\right\}\right),\nonumber\\
	\frac{1}{\varepsilon_j^t}&=\cO\!\left(\max\left\{
	\frac{K^2\sigma^{2t}}{\epsilon_{\cL}^2}
	\left[\frac{\epsilon_c\left(\sigma_{C_j}^1\right)^2}{\sqrt K}
	+\frac{\left(\sigma_{C_j}^1\right)^2}{\mu_{y,j}}
	+\frac{\sqrt K\left(\sigma_{C_j}^0\right)^2}{\epsilon_c}\right],\right.
	\right.\nonumber\\
	&\qquad\qquad\left.\left.
	\frac{K^{5/2}}{\epsilon_c\epsilon_{\cL}^2}
	\left(t\nu\epsilon_c^{2\theta}+\sigma^t\right)^2,\
	\frac{K^2\sigma^{2t}}{\epsilon_{\cL}^2}\right\}\right).
	\label{eq:stoch-para-order-sc}
\end{align}
Thus, at each iteration $t$, the number of samples becomes
\begin{align*}
	&\cO\!\left(\left(N_t+m_{0,t}\right)Km_t\right)
	+\left(N_t+1\right)\sum_{j=1}^K\cO\Bigg(
	\sqrt{\kappa_{y,j}}\log\!\left(\frac{\mu_{w,j}}{\mu_{y,j}}\right)
	\log_2\!\left(\frac{\Delta_{0,j}(\bx)}{\varepsilon_j^t}\right)\nonumber\\
	&\qquad\qquad+\frac{\left(\sigma_{C_j}^1\right)^2}{\mu_{y,j}\varepsilon_j^t}
	\log\!\left(\frac{\gamma_j^2\mu_{w,j}^3B_j^2}
	{\mu_{y,j}\varepsilon_j^t}\right)\Bigg)\nonumber\\
	&=\cO\Bigg(\frac{\bar D}{\epsilon_{\cL}^2}
	\max\Bigg\{L_g+t\nu K\epsilon_c^{2\theta-1}
	+\frac{\sigma^tK^{3/2}}{\epsilon_c},\nonumber\\
	&\qquad\qquad
	\frac{\sqrt{1+\sigma_G^2+\sigma^t\epsilon_{\cL}}}{\epsilon_{\cL}}
	\left[L_g^2+\sigma^t\epsilon_{\cL}\left(\frac{K}{\epsilon_c^2}
	+\frac{\sum_{j=1}^K\left(\sigma_{C_j}^1\right)^2
	\left(1+\kappa_{y,j}^2\right)}
	{\sum_{j=1}^K\left(\sigma_{C_j}^0\right)^2}\right)\right]^{1/2}
	\Bigg\}\nonumber\\
	&\qquad\times\sum_{j=1}^K\frac{\left(\sigma_{C_j}^1\right)^2}
	{\mu_{y,j}\varepsilon_j^t}
	\log\!\left(\frac{\sqrt K}{\mu_{y,j}\epsilon_c\varepsilon_j^t}\right)\Bigg),
\end{align*}
where we use \eqref{eq:stoch-para-order-sc} and the property that, by
\eqref{eq:gap-bound}, the definition of $\cW_j(\bx)$, and
$\mu_{w,j}\le\gamma_j^{-1}$,
\begin{align*}
	\sup_{\bx\in\cX}\Delta_{0,j}(\bx)
	\le\Gamma_j+\frac{\mu_{w,j}D_{w,j}^2}{12}
	\le2B_j^0+\frac{40\gamma_jB_j^2}{3}=\cO(1).
\end{align*}
Following the same calculation as in the concave-only case gives the total number of samples as in~\eqref{eq:total-stoch-sc}.
\end{proof}

\end{document}